\documentclass[11pt,a4paper]{article}
\usepackage[margin=2.7cm]{geometry}
\usepackage[numbers,sort&compress]{natbib}
\usepackage[T1]{fontenc}
\usepackage{lmodern}
\usepackage[utf8]{inputenc}
\usepackage{mathrsfs,amssymb,amsmath,amsthm,mathtools,xspace}
\usepackage{tikz}
\usetikzlibrary{decorations.pathreplacing,positioning,arrows,cd}
\usepackage{quiver}
\usepackage{proof}
\usepackage[dvipsnames]{xcolor}
\usepackage[colorlinks,linkcolor=blue!50!black,citecolor=green!40!black,urlcolor=blue!50!black]{hyperref}
\tikzcdset{scale cd/.style={every label/.append style={scale=#1},cells={nodes={scale=#1}}}}
\DeclareMathAlphabet{\mathpzc}{OT1}{pzc}{m}{it}
\newtheorem*{theorem*}{Theorem}
\newtheorem{theorem}{Theorem}[section]
\newtheorem{corollary}[theorem]{Corollary}
\newtheorem{lemma}[theorem]{Lemma}
\newtheorem{proposition}[theorem]{Proposition}

\theoremstyle{definition}
\newtheorem{construction}[theorem]{Construction}

\newtheorem{remark}[theorem]{Remark}
\newtheorem{definition}[theorem]{Definition}
\newcommand{\myuline}[1]{\mspace{2mu}\underline{\smash{\mspace{-2mu}#1\mspace{-2mu}}}\mspace{2mu}}
\newcommand{\cC}{\mathcal{C}}\newcommand{\cD}{\mathcal{D}}\newcommand{\cE}{\mathcal{E}}
\newcommand{\cM}{\mathcal{M}}\newcommand{\cO}{\mathcal{O}}
\newcommand{\cR}{\mathcal{R}}
\newcommand{\cCi}{\mathscr{C}}\newcommand{\cDi}{\mathscr{D}}
\newcommand{\sSet}{\mathbf{sSet}}
\newcommand{\N}{\mathbb{N}}\newcommand{\T}{\mathbb{T}}
\newcommand{\Map}{\mathpzc{Map}}

\providecommand{\RFib}{\mathbf{RFib}}
\providecommand{\Th}{\mathbf{Th}}
\providecommand{\Mod}{\mathbf{Mod}}
\providecommand{\Moddem}{\mathbf{Mod}^{\mathsf{dem}}}
\providecommand{\REP}{\mathpzc{Rep}}
\providecommand{\TTinf}{\mathbf{TT}_{\infty}}
\providecommand{\Spc}{\mathbf{Spc}}
\providecommand{\Catinf}{\mathbf{Cat}_{\infty}}
\providecommand{\Lexinf}{\mathbf{Lex}_{\infty}}
\providecommand{\LCCCinf}{\mathbf{LCCC}_{\infty}}
\providecommand{\ElTopinf}{\mathbf{ElTop}_{\infty}}
\providecommand{\CxlHoTT}{\mathbf{CxlCat}_{\mathtt{HoTT}}}
\providecommand{\IU}{\mathbb{I}^{\mathsf{U}}}
\providecommand{\IUi}{\mathbb{I}^{\mathsf{U}}_{\infty}}
\providecommand{\EU}{\mathbb{E}^{\mathsf{U}}_{\infty}}
\providecommand{\IPi}{\mathbb{I}^{\Pi}}
\providecommand{\IPii}{\mathbb{I}^{\Pi}_{\infty}}
\providecommand{\EPi}{\mathbb{E}^{\Pi}_{\infty}}
\providecommand{\Sq}{\mathpzc{Sq}}
\providecommand{\Pb}{\mathpzc{Pb}}
\providecommand{\Fun}{\mathpzc{Fun}}
\providecommand{\gpd}{\mathsf{gpd}}
\providecommand{\Id}{\mathsf{Id}}
\providecommand{\refl}{\mathsf{refl}}
\providecommand{\cN}{\mathcal{N}}
\providecommand{\cA}{\mathcal{A}}
\providecommand{\cB}{\mathcal{B}}
\providecommand{\cX}{\mathcal{X}}

\providecommand{\cU}{\mathcal{U}}
\providecommand{\fU}{\mathfrak{U}}
\providecommand{\fV}{\mathfrak{V}}

\providecommand{\Sp}{\mathsf{Sp}}
\providecommand{\isEquiv}{\mathsf{isEquiv}}

\providecommand{\happly}{\mathsf{happly}}
\providecommand{\idtoeqv}{\mathsf{idtoeqv}}
\providecommand{\Fext}{\mathsf{Fext}}
\providecommand{\FG}{\mathsf{FG}}
\providecommand{\Uvt}{\mathsf{Uvt}}
\providecommand{\fe}{\mathsf{fe}}
\providecommand{\uvt}{\mathsf{uvt}}
\providecommand{\elim}{\mathsf{elim}}
\providecommand{\Cl}{Cl_{\infty}^{\mathtt{HoTT}}}

\makeatletter
\@ifundefined{assumption}{\theoremstyle{definition}\newtheorem{assumption}[theorem]{Assumption}}{}
\makeatother

\title{\resizebox{\textwidth}{!}{Homotopy Type Theory as the Internal Language of Elementary $\infty$-Toposes}}
\author{Maximilian Petrowitsch\\[0.5ex]
\small Western University\\
\small \href{mailto:mpetrowi@uwo.ca}{\texttt{mpetrowi@uwo.ca}}}
\date{\today}
\begin{document}
\maketitle
\begin{abstract}
    We prove the internal language conjecture for homotopy type theory and elementary $\infty$-toposes as formulated by Kapulkin and Lumsdaine. Assuming sufficiently many inaccessible cardinals, we show that the $\infty$-localisation induces an equivalence between the $\infty$-category of models of homotopy type theory, localised at the type-theoretic equivalences, and the $\infty$-category of elementary $\infty$-toposes. Here, a model of homotopy type theory has $\Sigma$-, $\Pi$-, and intensional identity types, function extensionality, and a cumulative hierarchy of univalent universes containing every type, and, correspondingly, an elementary $\infty$-topos is a finitely complete, locally cartesian closed $\infty$-category equipped with a cumulative sequence of univalent morphisms classifying all morphisms. The proof extends the $\infty$-type theories of Nguyen and Uemura by univalent universes and builds on the fact that models of homotopy type theory present elementary $\infty$-toposes. As a byproduct, we obtain a complete proof of the corresponding result of Nguyen and Uemura for locally cartesian closed $\infty$-categories.
\end{abstract}
\section{Introduction}
\label{sect: introduction}

The \textit{internal language conjecture} of Kapulkin and Lumsdaine \cite[Conj. 3.7]{kapulkin_homotopy_2018} asserts that there is a diagram of functors
\[\begin{tikzcd}
	{\mathbf{CxlCat}_{\mathtt{HoTT}}} && {\mathbf{ElTop}_{\infty}} \\
	{\mathbf{CxlCat}_{\mathtt{Id},1,\Sigma,\Pi}} && {\mathbf{LCCC}_{\infty}} \\
	{\mathbf{CxlCat}_{\mathtt{Id},1,\Sigma}} && {\mathbf{Lex}_{\infty}}
	\arrow["{Cl_{\infty}^{\mathtt{HoTT}}}"', from=1-1, to=1-3]
	\arrow[from=1-1, to=2-1]
	\arrow[from=1-3, to=2-3]
	\arrow["{Cl_{\infty}^{\mathtt{Id},1,\Sigma,\Pi}}"', from=2-1, to=2-3]
	\arrow[from=2-1, to=3-1]
	\arrow[hook, from=2-3, to=3-3]
	\arrow["{Cl_{\infty}^{\mathtt{Id},1,\Sigma}}"', from=3-1, to=3-3]
\end{tikzcd}\]
in which the horizontal functors are Dwyer--Kan equivalences. The categories on the left are categories of contextual categories modelling dependent type theory with the indicated type formers, where $\mathtt{HoTT}$ stands for homotopy type theory, i.e. type theory with $\Sigma$-, $\Pi$-, and intensional identity types, function extensionality, and univalent universes. The $\infty$-categories on the right are the $\infty$-categories of finitely complete $\infty$-categories, of locally cartesian closed $\infty$-categories, and of elementary $\infty$-toposes. Each horizontal functor sends a model $\cC$ to its \textit{$\infty$-localisation} $\cC_{\infty}$ at the homotopy equivalences determined by the identity types, and the categories on the left are localised at the type-theoretic equivalences.

The bottom functor was shown to be a Dwyer--Kan equivalence by Nguyen and Uemura \cite[Thm. 6.2]{Nguyen_uemura_2025}, building on Kapulkin and Szumiło \cite{kapulkin_internal_2019}. Kapulkin \cite{kapulkin_locally_2017} showed that the middle functor takes values in $\mathbf{LCCC}_{\infty}$, and Nguyen and Uemura sketched in \cite[Thm. 6.25]{Nguyen_uemura_2025} a proof that it is a Dwyer--Kan equivalence, under an assumption on universes. For the top row, Apol and the author showed in \cite{apol_petrowitsch_2026} that the $\infty$-localisation of a model of HoTT is an elementary $\infty$-topos, i.e. a finitely complete, locally cartesian closed $\infty$-category with enough univalent morphisms \cite[Def. 6.1, Thm. 6.4]{apol_petrowitsch_2026}. In the present paper we show that the top functor is a Dwyer--Kan equivalence.

We regard the universes of a model of type theory as part of its \textit{structure}, so that morphisms of models preserve them strictly. Consequently, the $\infty$-localisation of the category of such models remembers the universes, and it is not equivalent to an $\infty$-category of elementary $\infty$-toposes in which univalent morphisms are not chosen and functors are not required to preserve them (Remark \ref{remark: hierarchy is structure}). We therefore work with the following notions. An \textit{elementary $\infty$-topos with a universe hierarchy} is a finitely complete, locally cartesian closed $\infty$-category $\cCi$ together with a sequence of univalent morphisms $p_n \colon \tilde{u}_n \to u_n$, $n \in \N$, such that the classes of pullbacks of the $p_n$ are closed under the type formers, each $p_n$ and each $u_n$ is classified by $p_{n+1}$, and every morphism is classified by some $p_n$ (Definition \ref{def: universe hierarchy infty cat}). Such hierarchies of universes already appear in \cite[Def.~3.2, 3.13]{apol_petrowitsch_2026}, and a closely related notion is used by Maruyama in \cite{maruyama_tripos_2026}, see Section \ref{sect: universe hierarchies}. Its underlying $\infty$-category is an elementary $\infty$-topos in the sense of \cite{apol_petrowitsch_2026}. On the type-theoretic side, $\CxlHoTT$ is the category of models of type theory with $\Sigma$-, $\Pi$-, and intensional identity types, the $\Pi$-$\eta$ rule, and function extensionality, together with a cumulative hierarchy of univalent universes $\cU_0 : \cU_1 : \cU_2 : \cdots$ in which every type lives in some universe, which is the convention of \cite{the_univalent_foundations_program_homotopy_2013} (Definition \ref{def: CxlCat HoTT} and Remark \ref{remark: syntax of IU}).

\begin{theorem*}[Theorem \ref{thm: internal language theorem}]
    Assume that there are sufficiently many inaccessible cardinals (Assumption \ref{assumption: universes}). Then the functor $\Cl \colon \CxlHoTT \to \ElTopinf$, which sends a model of HoTT to the $\infty$-localisation of its underlying category together with the images of its universes, induces an equivalence of $\infty$-categories
    $$L(\CxlHoTT) \simeq \ElTopinf$$
    between the localisation of $\CxlHoTT$ at the type-theoretic equivalences and the $\infty$-category of elementary $\infty$-toposes with a universe hierarchy.
\end{theorem*}

Along the way, we obtain a complete proof of the theorem of Nguyen and Uemura for the middle row (Theorem \ref{thm: internal language LCCC}), and we make explicit where the sketch in \cite[§6.2]{Nguyen_uemura_2025} requires additional arguments (Remark \ref{remark: comparison with Nguyen Uemura}).

\subsection*{Strategy}

We use the theory of $\infty$-type theories of Nguyen and Uemura \cite{Nguyen_uemura_2025}, which we extend by a notion of a cumulative hierarchy of univalent universes. Following \cite[§6]{Nguyen_uemura_2025}, we define three type theories and morphisms between them
$$\IU \xleftarrow{\ \tau\ } \IUi \xrightarrow{\ \gamma\ } \EU.$$
The first one, $\IU$, is an ordinary type theory whose models are the models of HoTT. The second one, $\IUi$, is the $\infty$-type theory which is freely generated by the same structure, and the third one, $\EU$, is obtained from $\IUi$ by forcing the identity types to be \textit{extensional}, that is, to coincide with the diagonals. We then show the following.

\begin{enumerate}
    \item The $\infty$-category of theories over $\EU$ is equivalent to $\ElTopinf$ (Theorem \ref{thm: theories over EU are elementary infinity toposes}). In such a theory, the univalence axiom for the internal universes turns into the statement that the morphisms classifying the types of a fixed universe level are univalent morphisms.
    \item The functor $\gamma_!\tau^*$ from theories over $\IU$ to theories over $\EU$ sends a model to its $\infty$-localisation together with the images of the universes (Theorem \ref{thm: gamma shriek is the localisation}). This uses the results of \cite{apol_petrowitsch_2026}.
    \item The functor $\gamma_!\tau^*$ exhibits $\ElTopinf$ as the localisation of the category of theories over $\IU$ (Theorem \ref{thm: internal language theorem}). The main ingredient is a coherence theorem (Theorem \ref{thm: coherence}) saying that the freely generated models of $\IUi$ are already models of $\IU$, which is proved using Shulman's strict univalent universes in type-theoretic model toposes \cite{shulman_all_2019}.
\end{enumerate}

A technical result that is used throughout, and which is only sketched in the proof of \cite[Lem. 6.17]{Nguyen_uemura_2025}, is that a morphism from any model into a model of the extensional theory is uniquely determined by its underlying functor between the categories of contexts, and that we can characterise the functors that arise in this way (Proposition \ref{prop: rigidity}). This rests on the fact that the space of pullback squares into a univalent morphism is empty or contractible (Section \ref{sect: squares into univalent maps}).

\subsection*{Relation to independent work of Maruyama}

While this paper was being completed, Maruyama posted a proof of a version of the internal language conjecture \cite{maruyama_2026}. The two works were carried out independently and prove related but distinct statements. Both build on \cite{apol_petrowitsch_2026}, both add closure under (relative) diagonals to its notion of a closed local class (cf. Remark \ref{remark: changes to AP}), and both assume an unbounded supply of inaccessible cardinals.

The main difference lies in the treatment of universes. In \cite{maruyama_2026}, having enough univalent universes is a property of a model, and morphisms of models need not preserve universes. Correspondingly, the $\infty$-categorical side consists of elementary $\infty$-toposes in the sense of Definition \ref{def: elementary infinity topos} (which is equivalent to the definition in \cite{maruyama_2026} by \cite[Prop. 2.2]{maruyama_2026}) with locally cartesian closed functors. A second result of \cite{maruyama_2026} matches models with a single specified universe with elementary $\infty$-toposes with a specified closed univalent classifier. Here, by contrast, a cumulative hierarchy of universes indexed by $\N$ and containing every type is part of the structure of a model and is preserved strictly by morphisms, and we work with the $\infty$-category $\ElTopinf$ of Definition \ref{def: infinity category of elementary infinity toposes}. Since the forgetful functor from $\ElTopinf$ to elementary $\infty$-toposes is neither full nor injective on equivalence classes of objects (Remark \ref{remark: hierarchy is structure}), the two main theorems concern different $\infty$-categories. As far as we can see, neither is a formal consequence of the other. In particular, \cite{maruyama_2026} treats the setting described in Remark \ref{remark: structure versus property}, which the methods of this paper do not reach directly.

The methods differ as well. Maruyama realises diagrams of elementary $\infty$-toposes directly by strict models built from Shulman's universes in simplicial presheaves, and computes mapping spaces via Dwyer--Kan hammocks. We instead extend the $\infty$-type theories of Nguyen and Uemura \cite{Nguyen_uemura_2025} by univalent universes. We identify the theories over the resulting extensional $\infty$-type theory with elementary $\infty$-toposes, and conclude by a coherence theorem and Cisinski's criterion. This approach also yields a complete proof of the result of Nguyen and Uemura for locally cartesian closed $\infty$-categories (Theorem \ref{thm: internal language LCCC}).

\subsection*{Relation to \cite{apol_petrowitsch_2026}}

We use the definitions and results of \cite{apol_petrowitsch_2026}, which we recall in Section \ref{sect: preliminaries}, with one change. We require \textit{closed} local classes to be closed under fibered diagonals, respectively under path objects in the case of tribes, in addition to the closure under composition and dependent products of \cite[Def. 4.11, Def. 5.7]{apol_petrowitsch_2026}. This corresponds to the universes being closed under identity types, and it is not a new condition. On the type-theoretic side, the universes of \cite{apol_petrowitsch_2026} are already required to be closed under identity types \cite[Def.~3.10]{apol_petrowitsch_2026}, \cite[Def.~B.2.1]{kapulkin_simplicial_2021}. On the $\infty$-categorical side, the universes in Shulman's proposed definition of an elementary $\infty$-topos \cite{shulman_elementary_2017} are closed under finite limits in each slice, which implies closure under fibered diagonals, and closure of universes under finite limits in this sense is also considered by Rasekh \cite[Def.~3.11, 3.12]{rasekh_theory_2022}. Closure under relative diagonals is also part of the closed bounded hierarchies of \cite[Def.~13]{maruyama_tripos_2026}. In \cite{apol_petrowitsch_2026} the condition was not included in the definition of a closed local class because the results proved there do not need it. Here it is needed for the identification of the theories over $\EU$ with elementary $\infty$-toposes with a universe hierarchy, since the identity types of the extensional theory $\EU$ are interpreted by fibered diagonals (Propositions \ref{prop: type structures on univalent arrows} and \ref{prop: extensional HoTT structures}). All results of \cite{apol_petrowitsch_2026} that we use remain valid with this change. We explain the necessary additional arguments in Remark \ref{remark: changes to AP}.

\subsection*{Outline}

In Section \ref{sect: preliminaries} we fix conventions and recall the definitions and results of \cite{apol_petrowitsch_2026} that we use. In Section \ref{sect: universe hierarchies} we discuss universe hierarchies, building on \cite{apol_petrowitsch_2026}, introduce the $\infty$-category $\ElTopinf$, and show that they are presented by $\pi$-tribes with a universe hierarchy. In Section \ref{sect: internal language} we recall the theory of $\infty$-type theories, introduce univalent universes in $\infty$-type theories, and prove step (1). In Section \ref{sect: establishing the equivalence} we carry out steps (2) and (3) and deduce the main theorem and the case of $\Pi$-types.

\tableofcontents
\section{Preliminaries on Univalence and Elementary $\infty$-Toposes}
\label{sect: preliminaries}

In this section we fix conventions and recall the definitions and results of \cite{apol_petrowitsch_2026} that we use. We refer to \cite{apol_petrowitsch_2026} for proofs and further background. The only deviation from \cite{apol_petrowitsch_2026} concerns the notion of a closed local class, see Definitions \ref{def: local class tribe} and \ref{def: local class infty cat} and Remark \ref{remark: changes to AP}.

Throughout, we fix a Grothendieck universe $\fU$ and call sets, categories, and $\infty$-categories \textit{small} if they belong to $\fU$. We write $\Spc$ for the $\infty$-category of small spaces and $\Catinf$ for the $\infty$-category of small $\infty$-categories. For an $\infty$-category $\cCi$ we write $\cCi^{\gpd}$ for its maximal subgroupoid. We denote by $\Lexinf$ the $\infty$-category of small finitely complete $\infty$-categories and finite limit preserving functors, and by $\LCCCinf$ its subcategory of small finitely complete, locally cartesian closed $\infty$-categories and locally cartesian closed functors, i.e. functors preserving finite limits and the right adjoints $\Pi_f$ to the pullback functors $f^*$.

\subsection{Tribes and their $\infty$-localisation}

We use Joyal's notion of a tribe \cite[Def. 3.1.6]{joyal_notes_2017} and of a $\pi$-tribe \cite[Def. 3.8.1]{joyal_notes_2017}, see \cite[Def. 2.1, 2.2]{apol_petrowitsch_2026}. A tribe $\cC$ is a fibration category in the sense of Brown \cite{brown_abstract_1973} whose weak equivalences are the homotopy equivalences, and we write
$$\gamma \colon \cC \to \cC_{\infty}$$
for its $\infty$-localisation at the homotopy equivalences \cite[§7.5]{cisinski_higher_2019}. We will use the following facts.
\begin{enumerate}
    \item The functor $\gamma$ can be chosen to be the identity on objects \cite[Rmk. 7.1.4]{cisinski_higher_2019}, it preserves the terminal object and pullbacks along fibrations, and $\cC_{\infty}$ has finite limits \cite[Prop. 7.5.6]{cisinski_higher_2019}. If $\cC$ is a $\pi$-tribe, then $\cC_{\infty}$ is locally cartesian closed \cite{kapulkin_locally_2017}, \cite[Thm. 6.3]{apol_petrowitsch_2026}.
    \item Every morphism $X \to Y$ of $\cC_{\infty}$ is homotopic to $\gamma(g)\gamma(s)^{-1}$ for a trivial fibration $s \colon X' \to X$ and a morphism $g \colon X' \to Y$ of $\cC$ \cite[Cor. 7.2.18 and (7.2.10.4)]{cisinski_higher_2019}. Every morphism of $\cC_{\infty}$ is equivalent in $\Fun(\Delta^1,\cC_{\infty})$ to the image of a fibration of $\cC$ \cite[proof of Cor. 5.16]{apol_petrowitsch_2026}.
    \item For every object $X$ of $\cC$, the fibrant slice $\cC/\!\!/X$ is a tribe, and $\gamma$ induces an equivalence $(\cC/\!\!/X)_{\infty} \simeq \cC_{\infty}/X$ \cite[Cor. 7.6.13]{cisinski_higher_2019}.
\end{enumerate}

\begin{proposition}[{\cite[Prop. 2.7]{apol_petrowitsch_2026}, \cite[Prop. 7.1.14]{cisinski_higher_2019}}]
\label{prop:adjoint functors derive adjoint functors unit/counit}
    Let $F \colon \cC \rightleftarrows \cD \colon G$ be an adjunction between exact functors of fibration categories with unit $\eta$ and counit $\epsilon$. Then there is an adjunction $F_{\infty} \colon \cC_{\infty} \rightleftarrows \cD_{\infty} \colon G_{\infty}$ between the $\infty$-localisations whose unit and counit are the images of $\eta$ and $\epsilon$ under the localisation functors.
\end{proposition}

\subsection{Univalence in type theory}
\label{sect: univalence in TT}

We use categorical models of dependent type theory in the sense of \cite[Appendix B]{kapulkin_simplicial_2021}, with the $\Sigma$-, $\Pi$-, and $\mathtt{Id}$-structures, the $\Pi$-$\eta$ rule, and function extensionality as in loc. cit., see \cite[§2, §3]{apol_petrowitsch_2026}.

\begin{definition}[{\cite[Def. 3.3]{apol_petrowitsch_2026}}]
\label{def: type of eauivalences}
    Let $f \colon A \to B$ be a function in a type theory with $\Sigma$-, $\Pi$-, and $\mathtt{Id}$-types. Define
    $$\mathtt{LInv}(f) :\equiv \textstyle\sum_{g \colon B \to A}\mathtt{Id}_{A \to A}(gf,1_A), \qquad \mathtt{RInv}(f) :\equiv \sum_{g \colon B \to A}\mathtt{Id}_{B \to B}(fg,1_B),$$
    $\mathtt{isEquiv}(f) :\equiv \mathtt{LInv}(f) \times \mathtt{RInv}(f)$ and $A \simeq B :\equiv \sum_{f \colon A \to B}\mathtt{isEquiv}(f)$.
\end{definition}

\begin{definition}[{\cite[Def. 3.4]{apol_petrowitsch_2026}}]
\label{def: univalence in type theory}
    A universe $U$ with decoding $\mathtt{El}$ is \textit{univalent} if for all $A,B : U$ the function $\mathtt{idToEquiv} \colon \mathtt{Id}_U(A,B) \to \mathtt{El}(A) \simeq \mathtt{El}(B)$ defined by identity elimination is an equivalence, i.e. if there is a term $A : U, B : U \vdash \mathtt{uvt}(A,B) : \mathtt{isEquiv}(\mathtt{idToEquiv}(A,B))$.
\end{definition}

\begin{definition}[{\cite[Def. 3.10, 3.11, 3.13]{apol_petrowitsch_2026}}]
\label{def: univalent universe in contextual category}
    A \textit{universe} in a categorical model $\cC$ is an object $U.\mathsf{El}$ of length two, i.e. a type $\mathsf{El}$ over a closed type $U$, with dependent projection $p_{\mathsf{El}} \colon U.\mathsf{El} \to U$. It is \textit{closed under the type constructors} if it satisfies the conditions of \cite[Def. B.2.1]{kapulkin_simplicial_2021}, and it \textit{satisfies the univalence axiom} if $\cC$ is equipped with a section witnessing Definition \ref{def: univalence in type theory} for $U$ and $\mathsf{El}$. The model $\cC$ has \textit{enough univalent universes} if every finite list of dependent projections is classified, via canonical pullbacks, by a single univalent universe closed under the type constructors.
\end{definition}

\subsection{Univalent fibrations and univalent tribes}
\label{sect: univalent tribs}

\begin{definition}[{\cite[Def. 4.10, Lem. 4.6]{apol_petrowitsch_2026}}]
    A fibration $p \colon E \to B$ in a $\pi$-tribe is \textit{univalent} if the canonical morphism $\delta_E \colon B \to \myuline{\mathsf{Eq}}_B(E)$ into the object of fiberwise homotopy equivalences is a homotopy equivalence. This does not depend on the choice of the object of equivalences.
\end{definition}

\begin{definition}[{Cf. \cite[Def. 4.11, 4.12, 4.13]{apol_petrowitsch_2026}}]
\label{def: local class tribe}
    Let $\cC$ be a $\pi$-tribe. A class $S$ of fibrations of $\cC$ is a \textit{local class} if it is closed under pullback. A local class is \textit{closed} if it is closed under composition, if for all $f,g \in S$ we have $\Pi_f(g) \in S$, and if it is \textit{closed under path objects}, meaning that every $f \colon X \to Y$ in $S$ admits a path object factorisation $X \to P_f \to X \times_Y X$ of its fibered diagonal in $\cC/\!\!/Y$ with $P_f \to X \times_Y X$ in $S$. For a fibration $p$ we write $S_p$ for the local class of pullbacks of $p$.
\end{definition}

\begin{definition}[{Cf. \cite[Def. 4.13]{apol_petrowitsch_2026}}]
\label{def: enough univalent fibs tribe}
    A $\pi$-tribe has \textit{enough univalent fibrations} if for every fibration $f$ there is a univalent fibration $p$ with $f \in S_p$ and such that $S_p$ is closed.
\end{definition}

\begin{proposition}[{\cite[Prop. 4.27]{apol_petrowitsch_2026}}]
\label{prop: univalent universe is univalent fibration}
    If $U.\mathsf{El}$ is a universe in a categorical model with $\Sigma$-, $\Pi$-, and $\mathtt{Id}$-structure, satisfying the $\Pi$-$\eta$ rule and function extensionality, and $U.\mathsf{El}$ satisfies the univalence axiom, then $p_{\mathsf{El}} \colon U.\mathsf{El} \to U$ is a univalent fibration.
\end{proposition}

\subsection{Univalent morphisms in $\infty$-categories}
\label{sect: univalence in infinity-categories}

For objects $a,b$ of a finitely complete, cartesian closed $\infty$-category, there is an object $\mathsf{BiInv}(a,b)$ of bi-invertible maps with a projection to the exponential $\myuline{\mathpzc{Map}}(a,b)$ \cite[Constr. 5.2]{apol_petrowitsch_2026}. Applying this in slices, we obtain for every morphism $p \colon e \to b$ of a finitely complete, locally cartesian closed $\infty$-category an \textit{object of equivalences} $\myuline{\mathpzc{Eq}}(p) \to b \times b$ together with a morphism $|id| \colon b \to \myuline{\mathpzc{Eq}}(p)$ over the diagonal corresponding to the identity of $e$.

\begin{proposition}[{\cite[Prop. 5.4]{apol_petrowitsch_2026}}]
\label{proposition: projection from equivalence (biinv) to hom is monomorphism  infinity category}
    The projection $\mathsf{BiInv}(a,b) \to \myuline{\mathpzc{Map}}(a,b)$ is a monomorphism.
\end{proposition}

\begin{proposition}[{\cite[Prop. 5.5]{apol_petrowitsch_2026}}]
\label{prop: right fibration of equivalences is always representable}
    In a finitely complete, cartesian closed $\infty$-category, $\mathsf{BiInv}(a,b)$ represents the right fibration of equivalences between $a$ and $b$, i.e. the subfibration of $\myuline{\mathpzc{Map}}(a,b)$ whose fiber over $x$ consists of the equivalences $x \times a \to x \times b$ over $x$. Consequently, in a finitely complete, locally cartesian closed $\infty$-category, the right fibration of equivalences of any morphism $p$ is represented by $\myuline{\mathpzc{Eq}}(p)$.
\end{proposition}

\begin{definition}[{\cite[Def. 5.6]{apol_petrowitsch_2026}; cf. \cite[Prop. 3.8]{gepner_univalence_2017}}]
\label{def: univalence in infinity category1}
    A morphism $p \colon e \to b$ in an $\infty$-category $\cCi$ is \textit{univalent} if the canonical map from $\cCi/b$ to the right fibration of equivalences between the two pullbacks of $p$ to $b \times b$ is an equivalence of right fibrations over $\cCi/b \times b$. In a finitely complete, locally cartesian closed $\infty$-category this is the case if and only if $|id| \colon b \to \myuline{\mathpzc{Eq}}(p)$ is an equivalence.
\end{definition}

\begin{definition}[{Cf. \cite[Def. 5.7, 5.8, 5.9]{apol_petrowitsch_2026}}]
\label{def: local class infty cat}
    A \textit{local class} in an $\infty$-category $\cCi$ is a class of morphisms closed under pullback. A local class $S$ in a finitely complete, locally cartesian closed $\infty$-category is \textit{closed} if it is closed under composition and under fibered diagonals, and if $\Pi_f(g) \in S$ for all $f,g \in S$. For a morphism $p$ we write $S_p$ for the local class of pullbacks of $p$. The $\infty$-category $\cCi$ has \textit{enough univalent morphisms} if for every morphism $f$ there is a univalent morphism $p$ with $f \in S_p$ such that $S_p$ is closed.
\end{definition}

For a local class $S$ in an $\infty$-category $\cCi$ we write $\cO_{\cCi}^{(S)}$ for the subcategory of $\Fun(\Delta^1,\cCi)$ spanned by the morphisms in $S$ and the pullback squares between them, and $(\cCi/c)^{\gpd,S}$ for the full subgroupoid of $(\cCi/c)^{\gpd}$ spanned by the morphisms in $S$ \cite[Def. 5.10]{apol_petrowitsch_2026}.

\begin{proposition}[{\cite[Prop. 5.11]{apol_petrowitsch_2026}; cf. \cite[Prop. 3.8]{gepner_univalence_2017} in the presentable case}]
\label{prop: different characterisations of univalence in infty-cat}
    For a morphism $p \colon e \to b$ in an $\infty$-category $\cCi$ the following are equivalent.
    \begin{enumerate}
        \item $p$ is univalent.
        \item For every object $x$ the map $\Map_{\cCi}(x,b) \to (\cCi/x)^{\gpd,S_p}$ given by pulling back $p$ is an equivalence.
        \item $p$ is a terminal object of $\cO_{\cCi}^{(S_p)}$.
    \end{enumerate}
\end{proposition}

\begin{theorem}[{\cite[Thm. 5.15]{apol_petrowitsch_2026}}]
\label{theorem: univalence in a tribe implies univalence in infinity-cat}
    If $p$ is a univalent fibration in a $\pi$-tribe $\cC$, then $\gamma(p)$ is a univalent morphism of $\cC_{\infty}$.
\end{theorem}

\begin{corollary}[{Cf. \cite[Cor. 5.16]{apol_petrowitsch_2026}}]
\label{thm: tribe enough universal families then localisation enough univalent morphisms}
    If $\cC$ is a $\pi$-tribe with enough univalent fibrations, then $\cC_{\infty}$ has enough univalent morphisms. More precisely, for every univalent fibration $p$ of $\cC$ such that $S_p$ is closed, $\gamma(p)$ is univalent and $S_{\gamma(p)}$ is closed, and every morphism of $\cC_{\infty}$ is equivalent to $\gamma(f)$ for a fibration $f$ of $\cC$.
\end{corollary}

\subsection{Elementary $\infty$-toposes}

\begin{definition}[{Cf. \cite[Def. 6.1]{apol_petrowitsch_2026}}]
\label{def: elementary infinity topos}
    An \textit{elementary $\infty$-topos} is a finitely complete, locally cartesian closed $\infty$-category with enough univalent morphisms in the sense of Definition \ref{def: local class infty cat}.
\end{definition}

For other proposed definitions of elementary $\infty$-toposes, see \cite{rasekh_theory_2022} and \cite{shulman_towards_2018}. We follow \cite{apol_petrowitsch_2026}.

\begin{theorem}[{\cite[Thm. 6.2]{apol_petrowitsch_2026}}]
\label{theorem: every elementary infinity topos has subobject classifiers}
    Let $\cCi$ be an elementary $\infty$-topos. For every univalent morphism $p$ of $\cCi$ such that $S_p$ is closed there is a subobject classifier $\omega_p$ classifying the monomorphisms in $S_p$.
\end{theorem}

\begin{theorem}[{\cite[Thm. 6.3, 6.4]{apol_petrowitsch_2026}}]
\label{theorem: nice tribes present elementary infinity topoi}
    If $\cC$ is a $\pi$-tribe with enough univalent fibrations, then $\cC_{\infty}$ is an elementary $\infty$-topos.
\end{theorem}

\begin{theorem}[{\cite[Cor. 4.28, Thm. 6.4]{apol_petrowitsch_2026}}]
\label{thm: categorical models present infty toposes}
    Let $\cC$ be a categorical model of dependent type theory with $\Sigma$-, $\Pi$-, and $\mathtt{Id}$-structures, satisfying the $\Pi$-$\eta$ rule and function extensionality, with enough univalent universes closed under all type constructors. Then $\cC$ is a $\pi$-tribe with enough univalent fibrations, and $\cC_{\infty}$ is an elementary $\infty$-topos.
\end{theorem}

\begin{theorem}[{\cite[Thm. 6.5]{apol_petrowitsch_2026}}]
\label{thm: pushout types give finite colimits}
    If $\cC$ is a categorical model of dependent type theory with homotopy pushouts and $0$-types, then $\cC_{\infty}$ has all finite colimits.
\end{theorem}

\begin{remark}
\label{remark: changes to AP}
    The definitions of a closed local class in \cite[Def. 4.11, 5.7]{apol_petrowitsch_2026} only require closure under composition and $\Pi$. We additionally require closure under path objects, respectively fibered diagonals, in Definitions \ref{def: local class tribe} and \ref{def: local class infty cat}. Type-theoretically, this says that a universe is closed under identity types, in addition to $\Sigma$- and $\Pi$-types. This condition is not new. For instance, the same closure condition, under the name of closure under relative diagonals, also appears in \cite[Def.~13]{maruyama_tripos_2026}, see the introduction for further references. We assume the results of \cite{apol_petrowitsch_2026} with this modification, which affects them as follows.
    \begin{enumerate}
        \item Since the modified notion of an elementary $\infty$-topos is stronger, every elementary $\infty$-topos in the sense of Definition \ref{def: elementary infinity topos} is one in the sense of \cite[Def. 6.1]{apol_petrowitsch_2026}. Theorem \ref{theorem: every elementary infinity topos has subobject classifiers} therefore holds as stated.
        \item In Theorem \ref{thm: categorical models present infty toposes}, i.e. in \cite[Cor. 4.28]{apol_petrowitsch_2026}, one additionally has to show that the class $S_{p_{\mathsf{El}}}$ of pullbacks of a universe is closed under path objects. Since the universe is closed under the $\mathtt{Id}$-structure, the identity context of a dependent projection in $S_{p_{\mathsf{El}}}$ is again classified by $U.\mathsf{El}$, and the identity contexts provide fibered path objects.
        \item In Corollary \ref{thm: tribe enough universal families then localisation enough univalent morphisms}, i.e. in \cite[Cor. 5.16]{apol_petrowitsch_2026}, one additionally has to show that $S_{\gamma(p)}$ is closed under fibered diagonals. This follows from the closure of $S_p$ under path objects. If $f \colon X \to Y$ is in $S_p$ with a path object factorisation $X \xrightarrow{r} P_f \to X \times_Y X$ whose second morphism is in $S_p$, then since $\gamma$ preserves the pullback $X \times_Y X$ and inverts the homotopy equivalence $r$, the fibered diagonal of $\gamma(f)$ is equivalent to the image of $P_f \to X \times_Y X$. The same argument is given in detail in the proof of Theorem \ref{theorem: tribe with hierarchy presents topos with hierarchy} below. Theorem \ref{theorem: nice tribes present elementary infinity topoi} then follows as in \cite{apol_petrowitsch_2026}.
    \end{enumerate}
\end{remark}

\section{Universe Hierarchies}
\label{sect: universe hierarchies}

In Definition \ref{def: elementary infinity topos} the existence of univalent morphisms is a \textit{property} of an $\infty$-category, in the sense that for every morphism there merely exists some univalent morphism classifying it. This is sufficient for the results of \cite{apol_petrowitsch_2026}. In this paper, however, we treat the universes of a model of type theory as part of its \textit{structure}. That is, a model comes with chosen universes, every type is assigned to one of them, and morphisms of models preserve the universes. In order to compare the homotopy theory of models of HoTT with elementary $\infty$-toposes in Section \ref{sect: establishing the equivalence}, we therefore have to remember which univalent morphisms of an elementary $\infty$-topos play the role of the universes. We do this in the simplest possible way, following \cite[§1.3]{the_univalent_foundations_program_homotopy_2013}, where the universes form a hierarchy $\cU_0 : \cU_1 : \cU_2 : \dots$ indexed by the natural numbers, which is cumulative in the sense that every type in $\cU_n$ is also a type in $\cU_{n+1}$, and in which every type lives in some universe. Hierarchies of univalent morphisms in $\infty$-categories that are based on such hierarchies of universes in type theory have already been used in the literature, for instance in \cite{apol_petrowitsch_2026} and in Maruyama's work on higher triposes \cite{maruyama_tripos_2026}, as we explain below.

As spelled out in \cite[Def.~1.4.14, Thm.~1.4.15]{kapulkin_simplicial_2021}, the categorical counterpart of a universe lying in a larger universe consists of two pullback conditions on their generic families. If $p_n \colon \tilde{u}_n \to u_n$ denotes the generic family of $\cU_n$ and $S_{p_n}$ the local class of its pullbacks, the types of $\cU_n$ correspond to the morphisms in $S_{p_n}$. Then $\cU_n : \cU_{n+1}$ amounts to the morphism $u_n \to 1$ being a pullback of $p_{n+1}$, and cumulativity amounts to $p_n$ being a pullback of $p_{n+1}$ along a morphism $u_n \to u_{n+1}$. Since local classes are closed under pullback, the latter is equivalent to $S_{p_n} \subseteq S_{p_{n+1}}$. These are conditions (U4) and (U3) of Definition \ref{def: universe hierarchy infty cat} below. Similarly, closure of $\cU_n$ under the unit type, $\Sigma$-types, identity types, and $\Pi$-types corresponds to $S_{p_n}$ containing the identity of the terminal object and being closed under composition, fibered diagonals, and pushforward. Together with univalence, this gives conditions (U1) and (U2), which are those of \cite[Def.~6.1]{apol_petrowitsch_2026}, up to the modification of closed local classes explained in Remark \ref{remark: changes to AP}. Finally, the requirement that every type lives in some universe becomes condition (U5), which is the condition of having sufficient universes in \cite[Def.~3.4]{rasekh_theory_2022}.

Sequences of universes of this kind already appear in \cite{apol_petrowitsch_2026}. A type theory with enough universes \cite[Def.~3.2]{apol_petrowitsch_2026}, following \cite[§6.2]{rijke_introduction_2022}, and a categorical model with enough universes \cite[Def.~3.13]{apol_petrowitsch_2026} come with an induced sequence $\cU_0, \cU_1, \dots$, where $\cU_{n+1}$ is chosen such that $\cU_n \to 1$ and $\cU_n.\mathsf{El}_n \to \cU_n$ are pullbacks of its generic family. The induced maps $\cU_n \to \cU_{n+1}$ and their images in the $\infty$-localisation, which form the corresponding sequence of univalent morphisms there, are used in \cite[Def.~3.15, Lem.~4.29, Thm.~6.4]{apol_petrowitsch_2026} to formulate propositional resizing and to treat subobject classifiers in $\infty$-categories. In particular, under propositional resizing every monomorphism in the $\infty$-localisation is a pullback of a single subobject classifier \cite[Thm.~6.4]{apol_petrowitsch_2026}.

In \cite[Def.~13]{maruyama_tripos_2026}, these are called closed bounded hierarchies of univalent universes. As in Definition \ref{def: universe hierarchy infty cat}, every level is the class of morphisms classified by a chosen univalent family, as in (U1), and it contains all identities and is closed under composition, relative diagonals, and dependent products, as in (U2). Moreover, the levels are cumulative and exhaustive, as in (U3) and (U5), and the inclusion of one level into a larger one induces a morphism of universes along which the smaller universal family is a pullback of the larger one \cite[Thm.~14]{maruyama_tripos_2026}, which for consecutive levels is (U3). Finally, the hierarchy is part of the structure and is preserved by morphisms \cite[§3.2]{maruyama_tripos_2026}, as for the logical functors of Definition \ref{def: infinity category of elementary infinity toposes} below. The differences are that Maruyama indexes the levels by a directed set and does not require a universe to lie in the next level, that the ambient $\infty$-categories are exact and the levels are in addition closed under image inclusions, that the morphisms of the $i$-th level are $n_i$-truncated for some finite $n_i \geq -1$, and that there is a distinguished level consisting of all monomorphisms. We only assume finite limits and local cartesian closure and impose no truncation bound. For instance, the $\infty$-category of spaces in Remark \ref{remark: hierarchy is structure} carries a universe hierarchy, although already $u_0$ is not $n$-truncated for any $n$. In addition, since there is no level of all monomorphisms, a universe hierarchy only provides subobject classifiers for the monomorphisms of each level (Proposition \ref{prop: hierarchy gives elementary infinity topos}).

\begin{definition}[Cf.~{\cite[Def.~3.2, 3.13]{apol_petrowitsch_2026}}, {\cite[Def.~13]{maruyama_tripos_2026}}]
\label{def: universe hierarchy infty cat}
    Let $\cCi$ be a finitely complete and locally cartesian closed $\infty$-category. A \textit{universe hierarchy} on $\cCi$ is a sequence $\mathfrak{p} = (p_n \colon \tilde{u}_n \to u_n)_{n \in \N}$ of morphisms of $\cCi$ such that, writing $S_n := S_{p_n}$ for the local class of pullbacks of $p_n$, the following conditions hold for all $n \in \N$:
    \begin{enumerate}
        \item[(U1)] $p_n$ is univalent.
        \item[(U2)] $S_n$ is a closed local class in the sense of Definition \ref{def: local class infty cat}, and $S_n$ contains the identity of the terminal object (hence all equivalences of $\cCi$).
        \item[(U3)] $p_n \in S_{n+1}$.
        \item[(U4)] The morphism $u_n \to 1$ is in $S_{n+1}$.
        \item[(U5)] Every morphism of $\cCi$ lies in $S_m$ for some $m \in \N$.
    \end{enumerate}
    We call the pair $(\cCi,\mathfrak{p})$ an \textit{elementary $\infty$-topos with a universe hierarchy}.
\end{definition}

Next we record a rigidity property of univalent morphisms that will be used repeatedly. Recall from Proposition \ref{prop: different characterisations of univalence in infty-cat} that a univalent morphism $q$ is a terminal object of the $\infty$-category $\cO_{\cCi}^{(S_q)}$ of pullbacks of $q$ and pullback squares between them.

\begin{lemma}[Cf.~{\cite[Prop.~5.11]{apol_petrowitsch_2026}}, {\cite[Prop.~3.8 and proof of Thm.~3.9]{gepner_univalence_2017}}]
\label{lemma: squares into univalent morphism are unique}
    Let $q \colon e \to b$ be a univalent morphism in an $\infty$-category $\cDi$ with pullbacks and let $f$ be any morphism of $\cDi$. Then,
    \begin{enumerate}
        \item the space of pullback squares from $f$ to $q$, i.e. the union of those path components of $\mathpzc{Map}_{\mathpzc{Fun}(\Delta^1,\cDi)}(f,q)$ that consist of pullback squares, is contractible if $f \in S_q$ and empty otherwise.
        \item the space of equivalences $f \simeq q$ in $\mathpzc{Fun}(\Delta^1,\cDi)$ is either empty or contractible.
    \end{enumerate}
\end{lemma}

\begin{proof}
    A pullback square from $f$ to $q$ exists if and only if $f \in S_q$. In that case, the space of pullback squares from $f$ to $q$ is the mapping space $\mathpzc{Map}_{\cO_{\cDi}^{(S_q)}}(f,q)$, which is contractible since $q$ is terminal in $\cO_{\cDi}^{(S_q)}$ by Proposition \ref{prop: different characterisations of univalence in infty-cat}. This shows (1). For (2), observe that an equivalence $f \simeq q$ in $\mathpzc{Fun}(\Delta^1,\cDi)$ is a commutative square whose horizontal morphisms are equivalences. In particular, it is a pullback square. Moreover, being an equivalence is invariant under homotopy, so the space of equivalences $f \simeq q$ is a union of path components of the space of pullback squares from $f$ to $q$, hence empty or contractible by (1).
\end{proof}

By Lemma \ref{lemma: squares into univalent morphism are unique}, the pullback squares witnessing (U3) and (U4) in Definition \ref{def: universe hierarchy infty cat} are unique up to a contractible space of choices, so that no further data is hidden in these conditions.

\begin{proposition}[Cf.~{\cite[Def.~6.1, Thm.~6.2]{apol_petrowitsch_2026}}]
\label{prop: hierarchy gives elementary infinity topos}
    If $(\cCi, \mathfrak{p})$ is an elementary $\infty$-topos with a universe hierarchy, then $\cCi$ is an elementary $\infty$-topos in the sense of Definition \ref{def: elementary infinity topos}. In particular, for every $n \in \N$ there is a subobject classifier $\omega_{p_n}$ classifying the monomorphisms of $S_n$.
\end{proposition}

\begin{proof}
    Given a morphism $f$, choose $n$ with $f \in S_n$ by (U5). Then $p_n$ is univalent by (U1) and $S_n$ is a closed local class by (U2). The second claim is Theorem \ref{theorem: every elementary infinity topos has subobject classifiers}.
\end{proof}

Next we define the morphisms. Recall that a functor between finitely complete and locally cartesian closed $\infty$-categories is \textit{locally cartesian closed} if it preserves finite limits and commutes with the right adjoints $\Pi_f$ of the pullback functors. We denote by $\mathbf{LCCC}_{\infty}$ the $\infty$-category of small finitely complete locally cartesian closed $\infty$-categories and locally cartesian closed functors.

\begin{definition}[Cf.~{\cite[§3.2]{maruyama_tripos_2026}}]
\label{def: infinity category of elementary infinity toposes}
    Let $(\cCi,\mathfrak{p})$ and $(\cDi,\mathfrak{q})$ be elementary $\infty$-toposes with universe hierarchies. A locally cartesian closed functor $F \colon \cCi \to \cDi$ is \textit{logical} if $F(p_n) \simeq q_n$ in $\mathpzc{Fun}(\Delta^1,\cDi)$ for all $n \in \N$.

    Let $\Phi \colon \mathbf{LCCC}_{\infty} \to \mathbf{Spc}$ be the functor sending $\cCi$ to the space $\prod_{n \in \N} \mathpzc{Fun}(\Delta^1,\cCi)^{\mathsf{gpd}}$ of sequences of morphisms of $\cCi$, and let $\int \Phi \to \mathbf{LCCC}_{\infty}$ be the left fibration classified by $\Phi$. We define $\mathbf{ElTop}_{\infty}$ to be the full subcategory of $\int \Phi$ spanned by the pairs $(\cCi,\mathfrak{p})$ for which $\mathfrak{p}$ is a universe hierarchy on $\cCi$.
\end{definition}

\begin{proposition}
\label{prop: mapping spaces of ElTop}
    Let $(\cCi,\mathfrak{p})$ and $(\cDi,\mathfrak{q})$ be objects of $\mathbf{ElTop}_{\infty}$. The forgetful map
    $$\mathpzc{Map}_{\mathbf{ElTop}_{\infty}}((\cCi,\mathfrak{p}),(\cDi,\mathfrak{q})) \to \mathpzc{Map}_{\mathbf{LCCC}_{\infty}}(\cCi,\cDi)$$
    is $(-1)$-truncated and its image consists of the logical functors. Every logical functor $F$ satisfies $F(S_{p_n}) \subseteq S_{q_n}$ for all $n$. Moreover, the forgetful functor $\mathbf{ElTop}_{\infty} \to \mathbf{LCCC}_{\infty}$ is conservative.
\end{proposition}

\begin{proof}
    By the construction of the left fibration $\int \Phi$, the fiber of the forgetful map over a locally cartesian closed functor $F$ is the space of paths from $F(\mathfrak{p})$ to $\mathfrak{q}$ in $\Phi(\cDi)$, that is, the product over all $n$ of the spaces of equivalences $F(p_n) \simeq q_n$ in $\mathpzc{Fun}(\Delta^1,\cDi)$. Since $q_n$ is univalent, each of these spaces is empty or contractible by Lemma \ref{lemma: squares into univalent morphism are unique}. Thus, the fiber is contractible if $F$ is logical and empty otherwise. Since $F$ preserves pullbacks, it sends pullbacks of $p_n$ to pullbacks of $F(p_n) \simeq q_n$. Finally, if a logical functor $F$ is an equivalence of $\infty$-categories, then any inverse $G$ of $F$ is locally cartesian closed and $G(q_n) \simeq GF(p_n) \simeq p_n$, so $G$ is logical and $F$ is an equivalence in $\mathbf{ElTop}_{\infty}$.
\end{proof}

\begin{remark}
\label{remark: hierarchy is structure}
    The forgetful functor from $\mathbf{ElTop}_{\infty}$ to the full subcategory of $\mathbf{LCCC}_{\infty}$ spanned by the elementary $\infty$-toposes in the sense of Definition \ref{def: elementary infinity topos} is faithful by Proposition \ref{prop: mapping spaces of ElTop}, but in general it is neither full nor injective on equivalence classes of objects, and thus a universe hierarchy is a genuine additional structure. For the latter, suppose that our ambient Grothendieck universe contains inaccessible cardinals $\kappa_0 < \kappa_1 < \dots$ and let $\cCi$ be the $\infty$-category of spaces which are $\kappa_n$-small for some $n$. Let $p_n$ be the universal $\kappa_n$-small fibration, whose codomain $u_n$ is the space of $\kappa_n$-small spaces. One checks that $\mathfrak{p} = (p_n)_{n \in \N}$ is a universe hierarchy on $\cCi$, and then so is the shifted sequence $\mathfrak{p}' = (p_{n+1})_{n \in \N}$. An equivalence $(\cCi,\mathfrak{p}) \simeq (\cCi,\mathfrak{p}')$ in $\mathbf{ElTop}_{\infty}$ would be an autoequivalence $F$ of $\cCi$ with $F(u_0) \simeq u_1$. But any autoequivalence $F$ preserves the terminal object and hence induces bijections $\pi_0\mathpzc{Map}(1,x) \cong \pi_0\mathpzc{Map}(1,F(x))$ for all objects $x$, whereas $u_0$ has $\kappa_0$ many path components and $u_1$ has $\kappa_1$ many.

    This phenomenon is forced as soon as morphisms of models are required to preserve the universes. Such a morphism sends the $n$-th universe to the $n$-th universe, so the homotopy theory of these models necessarily distinguishes $(\cCi,\mathfrak{p})$ from $(\cCi,\mathfrak{p}')$. For this reason, the internal language theorem of Section \ref{sect: establishing the equivalence} is a statement about $\mathbf{ElTop}_{\infty}$ as defined in Definition \ref{def: infinity category of elementary infinity toposes}.

    We also note that the index set $\N$ could be replaced by any other fixed linearly ordered set of levels without changing any of the arguments below. What cannot be avoided in our approach is that the set of levels is fixed in advance and that the universes are part of the structure. In particular, the mere existence of a common univalent morphism classifying any given finite list of morphisms (which follows, for instance, from \cite[Def.~3.4, Lem.~3.9]{rasekh_theory_2022}), which is the categorical counterpart of having enough universes in the sense of Section \ref{sect: univalence in TT}, also produces a sequence of univalent morphisms satisfying (U1)--(U4) by an inductive choice as in \cite[Def.~3.2, 3.13]{apol_petrowitsch_2026}, but this choice is not canonical and the resulting sequence need not satisfy (U5).
\end{remark}

We now give the corresponding notion for tribes and show that it is preserved by the $\infty$-localisation. For a fibration $f \colon X \to Y$ in a tribe $\cC$, a \textit{fibered path object} of $f$ is a path object $X \to P_f \to X \times_Y X$ of $f$ in the fibrant slice $\cC/\!\!/Y$. For a local class $S$ of fibrations, being closed under path objects (Definition \ref{def: local class tribe}) means that every $f \in S$ admits a fibered path object whose fibration $P_f \to X \times_Y X$ is in $S$.

\begin{definition}[Cf.~{\cite[Def.~4.13]{apol_petrowitsch_2026}}]
\label{def: universe hierarchy tribe}
    Let $\cC$ be a $\pi$-tribe. A \textit{universe hierarchy} on $\cC$ is a sequence $(p_n \colon E_n \to B_n)_{n \in \N}$ of fibrations of $\cC$ such that for all $n \in \N$:
    \begin{enumerate}
        \item[(T1)] $p_n$ is a univalent fibration.
        \item[(T2)] $S_{p_n}$ is a closed local class in the sense of Definition \ref{def: local class tribe} and contains the identity of the terminal object.
        \item[(T3)] $p_n \in S_{p_{n+1}}$.
        \item[(T4)] The fibration $B_n \to 1$ is in $S_{p_{n+1}}$.
        \item[(T5)] Every fibration of $\cC$ lies in $S_{p_m}$ for some $m \in \N$.
    \end{enumerate}
\end{definition}

Clearly, a $\pi$-tribe with a universe hierarchy has enough univalent fibrations in the sense of Definition \ref{def: enough univalent fibs tribe}.

\begin{lemma}[{Cf. \cite[§2, proofs of Cor. 5.16 and Thm. 5.33]{apol_petrowitsch_2026}}]
\label{lemma: morphisms in localisation of tribe are represented}
    Let $\cC$ be a tribe with localisation functor $\gamma \colon \cC \to \cC_{\infty}$.
    \begin{enumerate}
        \item For all objects $X$ and $Y$ of $\cC$, every morphism $X \to Y$ in $\cC_{\infty}$ is homotopic to $\gamma(f)$ for some morphism $f \colon X \to Y$ of $\cC$.
        \item Let $p \colon E \to B$ be a fibration in $\cC$ and let $g \colon a \to X$ be a morphism of $\cC_{\infty}$ which is a pullback of $\gamma(p)$, where $X$ is an object of $\cC$. Then there is a morphism $c \colon X \to B$ in $\cC$ such that $g \simeq \gamma(c^*p)$ in $\cC_{\infty}/X$.
    \end{enumerate}
\end{lemma}

\begin{proof}
    For (1), every morphism $X \to Y$ in $\cC_{\infty}$ is homotopic to $\gamma(g)\gamma(s)^{-1}$ for a trivial fibration $s$ \cite[§2]{apol_petrowitsch_2026}, and $\gamma(s)^{-1} \simeq \gamma(t)$ for a section $t$ of $s$ \cite[Cor. 3.4.7]{joyal_notes_2017}, as in the proof of \cite[Thm. 5.33]{apol_petrowitsch_2026}. Then (2) follows by applying (1) to a classifying morphism $X \to B$ of $g$, since $\gamma$ preserves pullbacks along fibrations.
\end{proof}

\begin{theorem}[Cf.~{\cite[Cor.~5.16, Thm.~6.3]{apol_petrowitsch_2026}}]
\label{theorem: tribe with hierarchy presents topos with hierarchy}
    Let $\cC$ be a $\pi$-tribe with a universe hierarchy $(p_n)_{n \in \N}$ and let $\gamma \colon \cC \to \cC_{\infty}$ be the localisation functor. Then $(\gamma(p_n))_{n \in \N}$ is a universe hierarchy on $\cC_{\infty}$. Moreover, a morphism of $\cC_{\infty}$ lies in $S_{\gamma(p_n)}$ if and only if it is equivalent in $\mathpzc{Fun}(\Delta^1,\cC_{\infty})$ to $\gamma(f)$ for some $f \in S_{p_n}$.
\end{theorem}

\begin{proof}
    The $\infty$-category $\cC_{\infty}$ is finitely complete and locally cartesian closed by Theorem \ref{theorem: nice tribes present elementary infinity topoi}. Since $\gamma$ preserves pullbacks along fibrations, we have $\gamma(S_{p_n}) \subseteq S_{\gamma(p_n)}$. Conversely, since $\gamma$ is the identity on objects, every morphism of $S_{\gamma(p_n)}$ is of the form $g \colon a \to X$ for an object $X$ of $\cC$, and by Lemma \ref{lemma: morphisms in localisation of tribe are represented} it is equivalent over $X$ to $\gamma(f)$ for some $f \in S_{p_n}$. This shows the last claim, and we will use it freely in the remainder of the proof.

    (U1) holds by Theorem \ref{theorem: univalence in a tribe implies univalence in infinity-cat}. For (U2), the identity of the terminal object is in $S_{\gamma(p_n)}$ because it is the image of the identity of the terminal object of $\cC$. Let $g_1 \colon a \to b$ and $g_2 \colon b \to c$ be composable morphisms in $S_{\gamma(p_n)}$. Then $g_2$ is equivalent to $\gamma(f_2)$ for some $f_2 \colon Y \to Z$ in $S_{p_n}$. Transporting $g_1$ along the equivalence $b \simeq Y$, we obtain a morphism with codomain $Y$ which is again a pullback of $\gamma(p_n)$ and hence equivalent over $Y$ to $\gamma(f_1)$ for some $f_1 \colon X \to Y$ in $S_{p_n}$. Thus $g_2g_1$ is equivalent to $\gamma(f_2f_1)$ and $f_2f_1 \in S_{p_n}$ since $S_{p_n}$ is closed under composition. In the same way, for $g_1 \colon a \to b$ and $g_2 \colon z \to a$ in $S_{\gamma(p_n)}$ we find $f_1 \colon X \to Y$ and $f_2 \colon Z \to X$ in $S_{p_n}$ with $g_i \simeq \gamma(f_i)$ compatibly, and $\Pi_{g_1}(g_2) \simeq \gamma(\Pi_{f_1}(f_2))$ by Proposition \ref{prop:adjoint functors derive adjoint functors unit/counit} applied to the adjunction $f_1^* \dashv \Pi_{f_1}$ between the fibrant slices together with the equivalences $(\cC/\!\!/X)_{\infty} \simeq \cC_{\infty}/X$ and $(\cC/\!\!/Y)_{\infty} \simeq \cC_{\infty}/Y$ of \cite[Cor. 7.6.13]{cisinski_higher_2019}. Since $\Pi_{f_1}(f_2) \in S_{p_n}$, we get $\Pi_{g_1}(g_2) \in S_{\gamma(p_n)}$. For fibered diagonals, let $g \in S_{\gamma(p_n)}$ be equivalent to $\gamma(f)$ for $f \colon X \to Y$ in $S_{p_n}$ and choose a fibered path object $X \xrightarrow{r} P_f \xrightarrow{(\partial_0,\partial_1)} X \times_Y X$ with $(\partial_0,\partial_1) \in S_{p_n}$. Since $\gamma$ preserves the pullback $X \times_Y X$ and sends the homotopy equivalence $r$ to an equivalence, the fibered diagonal of $\gamma(f)$ is equivalent in $\mathpzc{Fun}(\Delta^1,\cC_{\infty})$ to $\gamma(\partial_0,\partial_1)$, which is in $S_{\gamma(p_n)}$. Thus $S_{\gamma(p_n)}$ is closed under fibered diagonals.

    (U3) and (U4) follow from (T3) and (T4) since $\gamma$ preserves the terminal object and pullbacks along fibrations. For (U5), recall from the proof of Corollary \ref{thm: tribe enough universal families then localisation enough univalent morphisms} that every morphism of $\cC_{\infty}$ is equivalent to $\gamma(f)$ for a fibration $f$ of $\cC$. By (T5), $f \in S_{p_m}$ for some $m$, hence the given morphism is in $S_{\gamma(p_m)}$.
\end{proof}

\section{$\infty$-Type Theories with Univalent Universes}
\label{sect: internal language}

In this section we recall the relevant notions and results about $\infty$-type theories from \cite{Nguyen_uemura_2025}, introduce univalent universes in $\infty$-type theories, and show that the $\infty$-category of theories over the resulting extensional $\infty$-type theory $\EU$ is equivalent to $\ElTopinf$ (Theorem \ref{thm: theories over EU are elementary infinity toposes}). This is step (1) of the strategy outlined in the introduction. The steps (2) and (3) are carried out in Section \ref{sect: establishing the equivalence}.

\subsection{$\infty$-Type Theories}
\label{sect: infinity type theories}

We briefly recall the theory of $\infty$-type theories from \cite{Nguyen_uemura_2025}, which generalises the functorial semantics of type theories of \cite{uemura_general_2023} to $\infty$-categories. We fix some notation. For an $\infty$-category $\cCi$ we denote as $\RFib_{\cCi}$ the $\infty$-category of small right fibrations over $\cCi$. By straightening-unstraightening it is equivalent to the $\infty$-category $\Fun(\cCi^{op},\Spc)$ of presheaves on $\cCi$, and under this equivalence the Yoneda embedding sends an object $x$ to the representable right fibration $\cCi/x \to \cCi$. In particular, $\RFib_{\cCi}$ is an $\infty$-topos. For a right fibration $A \to \cCi$ and an object $\Gamma \in \cCi$ we write $A_{\Gamma}$ for the fiber of $A$ over $\Gamma$. By the $\infty$-Yoneda lemma it is equivalent to the space of maps $\cCi/\Gamma \to A$ of right fibrations. A functor $F \colon \cCi \to \cDi$ induces an adjunction $F_! \dashv F^*$ between $\RFib_{\cCi}$ and $\RFib_{\cDi}$ where $F^*$ is given by pullback along $F$ and $F_!$ is the left Kan extension, so that $F_!(\cCi/x) \simeq \cDi/F(x)$ and $F_!$ preserves colimits.

\subsubsection{Representable maps}

\begin{definition}[{\cite[Def. 2.12, Prop. 2.17]{Nguyen_uemura_2025}}]
\label{def: representable map of right fibrations}
    A map $f \colon A' \to A$ of right fibrations over an $\infty$-category $\cCi$ is \textit{representable} if, as a functor, it has a right adjoint. Equivalently, $f$ is representable if for every object $\Gamma \in \cCi$ and every $a \in A_{\Gamma}$ the pullback of $f$ along $a \colon \cCi/\Gamma \to A$ is a representable right fibration. In that case we denote the representing object as $\{a\}_f$, so that there is a pullback square
    \[\begin{tikzcd}
    	{\cCi/\{a\}_f} & {A'} \\
    	{\cCi/\Gamma} & A
    	\arrow[from=1-1, to=1-2]
    	\arrow["{p_f(a)}"', from=1-1, to=2-1]
    	\arrow["\lrcorner"{anchor=center, pos=0.125}, draw=none, from=1-1, to=2-2]
    	\arrow["f", from=1-2, to=2-2]
    	\arrow["a"', from=2-1, to=2-2]
    \end{tikzcd}\]
    in $\RFib_{\cCi}$, and we call $\{a\}_f$ together with the morphism $p_f(a) \colon \{a\}_f \to \Gamma$ of $\cCi$ the \textit{context comprehension} of $a$ with respect to $f$.
\end{definition}

One thinks of a representable map of right fibrations as an $\infty$-categorical version of a natural model or of a category with families. The objects of $\cCi$ are the contexts, the points of $A_{\Gamma}$ are the types in context $\Gamma$, the points of $A'_{\Gamma}$ are the terms, and $\{a\}_f$ is the extension of the context $\Gamma$ by the type $a$. Representable maps are stable under pullback and composition, and they are exponentiable \cite[Cor. 2.15, 2.16]{Nguyen_uemura_2025}. Recall that a morphism $u \colon x \to y$ in an $\infty$-category $\cDi$ with finite limits is \textit{exponentiable} if the pullback functor $u^* \colon \cDi/y \to \cDi/x$ has a right adjoint $u_*$, called the \textit{pushforward} along $u$. For an exponentiable morphism $u \colon x \to y$ the associated \textit{polynomial functor} $P_u \colon \cDi \to \cDi$ sends an object $z$ to the domain of $u_*(x \times z \to x)$. It is characterised by natural equivalences
\begin{equation}
\label{eq: universal property of polynomial functor}
    \Map_{\cDi}(w, P_u(z)) \simeq \textstyle\sum_{b \in \Map_{\cDi}(w,y)} \Map_{\cDi}(b^*x, z)
\end{equation}
where $b^*x$ denotes the domain of the pullback of $u$ along $b$. For two exponentiable morphisms $u$ and $v$ there is an exponentiable morphism $u \otimes v$ with $P_{u \otimes v} \simeq P_u \circ P_v$ \cite[§2.4]{Nguyen_uemura_2025}. Its codomain is $P_u(\mathrm{cod}(v))$.

\begin{definition}[{\cite[Def. 3.1, 3.3, 3.5]{Nguyen_uemura_2025}}]
\label{def: infinity category with representable maps}
    An \textit{$\infty$-category with representable maps} is an $\infty$-category $\cDi$ with finite limits together with a class of morphisms, called \textit{representable arrows}, which contains all identities, is closed under composition, stable under pullback along arbitrary morphisms, and whose members are exponentiable. A \textit{morphism} of $\infty$-categories with representable maps is a functor that preserves finite limits, representable arrows, and pushforwards along representable arrows. For $\infty$-categories with representable maps $\cDi$ and $\cDi'$ we denote as $\REP(\cDi,\cDi')$ the space of morphisms from $\cDi$ to $\cDi'$.

    An \textit{$\infty$-type theory} is a small $\infty$-category with representable maps. It is called a \textit{$1$-type theory} if its underlying $\infty$-category is (the nerve of) an ordinary category.
\end{definition}

The $1$-type theories are precisely the type theories in the sense of \cite{uemura_general_2023}. For any small $\infty$-category $\cCi$, the $\infty$-category $\RFib_{\cCi}$ with the representable maps of right fibrations is an $\infty$-category with representable maps \cite[Ex. 3.2]{Nguyen_uemura_2025}. If $\cCi$ is finitely complete and locally cartesian closed, then $\cCi$ itself is an $\infty$-category with representable maps when we declare all morphisms to be representable, and in this case the Yoneda embedding $\cCi \to \RFib_{\cCi}$ is a morphism of $\infty$-categories with representable maps since it preserves all limits and pushforwards that exist in $\cCi$.

\begin{definition}[{\cite[Def. 3.5, 3.13]{Nguyen_uemura_2025}}]
    Let $\T$ be an $\infty$-type theory. A \textit{model} $\cM$ of $\T$ consists of an $\infty$-category $\cM(\star)$ with a terminal object, called the \textit{base} of $\cM$, and a morphism of $\infty$-categories with representable maps $\cM \colon \T \to \RFib_{\cM(\star)}$. A \textit{theory over} $\T$ is a functor $\T \to \Spc$ that preserves finite limits. We denote as $\Th(\T)$ the full subcategory of $\Fun(\T,\Spc)$ spanned by the theories over $\T$.
\end{definition}

The $\infty$-category $\Th(\T)$ is compactly generated. In fact it is the $\mathrm{Ind}$-completion of $\T^{op}$. We write $y \colon \T^{op} \to \Th(\T)$ for the Yoneda embedding, so that $\Map_{\Th(\T)}(y(x),K) \simeq K(x)$, and the objects $y(x)$ are compact. If $\T$ is a $1$-type theory, then $\Th(\T)$ is an ordinary locally finitely presentable category. A morphism $F \colon \T \to \T'$ of $\infty$-type theories induces an adjunction
$$F_! \colon \Th(\T) \rightleftarrows \Th(\T') \colon F^*$$
where $F^*$ is precomposition with $F$ and $F_!y(x) \simeq y(F(x))$.

The models of $\T$ are the objects of an $\infty$-category $\Mod(\T)$ constructed in \cite[§3.3]{Nguyen_uemura_2025}. A morphism $F \colon \cM \to \cN$ in $\Mod(\T)$ consists of a functor $F(\star) \colon \cM(\star) \to \cN(\star)$ preserving terminal objects and a natural family of maps $F(x) \colon \cM(x) \to \cN(x)$ of right fibrations over $F(\star)$, for $x \in \T$, such that for every representable arrow $u \colon x \to y$ of $\T$ the square formed by $\cM(u)$, $\cN(u)$, $F(x)$, and $F(y)$ satisfies the Beck--Chevalley condition, which means that $F$ preserves context comprehension, that is, for all $\Gamma \in \cM(\star)$ and $b \in \cM(y)_{\Gamma}$ the canonical morphism
$$F(\star)(\{b\}_{\cM(u)}) \to \{F(y)(b)\}_{\cN(u)}$$
over $F(\star)(\Gamma)$ is an equivalence. The forgetful functor from $\Mod(\T)$ to $\Fun(\T^{\triangleright},\Catinf)$ is conservative, and evaluation at the cone point gives a functor $ev_{\star} \colon \Mod(\T) \to \Catinf$ sending a model to its base. We will need the following description of the space of morphisms between two models with a fixed functor between the bases.

\begin{construction}
\label{constr: comma category of right fibrations}
    Let $F \colon \cA \to \cCi$ be a functor between small $\infty$-categories. We denote as $\RFib_F$ the fiber over $F$ of the functor $\Fun(\Delta^1,\RFib) \to \Fun(\Delta^1,\Catinf)$ induced by the cartesian fibration $\RFib \to \Catinf$ sending a right fibration to its base. Since the cartesian lift of $F$ at a right fibration $B$ over $\cCi$ is the pullback $F^*B$, the objects of $\RFib_F$ are the triples $\hat{A} = (A_0, A_1, \varphi_A)$ consisting of right fibrations $A_0$ over $\cA$ and $A_1$ over $\cCi$ and a map $\varphi_A \colon A_0 \to F^*A_1$ in $\RFib_{\cA}$. In other words, $\RFib_F$ is the comma $\infty$-category of the identity of $\RFib_{\cA}$ and the functor $F^* \colon \RFib_{\cCi} \to \RFib_{\cA}$, and its mapping spaces are given by the pullbacks
    \begin{equation}
    \label{eq: mapping spaces in comma category}
        \Map_{\RFib_F}(\hat{A},\hat{B}) \simeq \Map_{\RFib_{\cA}}(A_0,B_0) \times_{\Map_{\RFib_{\cA}}(A_0,F^*B_1)} \Map_{\RFib_{\cCi}}(A_1,B_1).
    \end{equation}
    We write $ev_0 \colon \RFib_F \to \RFib_{\cA}$ and $ev_1 \colon \RFib_F \to \RFib_{\cCi}$ for the two projections. Since $F^*$ preserves limits, limits in $\RFib_F$ are computed componentwise. An arrow $\hat{f} = (f_0,f_1,\theta_f)$ of $\RFib_F$ consists of maps $f_0 \colon A_0' \to A_0$ and $f_1 \colon A_1' \to A_1$ and a commutative square $\theta_f$ from $f_0$ to $F^*f_1$ in $\RFib_{\cA}$ whose horizontal maps are $\varphi_{A'}$ and $\varphi_A$. By \cite[Def. 3.20, Prop. 3.21--3.23]{Nguyen_uemura_2025}, $\RFib_F$ is an $\infty$-category with representable maps in which $\hat{f}$ is representable if and only if $f_0$ and $f_1$ are representable and the square $\theta_f$ satisfies the Beck--Chevalley condition in the sense of Definition \ref{def: Beck Chevalley square} below. Moreover, pushforwards along representable arrows of $\RFib_F$ are computed componentwise, and thus $ev_0$ and $ev_1$ are morphisms of $\infty$-categories with representable maps.
\end{construction}

\begin{proposition}[{\cite[Prop. 3.24]{Nguyen_uemura_2025}}]
\label{prop: morphisms of models as lifts}
    Let $\T$ be an $\infty$-type theory, let $\cM$ and $\cN$ be models of $\T$, and let $F \colon \cM(\star) \to \cN(\star)$ be a functor preserving terminal objects. The space of morphisms $\cM \to \cN$ in $\Mod(\T)$ with base functor $F$, that is, the fiber of $\Map_{\Mod(\T)}(\cM,\cN) \to \Map_{\Catinf}(\cM(\star),\cN(\star))$ over $F$, is equivalent to the fiber of the map
    $$(ev_0,ev_1) \colon \REP(\T, \RFib_F) \to \REP(\T,\RFib_{\cM(\star)}) \times \REP(\T,\RFib_{\cN(\star)})$$
    over the point $(\cM,\cN)$. That is, a morphism of models over $F$ is the same as a lift of the pair $(\cM,\cN)$ to a morphism of $\infty$-categories with representable maps $\T \to \RFib_F$.
\end{proposition}

\begin{proof}
    This is \cite[Prop. 3.24]{Nguyen_uemura_2025} applied to the functor $\Delta^1 \to \Catinf$ classifying $F$ and to its restriction along the inclusion $\partial\Delta^1 \to \Delta^1$, using that the equivalence of loc. cit. is natural in the indexing $\infty$-category.
\end{proof}

\subsubsection{Free $\infty$-type theories}

The $\infty$-type theories form a presentable $\infty$-category $\TTinf$ \cite[§3.1]{Nguyen_uemura_2025}. Consequently, $\infty$-type theories can be presented by generators and relations. We will use the following constructions from \cite[Ex. 3.11, 3.12]{Nguyen_uemura_2025}. There is an $\infty$-type theory freely generated by a representable arrow. A morphism from it to an $\infty$-category with representable maps $\cDi$ is the same as a representable arrow of $\cDi$. Given an $\infty$-type theory $\T$, we can form new $\infty$-type theories as pushouts in $\TTinf$ by
\begin{itemize}
    \item freely adjoining an arrow between two given objects of $\T$,
    \item freely adjoining a homotopy between two given parallel arrows of $\T$ over a common base,
    \item freely adjoining a section of a given arrow of $\T$,
    \item freely inverting a given arrow of $\T$.
\end{itemize}
In each case, a morphism from the new $\infty$-type theory $\T'$ to $\cDi$ is the same as a morphism $G \colon \T \to \cDi$ together with an arrow, a homotopy or a section of the corresponding kind in $\cDi$ between the images under $G$, respectively a morphism $G$ such that the image of the given arrow is invertible in $\cDi$.

All the structures on $\infty$-categories with representable maps that we will consider consist of countably many representable arrows, arrows, homotopies, and sections, which are introduced in stages such that each piece of data only refers to the previous ones, together with conditions that certain arrows are invertible (such as the condition that a given commutative square is a pullback). For such a kind of structure there is hence an \textit{initial $\infty$-type theory equipped with this structure} $\T$, obtained as a sequential colimit of pushouts as above. It has the universal property that for every $\infty$-category with representable maps $\cDi$ the space $\REP(\T,\cDi)$ is equivalent to the space of structures of the given kind in $\cDi$. Furthermore, this space is the limit of a tower of spaces, indexed by the stages, in which the fibers of the transition maps are the spaces of choices for the piece of data that is added in the respective stage. The \textit{initial $1$-type theory equipped with this structure} has the same universal property with respect to $1$-categories with representable maps $\cDi$.

\subsubsection{Theories and democratic models}

Let $\T$ be an $\infty$-type theory. Every model $\cM$ of $\T$ has an \textit{internal language} $L(\cM) \in \Th(\T)$, which sends an object $x \in \T$ to the fiber $\cM(x)_1$ of $\cM(x)$ over the terminal object of $\cM(\star)$. The resulting functor $L \colon \Mod(\T) \to \Th(\T)$ has a left adjoint \cite[§4]{Nguyen_uemura_2025}.

\begin{definition}[{\cite[Def. 4.3--4.5]{Nguyen_uemura_2025}}]
    Let $\cM$ be a model of $\T$. The class of \textit{contextual objects} of $\cM$ is the smallest class of objects of $\cM(\star)$ that is closed under equivalence, contains the terminal object, and contains the context comprehension $\{b\}_{\cM(u)}$ whenever $\Gamma$ is contextual, $u \colon x \to y$ is a representable arrow of $\T$, and $b \in \cM(y)_{\Gamma}$. The model $\cM$ is \textit{democratic} if every object of $\cM(\star)$ is contextual. We denote as $\Moddem(\T)$ the full subcategory of $\Mod(\T)$ spanned by the democratic models. The \textit{heart} $\cM^{\heartsuit}$ of a model $\cM$ is the democratic model obtained by restricting $\cM$ to the full subcategory of $\cM(\star)$ spanned by the contextual objects.
\end{definition}

\begin{theorem}[{\cite[Thm. 4.8, Thm. 4.14]{Nguyen_uemura_2025}}]
\label{thm: theories are democratic models}
    For every $\infty$-type theory $\T$, the internal language functor restricts to an equivalence
    $$L \colon \Moddem(\T) \xrightarrow{\ \simeq\ } \Th(\T).$$
    Moreover, $\Mod(\T)$ has an initial object $I(\T)$, which is democratic. Its base is the full subcategory $\T^r$ of $\T$ spanned by the objects $x$ for which $x \to 1$ is representable, and for every model $\cM$ of $\T$ the base functor $\T^r \to \cM(\star)$ of the unique morphism $I(\T) \to \cM$ sends $x$ to an object representing the right fibration $\cM(x)$.
\end{theorem}

For a model $\cM$ of $\T$, a \textit{display map} is a morphism of $\cM(\star)$ which is equivalent in $\cM(\star)/\Gamma$ to a context comprehension $p_{\cM(u)}(b) \colon \{b\}_{\cM(u)} \to \Gamma$ for some representable arrow $u \colon x \to y$ of $\T$ and some $b \in \cM(y)_{\Gamma}$. Display maps have pullbacks along arbitrary morphisms of $\cM(\star)$, and these are again display maps.

\subsubsection{Univalence and type constructors}

We now recall how type constructors and univalence are expressed in an $\infty$-category with representable maps. We will use the following formulation of univalence, which makes sense in any $\infty$-category with pullbacks. For morphisms $g$ and $u$ of an $\infty$-category $\cB$ we write
$$\Sq(g,u) := \Map_{\Fun(\Delta^1,\cB)}(g,u)$$
for the space of commutative squares from $g$ to $u$ and $\Pb(g,u) \subseteq \Sq(g,u)$ for the union of those path components that consist of pullback squares.

\begin{definition}[Cf.~{\cite[Def.~5.7, Prop.~5.8]{Nguyen_uemura_2025}}]
\label{def: univalent arrow general}
    A morphism $u \colon e \to b$ in an $\infty$-category $\cB$ with pullbacks is \textit{univalent} if for every object $y \in \cB$ the map
    $$\Map_{\cB}(y,b) \to (\cB/y)^{\gpd}$$
    given by pulling back $u$ is $(-1)$-truncated.
\end{definition}

By Proposition \ref{prop: different characterisations of univalence in infty-cat} this agrees with Definition \ref{def: univalence in infinity category1}, since the map in Definition \ref{def: univalent arrow general} is $(-1)$-truncated if and only if it is an equivalence onto the full subgroupoid $(\cB/y)^{\gpd,S_u}$. It also agrees with the definition of univalence in \cite[Def. 5.7]{Nguyen_uemura_2025} by \cite[Prop. 5.8]{Nguyen_uemura_2025} whenever the right fibration of equivalences $Eq(u)$ of loc. cit. is representable, which is the case for representable arrows in an $\infty$-category with representable maps \cite[Cor. 5.11]{Nguyen_uemura_2025} and for all morphisms in a finitely complete locally cartesian closed $\infty$-category (Proposition \ref{prop: right fibration of equivalences is always representable}). In these cases, $u \colon e \to b$ is univalent if and only if the canonical morphism
$$|id| \colon b \to \myuline{\mathpzc{Eq}}(u)$$
into the object of equivalences of $u$ over $b \times b$ that corresponds to the identity of $e$ is an equivalence. Morphisms of $\infty$-categories with representable maps preserve the object of equivalences of a representable arrow and the morphism $|id|$, hence they preserve univalent representable arrows \cite[Prop. 5.10, Cor. 5.11]{Nguyen_uemura_2025}.

\begin{definition}[{\cite[Def. 5.12, 5.22, 6.1]{Nguyen_uemura_2025}}]
\label{def: type structures}
    Let $\cDi$ be an $\infty$-category with representable maps and $\partial \colon E \to U$ a representable arrow of $\cDi$.
    \begin{enumerate}
        \item A \textit{$1$-type structure} on $\partial$ is a pullback square from the identity of the terminal object to $\partial$.
        \item A \textit{$\Sigma$-type structure} on $\partial$ is a pullback square from $\partial \otimes \partial$ to $\partial$. Its bottom morphism is denoted $\Sigma \colon P_{\partial}(U) \to U$.
        \item A \textit{$\Pi$-type structure} on $\partial$ is a pullback square from $P_{\partial}(\partial) \colon P_{\partial}(E) \to P_{\partial}(U)$ to $\partial$. Its horizontal morphisms are denoted $\lambda \colon P_{\partial}(E) \to E$ and $\Pi \colon P_{\partial}(U) \to U$.
        \item An \textit{$\Id$-type structure} on $\partial$ is a pullback square from the diagonal $\delta \colon E \to E \times_U E$ to $\partial$.
        \item An \textit{$\Id^+$-type structure} on $\partial$ consists of a commutative square
        \[\begin{tikzcd}
        	E & E \\
        	{E \times_U E} & U
        	\arrow["{\refl}", from=1-1, to=1-2]
        	\arrow["\delta"', from=1-1, to=2-1]
        	\arrow["\partial", from=1-2, to=2-2]
        	\arrow["{\Id}"', from=2-1, to=2-2]
        \end{tikzcd}\]
        together with a section $\elim$ of the morphism
        \begin{equation}
        \label{eq: lifting map for identity types}
            (r^*,\partial_*) \colon (I \Rightarrow_U U^*E) \to (E \Rightarrow_U U^*E) \times_{(E \Rightarrow_U U^*U)} (I \Rightarrow_U U^*U)
        \end{equation}
        where $q \colon I \to E \times_U E$ is the pullback of $\partial$ along $\Id$, the morphism $r \colon E \to I$ is the one induced by $\refl$ so that $qr \simeq \delta$, the symbol $\Rightarrow_U$ denotes the exponential in the slice $\cDi/U$, and $U^*(-) = U \times (-)$.
    \end{enumerate}
\end{definition}

The codomain of the morphism \eqref{eq: lifting map for identity types} classifies lifting problems of $r$ against $\partial$, and the section $\elim$ is a uniform choice of solutions. This is the elimination rule for intensional identity types. If $r$ is invertible, then the commutative square of an $\Id^+$-type structure is a pullback, i.e. an $\Id$-type structure, and the morphism \eqref{eq: lifting map for identity types} is invertible. Conversely, every $\Id$-type structure extends uniquely to an $\Id^+$-type structure.

\begin{proposition}[{\cite[Prop. 5.13, 5.23]{Nguyen_uemura_2025}}]
\label{prop: type structures on univalent arrows}
    Let $\partial \colon E \to U$ be a univalent representable arrow in an $\infty$-category with representable maps and let $S_{\partial}$ be the class of pullbacks of $\partial$. Then the spaces of $1$-, $\Sigma$-, $\Pi$-, and $\Id$-type structures on $\partial$ are each empty or contractible. Moreover, $\partial$ has
    \begin{enumerate}
        \item a $1$-type structure if and only if $S_{\partial}$ contains all identities,
        \item a $\Sigma$-type structure if and only if $S_{\partial}$ is closed under composition,
        \item a $\Pi$-type structure if and only if for all $f,g \in S_{\partial}$ the pushforward $f_*g$ is in $S_{\partial}$,
        \item an $\Id$-type structure if and only if $S_{\partial}$ is closed under fibered diagonals.
    \end{enumerate}
\end{proposition}

Nguyen and Uemura consider the following type theories. Let $\mathbb{E}_{\infty}$ be the initial $\infty$-type theory equipped with a univalent representable arrow with a $1$-, $\Sigma$-, and $\Id$-type structure, and let $\EPi$ be the initial $\infty$-type theory equipped with such an arrow and a $\Pi$-type structure in addition. Let $\mathbb{I}$ be the initial $1$-type theory equipped with a representable arrow with a $1$-, $\Sigma$-, and $\Id^+$-type structure, and let $\mathbb{I}_{\infty}$ be the initial $\infty$-type theory with the same structure, so that there are canonical morphisms $\mathbb{I} \xleftarrow{\tau} \mathbb{I}_{\infty} \xrightarrow{\gamma} \mathbb{E}_{\infty}$. The democratic models of $\mathbb{I}$ are the contextual categories with $1$-, $\Sigma$-, and intensional $\mathtt{Id}$-types.

\begin{theorem}[{\cite[Thm. 5.15, 5.25, 6.2]{Nguyen_uemura_2025}}]
\label{thm: Nguyen Uemura}
    Evaluation at the base induces equivalences $\Th(\mathbb{E}_{\infty}) \simeq \Moddem(\mathbb{E}_{\infty}) \simeq \Lexinf$ and $\Th(\EPi) \simeq \Moddem(\EPi) \simeq \LCCCinf$. Moreover, the functor $\gamma_!\tau^* \colon \Th(\mathbb{I}) \to \Th(\mathbb{E}_{\infty})$ sends a contextual category to its $\infty$-localisation and induces an equivalence between $\Lexinf$ and the localisation of $\Th(\mathbb{I})$ at the morphisms inverted by $\gamma_!\tau^*$.
\end{theorem}

\subsection{Squares into Univalent Maps and Morphisms of Models}
\label{sect: squares into univalent maps}

In \cite[Lem. 6.17]{Nguyen_uemura_2025} it is used that a morphism from an arbitrary model into a model whose type-classifying map is univalent is uniquely determined by its base functor. Since this fact is the technical heart of the comparison between type theories and $\infty$-categories, and since we need a version of it for universes, we give a detailed account. The results of this section are formulated for a general functor between the bases and will be assembled in Proposition \ref{prop: rigidity}.

\begin{lemma}
\label{lemma: squares into a univalent arrow}
    Let $u \colon e \to b$ be a univalent morphism in an $\infty$-category $\cB$ with pullbacks and let $g \colon y' \to y$ be a morphism of $\cB$. For a commutative square $a \in \Sq(g,u)$ with bottom morphism $\beta_a \colon y \to b$, let $z_a \colon y' \to \beta_a^*e$ be the induced morphism over $y$, regarded as an object of the $\infty$-category $(\cB/y)_{g/}$ of factorisations of $g$.
    \begin{enumerate}
        \item The map $\Sq(g,u) \to ((\cB/y)_{g/})^{\gpd}$ sending $a$ to $z_a$ is $(-1)$-truncated. In particular, for $a,b \in \Sq(g,u)$ the space of paths from $a$ to $b$ in $\Sq(g,u)$ is equivalent to the space of equivalences from $z_a$ to $z_b$ in $(\cB/y)_{g/}$.
        \item A square $a$ is a pullback square if and only if $z_a$ is an initial object of $(\cB/y)_{g/}$.
        \item The space $\Pb(g,u)$ is empty or contractible. If $a \in \Pb(g,u)$ and $b \in \Sq(g,u)$, then the space of paths from $a$ to $b$ in $\Sq(g,u)$ is contractible if $b$ is a pullback square and empty otherwise.
    \end{enumerate}
\end{lemma}

\begin{proof}
    By the universal property of the pullback, a commutative square from $g$ to $u$ is the same as a morphism $\beta \colon y \to b$ together with a morphism $y' \to \beta^*e$ over $y$. Since the space of objects of $(\cB/y)_{g/}$ is the space of pairs of an object $z \in (\cB/y)^{\gpd}$ and a morphism $g \to z$ in $\cB/y$, this gives a pullback square of spaces
    \[\begin{tikzcd}
    	{\Sq(g,u)} & {((\cB/y)_{g/})^{\gpd}} \\
    	{\Map_{\cB}(y,b)} & {(\cB/y)^{\gpd}}
    	\arrow["{a \mapsto z_a}", from=1-1, to=1-2]
    	\arrow[from=1-1, to=2-1]
    	\arrow["\lrcorner"{anchor=center, pos=0.125}, draw=none, from=1-1, to=2-2]
    	\arrow[from=1-2, to=2-2]
    	\arrow["{\beta \mapsto \beta^*u}"', from=2-1, to=2-2]
    \end{tikzcd}\]
    whose bottom map is $(-1)$-truncated because $u$ is univalent. Thus the top map is $(-1)$-truncated, and $(-1)$-truncated maps induce equivalences on path spaces. Since paths in the maximal subgroupoid of an $\infty$-category are equivalences, this shows (1). For (2), note that $a$ is a pullback square if and only if the morphism $z_a$ of $\cB$ is an equivalence, and that the identity of $g$ is an initial object of $(\cB/y)_{g/}$. Hence an object $y' \to z$ of $(\cB/y)_{g/}$ is initial if and only if the morphism $y' \to z$ is an equivalence. Finally, (3) follows from (1) and (2) since the space of initial objects of an $\infty$-category is empty or contractible, and the space of equivalences from an initial object to an object $z$ is contractible if $z$ is initial and empty otherwise.
\end{proof}

\begin{lemma}
\label{lemma: yoneda preserves univalence}
    Let $\cCi$ be a small $\infty$-category with pullbacks and $p$ a morphism of $\cCi$. Then $p$ is univalent in $\cCi$ if and only if its image under the Yoneda embedding is univalent in $\RFib_{\cCi}$.
\end{lemma}

\begin{proof}
    Write $y \colon \cCi \to \RFib_{\cCi}$ for the Yoneda embedding and $b$ for the codomain of $p$. For an object $c \in \cCi$ the pullback map for $y(p)$ at $y(c)$ factors as
    $$\Map_{\cCi}(c,b) \to (\cCi/c)^{\gpd} \to (\RFib_{\cCi}/y(c))^{\gpd}$$
    where the second map is $(-1)$-truncated since $\cCi/c \to \RFib_{\cCi}/y(c) \simeq \RFib_{\cCi/c}$ is fully faithful. Thus, if $y(p)$ is univalent, then so is $p$, and if $p$ is univalent, then the pullback map for $y(p)$ is $(-1)$-truncated at all representable right fibrations. To conclude, note that both $Y \mapsto \Map_{\RFib_{\cCi}}(Y,y(b))$ and $Y \mapsto (\RFib_{\cCi}/Y)^{\gpd}$ send colimits in $Y$ to limits of spaces, the latter by descent in the $\infty$-topos $\RFib_{\cCi}$ \cite[Thm. 6.1.3.9]{lurie_higher_2009}. Since every right fibration is a colimit of representable ones and $(-1)$-truncated maps are stable under limits, the pullback map for $y(p)$ is $(-1)$-truncated at every right fibration $Y$.
\end{proof}

For the remainder of this section we fix a functor $F \colon \cA \to \cCi$ between small $\infty$-categories and assume that $\cCi$ has pullbacks.

\begin{definition}
\label{def: Beck Chevalley square}
    \begin{enumerate}
        \item A representable map $f \colon A' \to A$ in $\RFib_{\cA}$ is \textit{$F$-stable} if for all $\Gamma \in \cA$, $a \in A_{\Gamma}$, and $\sigma \colon \Delta \to \Gamma$ the functor $F$ sends the pullback square
        \[\begin{tikzcd}
        	{\{a\sigma\}_f} & {\{a\}_f} \\
        	\Delta & \Gamma
        	\arrow[from=1-1, to=1-2]
        	\arrow[from=1-1, to=2-1]
        	\arrow["\lrcorner"{anchor=center, pos=0.125}, draw=none, from=1-1, to=2-2]
        	\arrow["{p_f(a)}", from=1-2, to=2-2]
        	\arrow["\sigma"', from=2-1, to=2-2]
        \end{tikzcd}\]
        of $\cA$ to a pullback square of $\cCi$.
        \item Let $f \colon A' \to A$ be a representable map in $\RFib_{\cA}$, let $g \colon B' \to B$ be a representable map in $\RFib_{\cCi}$, and let $\theta \in \Sq(f,F^*g)$ be a commutative square with horizontal maps $\theta_1 \colon A' \to F^*B'$ and $\theta_0 \colon A \to F^*B$. For $a \in A_{\Gamma}$, the image under $\theta_1$ of the generic point of $A'$ over $\{a\}_f$ is a point of $B'$ over $F(\{a\}_f)$ lying over the restriction of $\theta_0(a)$, and hence corresponds to a morphism
        \begin{equation}
        \label{eq: Beck Chevalley map}
            F(\{a\}_f) \to \{\theta_0(a)\}_g
        \end{equation}
        over $F(\Gamma)$. We say that $\theta$ \textit{satisfies the Beck--Chevalley condition} if \eqref{eq: Beck Chevalley map} is an equivalence for all $\Gamma \in \cA$ and $a \in A_{\Gamma}$.
    \end{enumerate}
\end{definition}

Note that if there is a square from $f$ to $F^*g$ satisfying the Beck--Chevalley condition, then $f$ is $F$-stable, because the square in Definition \ref{def: Beck Chevalley square} (1) is then sent by $F$ to a square equivalent to the pullback square exhibiting $\{\theta_0(a)F(\sigma)\}_g$ as a pullback of $\{\theta_0(a)\}_g$. The Beck--Chevalley condition is invariant under homotopy, and thus the squares satisfying it form a union of path components of $\Sq(f,F^*g)$. By adjunction, every square $\theta \in \Sq(f,F^*g)$ has a transpose $\theta^{\flat} \in \Sq(F_!f,g)$, and this defines an equivalence $\Sq(f,F^*g) \simeq \Sq(F_!f,g)$.

\begin{lemma}
\label{lemma: transposition}
    Let $f \colon A' \to A$ be an $F$-stable representable map in $\RFib_{\cA}$.
    \begin{enumerate}
        \item The map $F_!f \colon F_!A' \to F_!A$ is representable. For all $\Gamma \in \cA$ and $a \in A_{\Gamma}$ the square
        \[\begin{tikzcd}
        	{\cCi/F(\{a\}_f)} & {F_!A'} \\
        	{\cCi/F(\Gamma)} & {F_!A}
        	\arrow[from=1-1, to=1-2]
        	\arrow[from=1-1, to=2-1]
        	\arrow["{F_!f}", from=1-2, to=2-2]
        	\arrow["{F_!a}"', from=2-1, to=2-2]
        \end{tikzcd}\]
        obtained by applying $F_!$ to the pullback square of Definition \ref{def: representable map of right fibrations} is a pullback. Moreover, every point of a fiber of $F_!A$ lies in the path component of a point in the image of $F_!a$ for some $\Gamma$ and $a$.
        \item Let $g$ be a representable map in $\RFib_{\cCi}$. A square $\theta \in \Sq(f,F^*g)$ satisfies the Beck--Chevalley condition if and only if its transpose $\theta^{\flat} \in \Sq(F_!f,g)$ is a pullback square.
        \item Let $f' \colon A'' \to A$ be another $F$-stable representable map and $h \colon A' \to A''$ a map over $A$. Then $F_!h$ is an equivalence if and only if $F$ sends the induced morphism $\{a\}_f \to \{a\}_{f'}$ to an equivalence for all $\Gamma \in \cA$ and $a \in A_{\Gamma}$.
    \end{enumerate}
\end{lemma}

\begin{proof}
    Every right fibration is the colimit of the representable right fibrations over it \cite[Lem. 5.1.5.3]{lurie_higher_2009}, that is, $A$ is the colimit in $\RFib_{\cA}$ of the diagram indexed by the $\infty$-category $A$ which sends a pair $(\Gamma,a)$ to $\cA/\Gamma$. Since colimits in the $\infty$-topos $\RFib_{\cA}$ are universal, $A'$ is the colimit of the diagram sending $(\Gamma,a)$ to $\cA/\{a\}_f$. The functor $F_!$ preserves colimits and sends $\cA/\Gamma$ to $\cCi/F(\Gamma)$. Thus, $F_!f$ is the colimit of the diagram of arrows of $\RFib_{\cCi}$ which sends $(\Gamma,a)$ to the image of $F(p_f(a))$ under the Yoneda embedding. Since $f$ is $F$-stable and the Yoneda embedding preserves pullbacks, this diagram sends every morphism of the indexing $\infty$-category $A$ to a pullback square. By descent \cite[Thm. 6.1.3.9]{lurie_higher_2009} the squares in (1) are pullbacks. Colimits of right fibrations are computed fiberwise, so the fiber of $F_!A$ over $c \in \cCi$ is the colimit of the spaces $\Map_{\cCi}(c,F(\Gamma))$ indexed by $(\Gamma,a) \in A$, which shows the last claim of (1). It follows that for every $c \in \cCi$ every map $\cCi/c \to F_!A$ factors up to homotopy through $F_!a$ for some $(\Gamma,a)$ via a morphism $t \colon c \to F(\Gamma)$, and the pullback of $F_!f$ along it is then represented by the pullback of $F(p_f(a))$ along $t$, which exists in $\cCi$. Thus $F_!f$ is representable.

    For (2), the transpose $\theta^{\flat}$ is a pullback square if and only if the induced map $k \colon F_!A' \to F_!A \times_B B'$ over $F_!A$ is an equivalence. A map of right fibrations is an equivalence if and only if it induces equivalences on all fibers, so by the last claim of (1), $k$ is an equivalence if and only if its base change along $F_!a$ is an equivalence for all $(\Gamma,a)$. By (1), this base change is a map from $\cCi/F(\{a\}_f)$ to the pullback of $g$ along the map $\cCi/F(\Gamma) \to B$ corresponding to $\theta_0(a)$, which is $\cCi/\{\theta_0(a)\}_g$. Unwinding the definitions, it is the image of the morphism \eqref{eq: Beck Chevalley map} under the Yoneda embedding. The proof of (3) is the same, since $F_!h$ is an equivalence if and only if its base change along $F_!a$ is an equivalence for all $(\Gamma,a)$, and by (1) this base change is the image of $F(\{a\}_f \to \{a\}_{f'})$ under the Yoneda embedding.
\end{proof}

We now consider the $\infty$-category with representable maps $\RFib_F$ from Construction \ref{constr: comma category of right fibrations}. For arrows $\hat{f} = (f_0,f_1,\theta_f)$ and $\hat{g} = (g_0,g_1,\theta_g)$ of $\RFib_F$, the formula \eqref{eq: mapping spaces in comma category} applied to the arrow categories gives
\begin{equation}
\label{eq: squares in comma category}
    \Sq(\hat{f},\hat{g}) \simeq \Sq(f_0,g_0) \times_{\Sq(f_0,F^*g_1)} \Sq(f_1,g_1)
\end{equation}
where the two maps into $\Sq(f_0,F^*g_1)$ are given by composition with $\theta_g$ and by applying $F^*$ and precomposing with $\theta_f$, respectively. In particular, given squares $\sigma_0 \in \Sq(f_0,g_0)$ and $\sigma_1 \in \Sq(f_1,g_1)$, the space of squares $\hat{\sigma} \in \Sq(\hat{f},\hat{g})$ with $ev_0(\hat{\sigma}) \simeq \sigma_0$ and $ev_1(\hat{\sigma}) \simeq \sigma_1$, by which we always mean the fiber of $(ev_0,ev_1)$ over $(\sigma_0,\sigma_1)$, is the space of paths from $\theta_g \circ \sigma_0$ to $F^*(\sigma_1) \circ \theta_f$ in $\Sq(f_0,F^*g_1)$.

\begin{lemma}
\label{lemma: lifting pullback squares}
    Let $\partial_0$ be a representable map in $\RFib_{\cA}$ and let $\partial_1$ be a univalent representable map in $\RFib_{\cCi}$.
    \begin{enumerate}
        \item The space of representable arrows $\hat{\partial}$ of $\RFib_F$ with $ev_0(\hat{\partial}) \simeq \partial_0$ and $ev_1(\hat{\partial}) \simeq \partial_1$ is empty or contractible. It is non-empty if and only if $\partial_0$ is $F$-stable and for every point $a$ of the codomain of $\partial_0$ the morphism $F(p_{\partial_0}(a))$ is a display map of $\partial_1$, i.e. equivalent to $p_{\partial_1}(b)$ for some point $b$ of the codomain of $\partial_1$.
        \item Let $\hat{\partial} = (\partial_0,\partial_1,\theta_{\partial})$ be a representable arrow of $\RFib_F$, let $\hat{f} = (f_0,f_1,\theta_f)$ be an arbitrary arrow of $\RFib_F$, and let $\sigma_0 \in \Pb(f_0,\partial_0)$ and $\sigma_1 \in \Pb(f_1,\partial_1)$ be pullback squares. Then the space of squares $\hat{\sigma} \in \Sq(\hat{f},\hat{\partial})$ with $ev_0(\hat{\sigma}) \simeq \sigma_0$ and $ev_1(\hat{\sigma}) \simeq \sigma_1$ is contractible if $\hat{f}$ is a representable arrow of $\RFib_F$, that is, if $\theta_f$ satisfies the Beck--Chevalley condition, and empty otherwise. Every such square is a pullback square in $\RFib_F$.
    \end{enumerate}
\end{lemma}

\begin{proof}
    (1) The space in question is the space of squares from $\partial_0$ to $F^*\partial_1$ satisfying the Beck--Chevalley condition. If it is non-empty, then $\partial_0$ is $F$-stable. If $\partial_0$ is $F$-stable, then by Lemma \ref{lemma: transposition} transposition identifies this space with $\Pb(F_!\partial_0,\partial_1)$, which is empty or contractible by Lemma \ref{lemma: squares into a univalent arrow}. It is non-empty if and only if $F_!\partial_0$ is a pullback of $\partial_1$. Let $U_0$ and $U_1$ be the codomains of $\partial_0$ and $\partial_1$. Both $\Map(-,U_1)$ and $(\RFib_{\cCi}/-)^{\gpd}$ turn the colimit $F_!U_0 \simeq \mathrm{colim}_{(\Gamma,a)}\, \cCi/F(\Gamma)$ into a limit, and the pullback map between them is $(-1)$-truncated as $\partial_1$ is univalent. A point of a limit of spaces lies in the image of a limit of $(-1)$-truncated maps if and only if all its components lie in the respective images. Thus, $F_!\partial_0$ is a pullback of $\partial_1$ if and only if for all $(\Gamma,a)$ its base change along $F_!a$ is a pullback of $\partial_1$, and by Lemma \ref{lemma: transposition} this base change is the image of $F(p_{\partial_0}(a))$ under the Yoneda embedding.

    (2) By the discussion preceding the lemma, the space in question is the space of paths from $\theta_{\partial} \circ \sigma_0$ to $F^*(\sigma_1) \circ \theta_f$ in $\Sq(f_0,F^*\partial_1)$, and by transposition it is equivalent to the space of paths between the transposed squares in $\Sq(F_!f_0,\partial_1)$. Since $\theta_{\partial}$ satisfies the Beck--Chevalley condition, $\partial_0$ is $F$-stable, and hence so is its pullback $f_0$. The square $\theta_{\partial} \circ \sigma_0$ satisfies the Beck--Chevalley condition since $\sigma_0$ is a pullback square of representable maps, so its transpose is a pullback square by Lemma \ref{lemma: transposition}. The transpose of $F^*(\sigma_1) \circ \theta_f$ is $\sigma_1 \circ \theta_f^{\flat}$. Since $\sigma_1$ is a pullback square, this is a pullback square if and only if $\theta_f^{\flat}$ is one, which by Lemma \ref{lemma: transposition} is the case if and only if $\theta_f$ satisfies the Beck--Chevalley condition. Now the first claim follows from Lemma \ref{lemma: squares into a univalent arrow} (3). The last claim holds because limits in $\RFib_F$ are computed componentwise.
\end{proof}

\begin{lemma}
\label{lemma: lifting sections}
    Let $\hat{v} = (v_0,v_1,\theta_v) \colon \hat{Y} \to \hat{X}$ be an arrow of $\RFib_F$ such that $v_1$ is an equivalence, and let $s_0$ and $s_1$ be sections of $v_0$ and $v_1$. Then the space of sections $\hat{s}$ of $\hat{v}$ with $ev_0(\hat{s}) \simeq s_0$ and $ev_1(\hat{s}) \simeq s_1$ is contractible.
\end{lemma}

\begin{proof}
    Applying \eqref{eq: mapping spaces in comma category} to the slice of $\RFib_F$ over $\hat{X} = (X_0,X_1,\varphi_X)$, the space of sections of $\hat{v}$ is the pullback of the spaces of sections of $v_0$ and of $v_1$ over the space of sections of the map $\varphi_X^*F^*(v_1)$ in $\RFib_{\cA}$. Since $v_1$ is an equivalence, so is $\varphi_X^*F^*(v_1)$, and its space of sections is contractible. Hence, the space of sections of $\hat{v}$ is the product of the spaces of sections of $v_0$ and of $v_1$, and all fibers of the projection to this product are contractible.
\end{proof}

Finally, we treat intensional identity types. Let $\partial_0 \colon E_0 \to U_0$ be a representable map in $\RFib_{\cA}$ equipped with a commutative square $\sigma_0 = (\Id_0,\refl_0)$ from the diagonal $\delta_0 \colon E_0 \to E_0 \times_{U_0} E_0$ to $\partial_0$ as in Definition \ref{def: type structures} (5). For $\Gamma \in \cA$ and $a \in (U_0)_{\Gamma}$ we write $\Gamma.a := \{a\}_{\partial_0}$ and $\Gamma.a.a := \Gamma.a \times_{\Gamma} \Gamma.a$. The pullback $q_0 \colon I_0 \to E_0 \times_{U_0} E_0$ of $\partial_0$ along $\Id_0$ is representable, and its context comprehension at the generic point over $\Gamma.a.a$ is an object $I_a$ with a display map $I_a \to \Gamma.a.a$, the \textit{identity context} of $a$. The map $r_0 \colon E_0 \to I_0$ induced by $\refl_0$ corresponds to a morphism
$$r_a \colon \Gamma.a \to I_a$$
over the diagonal $\Gamma.a \to \Gamma.a.a$.

\begin{lemma}
\label{lemma: lifting identity type structures}
    Let $\hat{\partial} = (\partial_0,\partial_1,\theta_{\partial})$ be a representable arrow of $\RFib_F$ such that $\partial_1$ is univalent, let $\hat{\delta}$ be its diagonal, let $\sigma_0 = (\Id_0,\refl_0)$ be a commutative square from $\delta_0$ to $\partial_0$, and let $\sigma_1 = (\Id_1,\refl_1)$ be a pullback square from $\delta_1$ to $\partial_1$. Then the space of squares $\hat{\sigma} \in \Sq(\hat{\delta},\hat{\partial})$ with $ev_0(\hat{\sigma}) \simeq \sigma_0$ and $ev_1(\hat{\sigma}) \simeq \sigma_1$ is empty or contractible. It is non-empty if and only if $F(r_a)$ is an equivalence for all $\Gamma \in \cA$ and $a \in (U_0)_{\Gamma}$.
\end{lemma}

\begin{proof}
    Write $X_i := E_i \times_{U_i} E_i$. Since limits in $\RFib_F$ are computed componentwise, the diagonal $\hat{\delta}$ has components $\delta_0$ and $\delta_1$, and its square $\theta_{\delta}$ from $\delta_0$ to $F^*\delta_1$ is induced by $\theta_{\partial}$. As before, the space in question is the space of paths from $(\theta_{\partial} \circ \sigma_0)^{\flat}$ to $\sigma_1 \circ \theta_{\delta}^{\flat}$ in $\Sq(F_!\delta_0,\partial_1)$. We will show that the second square is always a pullback square, and that the first one is a pullback square if and only if $F(r_a)$ is an equivalence for all $a$. The claim then follows from Lemma \ref{lemma: squares into a univalent arrow} (3).

    Since $\theta_{\partial}$ satisfies the Beck--Chevalley condition, $\partial_0$ is $F$-stable, and it follows that the maps $E_0 \to U_0$, $X_0 \to U_0$, and $I_0 \to U_0$, which are composites of pullbacks of $\partial_0$, are $F$-stable representable maps whose context comprehensions at $a \in (U_0)_{\Gamma}$ are $\Gamma.a$, $\Gamma.a.a$, and $I_a$, respectively. By Lemma \ref{lemma: transposition} (1), the base changes of $F_!E_0$, $F_!X_0$, and $F_!I_0$ along $F_!a \colon \cCi/F(\Gamma) \to F_!U_0$ are represented by $F(\Gamma.a)$, $F(\Gamma.a.a)$, and $F(I_a)$, and by the Beck--Chevalley condition and $F$-stability we have $F(\Gamma.a) \simeq \{\theta_0(a)\}_{\partial_1}$ and $F(\Gamma.a.a) \simeq F(\Gamma.a) \times_{F(\Gamma)} F(\Gamma.a)$.

    The square $\theta_{\delta}^{\flat}$ from $F_!\delta_0$ to $\delta_1$ is a pullback square. This is because the induced map $F_!E_0 \to F_!X_0 \times_{X_1} E_1$ becomes, after base change along $\cCi/F(\Gamma.a.a) \to F_!X_0$, the map from $\cCi/F(\Gamma.a)$ to the pullback of the diagonal $\delta_1$ along the generic pair of points of $E_1$ over $F(\Gamma.a) \times_{F(\Gamma)} F(\Gamma.a)$, which is represented by the diagonal of $F(\Gamma.a)$ over $F(\Gamma)$. This map is an equivalence, and these base changes detect equivalences as in the proof of Lemma \ref{lemma: transposition}. Since $\sigma_1$ is a pullback square, so is $\sigma_1 \circ \theta_{\delta}^{\flat}$.

    The square $\sigma_0$ factors as the square $(r_0, id)$ from $\delta_0$ to $q_0$ followed by the pullback square from $q_0$ to $\partial_0$. The composite of the latter with $\theta_{\partial}$ satisfies the Beck--Chevalley condition, so its transpose is a pullback square from $F_!q_0$ to $\partial_1$. Therefore, $(\theta_{\partial} \circ \sigma_0)^{\flat}$ is a pullback square if and only if $F_!r_0 \colon F_!E_0 \to F_!I_0$ is an equivalence. By Lemma \ref{lemma: transposition} (3), applied to the map $r_0$ over $U_0$, this is the case if and only if $F(r_a)$ is an equivalence for all $\Gamma$ and $a$.
\end{proof}

\subsection{Univalent $\infty$-Type Theories}
\label{sect: univalent infinity type theories}

We now extend the theory of $\infty$-type theories by a notion of a cumulative hierarchy of univalent universes. Throughout, $\cDi$ denotes an $\infty$-category with representable maps.

\subsubsection{Graded universes}

\begin{definition}
\label{def: graded universe}
    A \textit{graded universe} in $\cDi$ is a sequence $(\partial_n \colon E_n \to U_n)_{n \in \N}$ of representable arrows of $\cDi$.
    \begin{enumerate}
        \item A \textit{level-wise type structure} on a graded universe consists of a $1$-type structure, a $\Sigma$-type structure, a $\Pi$-type structure, and an $\Id^+$-type structure on $\partial_n$ for every $n \in \N$ (Definition \ref{def: type structures}).
        \item A \textit{cumulativity structure} consists of a pullback square
        \[\begin{tikzcd}
        	{E_n} & {E_{n+1}} \\
        	{U_n} & {U_{n+1}}
        	\arrow["{\tilde{\ell}_n}", from=1-1, to=1-2]
        	\arrow["{\partial_n}"', from=1-1, to=2-1]
        	\arrow["\lrcorner"{anchor=center, pos=0.125}, draw=none, from=1-1, to=2-2]
        	\arrow["{\partial_{n+1}}", from=1-2, to=2-2]
        	\arrow["{\ell_n}"', from=2-1, to=2-2]
        \end{tikzcd}\]
        for every $n \in \N$.
        \item A \textit{universe structure} consists of a pullback square
        \[\begin{tikzcd}
        	{U_n} & {E_{n+1}} \\
        	1 & {U_{n+1}}
        	\arrow["{e_n}", from=1-1, to=1-2]
        	\arrow[from=1-1, to=2-1]
        	\arrow["\lrcorner"{anchor=center, pos=0.125}, draw=none, from=1-1, to=2-2]
        	\arrow["{\partial_{n+1}}", from=1-2, to=2-2]
        	\arrow["{c_n}"', from=2-1, to=2-2]
        \end{tikzcd}\]
        for every $n \in \N$.
    \end{enumerate}
\end{definition}

The intuition is as follows. A morphism $X \to U_n$ is a type of level $n$ in context $X$, and a lift of it to $E_n$ is a term of this type. The cumulativity structure says that every type of level $n$ can be regarded as a type of level $n+1$ with the same terms. The universe structure provides a closed type $c_n$ of level $n+1$, the $n$-th universe, whose terms are precisely the types of level $n$. Thus, in contrast to the universes of Section \ref{sect: univalence in TT}, the decoding function $\mathtt{El}$ is invisible: a term of the $n$-th universe \textit{is} a type of level $n$. Since every type has a level, every type lives in some universe.

To formulate function extensionality and the univalence axiom for such a graded universe, we need to express some type-theoretic constructions in $\cDi$. For this we use the following notation, which is the standard interpretation of type theory in a natural model.

\begin{construction}[Internal language]
\label{constr: internal language}
    Let $(\partial_n)_{n \in \N}$ be a graded universe in $\cDi$ with a level-wise type structure and a cumulativity structure, and let $X$ be an object of $\cDi$.
    \begin{enumerate}
        \item A \textit{type of level $n$} over $X$ is a morphism $A \colon X \to U_n$. We write $p_A \colon X.A \to X$ for the pullback of $\partial_n$ along $A$, which is a representable arrow. A \textit{term} of $A$ is a section of $p_A$, equivalently a morphism $a \colon X \to E_n$ with $\partial_n a \simeq A$. For a morphism $\sigma \colon Y \to X$ we have the type $A\sigma$ over $Y$ and $Y.A\sigma \simeq Y \times_X X.A$. All of the following constructions are given by composition with fixed morphisms of $\cDi$ and are therefore compatible with this substitution.
        \item By \eqref{eq: universal property of polynomial functor}, a pair of a type $A$ of level $n$ over $X$ and a type $B$ of level $n$ over $X.A$ is the same as a morphism $(A,B) \colon X \to P_{\partial_n}(U_n)$. We define types $\Sigma(A,B) := \Sigma \circ (A,B)$ and $\Pi(A,B) := \Pi \circ (A,B)$ of level $n$ over $X$. The $\Sigma$-type structure provides an equivalence $X.\Sigma(A,B) \simeq X.A.B$ over $X$, and the $\Pi$-type structure provides an equivalence between $X.\Pi(A,B)$ and the pushforward of $p_B$ along $p_A$. In other words, the terms of $\Pi(A,B)$ over $Y \to X$ correspond to the terms of $B$ over $Y \times_X X.A$. We write $\lambda$ and $\mathsf{app}$ for the two directions of this correspondence. For types $A$ and $B$ of level $n$ over $X$ we write $A \to B := \Pi(A,Bp_A)$ and $A \times B := \Sigma(A,Bp_A)$. Thus, terms of $A \to B$ correspond to morphisms $X.A \to X.B$ over $X$, and we define composition and identity functions accordingly.
        \item For a type $A$ of level $n$ over $X$ and terms $a,b$ of $A$, we define the type $\Id_A(a,b) := \Id_n \circ (a,b)$ of level $n$ over $X$, and for a term $a$ we have the term $\refl_a$ of $\Id_A(a,a)$ induced by $\refl_n$. Applying this to the two generic terms over $X.A.A := X.A \times_X X.A$ we obtain the type $\Id_A$ over $X.A.A$ and a morphism $r_A \colon X.A \to X.A.A.\Id_A$ over the diagonal. Evaluating the section $\elim_n$ of \eqref{eq: lifting map for identity types} at $X$ gives the elimination rule: for every type $C$ of level $n$ over $X.A.A.\Id_A$ and every term $d$ of $Cr_A$ over $X.A$ there is a term $J(C,d)$ of $C$ together with a homotopy $J(C,d)r_A \simeq d$.
        \item We write $1$ for the unit type given by the $1$-type structure, and for a type $A$ of level $n$ we write ${\Uparrow}A := \ell_n A$ for its lift to level $n+1$, so that $X.{\Uparrow}A \simeq X.A$ over $X$.
        \item Using these type constructors, we define for a term $f$ of $A \to B$ the types $\mathsf{LInv}(f)$, $\mathsf{RInv}(f)$ and $\isEquiv(f) := \mathsf{LInv}(f) \times \mathsf{RInv}(f)$ of level $n$ over $X$, as well as the type $A \simeq B := \Sigma_{f \colon A \to B}\isEquiv(f)$, exactly as in Definition \ref{def: type of eauivalences}. The identity function is canonically an equivalence, which gives a term $\mathsf{id}_A$ of $A \simeq A$.
    \end{enumerate}
\end{construction}

\begin{definition}
\label{def: funext and univalence structure}
    Let $(\partial_n)_{n \in \N}$ be a graded universe in $\cDi$ with a level-wise type structure, a cumulativity structure, and a universe structure.
    \begin{enumerate}
        \item Let $\FG_n := P_{\partial_n}(E_n \times_{U_n} E_n)$. By \eqref{eq: universal property of polynomial functor} and the $\Pi$-type structure, $\FG_n$ carries a generic quadruple $(A,B,f,g)$ consisting of a type $A$ of level $n$, a type $B$ of level $n$ over $\FG_n.A$, and two terms $f,g$ of $\Pi(A,B)$. Using the elimination rule for identity types, we obtain a term
        $$\happly_{f,g} \colon \Id_{\Pi(A,B)}(f,g) \to \Pi_{x \colon A}\Id_{B(x)}(\mathsf{app}(f,x),\mathsf{app}(g,x))$$
        over $\FG_n$ with $\happly_{f,f}(\refl_f) \simeq \lambda x.\refl_{\mathsf{app}(f,x)}$. We let $\Fext_n \to \FG_n$ be the representable arrow $\FG_n.\isEquiv(\happly_{f,g}) \to \FG_n$. A \textit{function extensionality structure} consists of a section $\fe_n$ of $\Fext_n \to \FG_n$ for every $n \in \N$.
        \item By the universe structure, the two projections $U_n \times U_n \to U_n$ are terms $x,y$ of the closed type $c_n$ of level $n+1$, pulled back to $U_n \times U_n$, and at the same time they are types of level $n$ over $U_n \times U_n$. Using the elimination rule for identity types of level $n+1$, we obtain a term
        $$\idtoeqv_{x,y} \colon \Id_{c_n}(x,y) \to {\Uparrow}(x \simeq y)$$
        over $U_n \times U_n$ with $\idtoeqv_{x,x}(\refl_x) \simeq \mathsf{id}_x$. We let $\Uvt_n \to U_n \times U_n$ be the representable arrow $(U_n \times U_n).\isEquiv(\idtoeqv_{x,y}) \to U_n \times U_n$, where $\isEquiv$ is formed at level $n+1$. A \textit{univalence structure} consists of a section $\uvt_n$ of $\Uvt_n \to U_n \times U_n$ for every $n \in \N$.
    \end{enumerate}
    A \textit{$\mathsf{HoTT}$-structure} in $\cDi$ is a graded universe together with a level-wise type structure, a cumulativity structure, a universe structure, a function extensionality structure, and a univalence structure. A $\mathsf{HoTT}$-structure is \textit{extensional} if for every $n \in \N$ the morphism $r_n \colon E_n \to I_n$ of Definition \ref{def: type structures} (5) is invertible.
\end{definition}

A function extensionality structure says that function extensionality in the form of \cite[Axiom 2.9.3]{the_univalent_foundations_program_homotopy_2013} holds for types of each level. It is well-known that this is logically equivalent to the function extensionality rules of \cite[Appendix A.4]{kapulkin_simplicial_2021} that we assumed in Section \ref{sect: preliminaries} (see \cite[§2.9, Def. 4.9.1 and Thm. 4.9.5]{the_univalent_foundations_program_homotopy_2013}, and note that the rules of loc. cit. imply weak function extensionality). A univalence structure says that the $n$-th universe satisfies the univalence axiom in the sense of Definition \ref{def: univalence in type theory}. We do not require any compatibility between the type constructors of different levels and the morphisms $\ell_n$. Type-theoretically, this means that for example $\Uparrow\Sigma(A,B)$ and $\Sigma(\Uparrow A,\Uparrow B)$ are different types of level $n+1$, which are however canonically equivalent since they have the same terms.

All objects and morphisms that appear in the definition of a $\mathsf{HoTT}$-structure are obtained from the representable arrows $\partial_n$ by forming the terminal object, pullbacks of representable arrows, and pushforwards along representable arrows, and by composing with the previously introduced structure morphisms. Consequently, the data can be introduced in countably many stages, each of which adjoins a representable arrow, an arrow, a homotopy or a section, or inverts an arrow. By the discussion in Section \ref{sect: infinity type theories} we can therefore make the following definition.

\begin{definition}[Cf.~{\cite[§6]{Nguyen_uemura_2025}}]
\label{def: the three type theories}
    \begin{enumerate}
        \item We denote as $\IUi$ the initial $\infty$-type theory equipped with a $\mathsf{HoTT}$-structure.
        \item We denote as $\IU$ the initial $1$-type theory equipped with a $\mathsf{HoTT}$-structure, and as $\tau \colon \IUi \to \IU$ the unique morphism preserving the $\mathsf{HoTT}$-structures.
        \item We denote as $\EU$ the initial $\infty$-type theory equipped with an extensional $\mathsf{HoTT}$-structure, that is, the $\infty$-type theory obtained from $\IUi$ by freely inverting the morphisms $r_n \colon E_n \to I_n$ for all $n \in \N$, and as $\gamma \colon \IUi \to \EU$ the canonical morphism.
    \end{enumerate}
\end{definition}

Thus, for every $\infty$-category with representable maps $\cDi$, the space $\REP(\IUi,\cDi)$ is the space of $\mathsf{HoTT}$-structures in $\cDi$, and $\REP(\EU,\cDi)$ is its subspace of extensional $\mathsf{HoTT}$-structures. The following lemma is the analogue of \cite[Lem. 5.16]{Nguyen_uemura_2025}.

\begin{lemma}[Cf.~{\cite[Lem.~5.16]{Nguyen_uemura_2025}}]
\label{lemma: representable arrows are pullbacks of generators}
    Let $\T$ be one of the type theories $\IUi$, $\IU$, and $\EU$. A morphism of $\T$ is a representable arrow if and only if it is a pullback of $\partial_n$ for some $n \in \N$. Moreover, every object of $\T$ can be obtained from the objects $U_n$ and $E_n$ by iterating finite limits and pushforwards along representable arrows.
\end{lemma}

\begin{proof}
    Let $R'$ be the class of morphisms of $\T$ which are pullbacks of $\partial_n$ for some $n$. It is stable under pullback and its members are representable arrows, hence exponentiable. It contains the identities by the $1$-type structures. If $v$ is a pullback of $\partial_m$ and $w$ is a pullback of $\partial_k$, then by the cumulativity structure both are pullbacks of $\partial_n$ for $n = \max(m,k)$, say $v \simeq p_A$ for a type $A$ of level $n$ over $X$ and $w \simeq p_B$ for a type $B$ of level $n$ over $X.A$, and then $vw \simeq p_{\Sigma(A,B)}$ by the $\Sigma$-type structure. Thus $R'$ is closed under composition, and $\T$ with $R'$ as its class of representable arrows is again an $\infty$-type theory $\T'$. Since pushforwards only depend on the underlying $\infty$-category, the $\mathsf{HoTT}$-structure of $\T$ is also a $\mathsf{HoTT}$-structure in $\T'$. By the universal property of $\T$ there is a morphism $G \colon \T \to \T'$ preserving the $\mathsf{HoTT}$-structures, and its composite with the inclusion $\T' \to \T$ is equivalent to the identity of $\T$. Thus the underlying functor of $G$ is equivalent to the identity, and since $G$ preserves representable arrows, every representable arrow of $\T$ is in $R'$.

    For the second claim, let $\T'' \subseteq \T$ be the smallest full subcategory which is closed under equivalence, contains the objects $U_n$ and $E_n$, and is closed under finite limits and under pushforwards along representable arrows of $\T$ between objects of $\T''$. With the representable arrows of $\T$ between its objects, $\T''$ is an $\infty$-type theory containing the $\mathsf{HoTT}$-structure of $\T$, and the inclusion $\T'' \to \T$ is a morphism. As before, the universal property of $\T$ yields a morphism $\T \to \T''$ whose composite with the inclusion is equivalent to the identity. Hence $\T'' = \T$.
\end{proof}

In particular, for a model $\cM$ of one of these type theories and $\Gamma \in \cM(\star)$, the points of $\cM(U_n)_{\Gamma}$ are the \textit{types of level $n$} in context $\Gamma$, and for such a type $A$ we write $\Gamma.A := \{A\}_{\cM(\partial_n)}$ and $p_A \colon \Gamma.A \to \Gamma$. The display maps of $\cM$ are precisely the morphisms equivalent to $p_A$ for a type $A$ of some level, and we call them \textit{display maps of level $n$} if $A$ is of level $n$. By the cumulativity structure, a display map of level $n$ is also a display map of level $n+1$. Since $\cM$ is a morphism of $\infty$-categories with representable maps, the constructions of Construction \ref{constr: internal language} are available in $\RFib_{\cM(\star)}$ and can be evaluated at every $\Gamma \in \cM(\star)$. For instance, for a type $A$ of level $n$ over $\Gamma$ we have the identity context $\Gamma.A.A.\Id_A$ and the morphism $r_A \colon \Gamma.A \to \Gamma.A.A.\Id_A$ considered before Lemma \ref{lemma: lifting identity type structures}.

\begin{remark}
\label{remark: universe objects in models}
    Let $\cM$ be a model of $\IUi$. The closed type $\cM(c_n)$ of level $n+1$ has a context comprehension $\cU_n^{\cM} \in \cM(\star)$, and the universe structure induces an equivalence $\cM(U_n) \simeq \cM(\star)/\cU_n^{\cM}$ of right fibrations. Thus $\cM(U_n)$ is representable, and so is $\cM(E_n)$, since $\cM(\partial_n)$ is a representable map. We denote the resulting morphism of $\cM(\star)$ as
    $$p_n^{\cM} \colon \tilde{\cU}_n^{\cM} \to \cU_n^{\cM},$$
    so that $\cM(\partial_n)$ is the image of $p_n^{\cM}$ under the Yoneda embedding. By the Yoneda lemma, the pullback of $p_n^{\cM}$ along any morphism $\Gamma \to \cU_n^{\cM}$ exists in $\cM(\star)$, and the display maps of level $n$ are precisely the pullbacks of $p_n^{\cM}$. In the notation of Theorem \ref{thm: theories are democratic models}, the objects $U_n$ and $E_n$ lie in $\T^r$, and $p_n^{\cM}$ is the image of $\partial_n$ under the base functor of the unique morphism from the initial model to $\cM$. Since the initial model is an initial object of $\Mod(\IUi)$, this shows that the assignment $\cM \mapsto (\cM(\star),(p_n^{\cM})_{n \in \N})$ is functorial, in the sense that it defines a functor from $\Mod(\IUi)$ to the unstraightening of the functor $\Catinf \to \Spc$, $\cCi \mapsto \prod_{n \in \N}\Fun(\Delta^1,\cCi)^{\gpd}$.
\end{remark}

\subsubsection{Models of $\IU$ and $\EU$}

\begin{proposition}
\label{prop: models of IU}
    The functor $\tau^* \colon \Mod(\IU) \to \Mod(\IUi)$ given by precomposition with $\tau$ is fully faithful. Its essential image consists of the models $\cM$ of $\IUi$ for which the right fibrations $\cM(U_n)$ and $\cM(E_n)$ have $0$-truncated fibers for all $n \in \N$. Moreover, $\tau^*$ preserves and detects democratic models, and under the equivalences of Theorem \ref{thm: theories are democratic models} it corresponds to the functor $\tau^* \colon \Th(\IU) \to \Th(\IUi)$. In particular, the latter functor is fully faithful, and a theory $K$ over $\IUi$ lies in its essential image if and only if $K(x)$ is a $0$-truncated space for all $x \in \IUi$.
\end{proposition}

\begin{proof}
    Let $\cM$ be a model of $\IU$. Since $\IU$ is an ordinary category with finite limits, the diagonal of every object of $\IU$ is a monomorphism, and since $\cM$ preserves finite limits, the diagonal of $\cM(x)$ is a monomorphism in $\RFib_{\cM(\star)}$ for all $x \in \IU$. This means that $\cM(x)$ has $0$-truncated fibers.

    Conversely, let $\cM$ be a model of $\IUi$ such that $\cM(U_n)$ and $\cM(E_n)$ have $0$-truncated fibers. The right fibrations with $0$-truncated fibers form a full subcategory $\RFib^{\leq 0}_{\cM(\star)}$ of $\RFib_{\cM(\star)}$ which is an ordinary category, is closed under finite limits, and is closed under pushforwards along representable maps, since pushforward functors are right adjoints and hence preserve $0$-truncated morphisms. By Lemma \ref{lemma: representable arrows are pullbacks of generators}, every object of $\IUi$ is obtained from the $U_n$ and $E_n$ by finite limits and pushforwards along representable arrows, so $\cM$ takes values in $\RFib^{\leq 0}_{\cM(\star)}$. The latter is a $1$-category with representable maps, and $\cM$ equips it with a $\mathsf{HoTT}$-structure. By the universal properties of $\IUi$ and $\IU$, the morphism $\cM$ factors uniquely as $\tau$ followed by a morphism $\IU \to \RFib^{\leq 0}_{\cM(\star)}$, which is a model of $\IU$.

    The same argument applies to morphisms. By Proposition \ref{prop: morphisms of models as lifts}, a morphism $\tau^*\cM \to \tau^*\cN$ with base functor $F$ is a morphism $\IUi \to \RFib_F$ lifting the pair $(\tau^*\cM,\tau^*\cN)$. It takes values in the full subcategory of those objects of $\RFib_F$ both of whose components have $0$-truncated fibers, which is again a $1$-category with representable maps, and therefore it factors uniquely through $\tau$. Thus $\tau^*$ is fully faithful. Since the representable arrows of $\IU$ and $\IUi$ are the pullbacks of the $\partial_n$ by Lemma \ref{lemma: representable arrows are pullbacks of generators}, a model $\cM$ of $\IU$ and the model $\tau^*\cM$ have the same contextual objects, and by construction $L(\tau^*\cM) = L(\cM) \circ \tau$. Finally, if $K$ is a theory over $\IUi$ with $0$-truncated values and $\cM$ is the corresponding democratic model, then every object $\Gamma \in \cM(\star)$ is obtained from the terminal object by iterated context comprehension, and the fiber $\cM(x)_{\Gamma}$ is a fiber of a map between spaces of the form $K(x')$ by \eqref{eq: universal property of polynomial functor} (see also Remark \ref{remark: generating cofibrations} below). Thus $\cM(x)_{\Gamma}$ is $0$-truncated, and $\cM$ is in the essential image of $\tau^*$.
\end{proof}

Next, we study extensional $\mathsf{HoTT}$-structures. The following lemma shows in particular that in the presence of extensional identity types, the univalence axiom for the internal universes is equivalent to the univalence of the representable arrows $\partial_n$.

\begin{lemma}
\label{lemma: extensional HoTT structures}
    Let $(\partial_n)_{n \in \N}$ be a graded universe in $\cDi$ with a level-wise type structure, a cumulativity structure, and a universe structure such that $r_n \colon E_n \to I_n$ is invertible for all $n \in \N$. Then the following hold for all $n \in \N$.
    \begin{enumerate}
        \item The commutative square of the $\Id^+$-type structure on $\partial_n$ is a pullback square, and the morphism \eqref{eq: lifting map for identity types} is invertible. For a type $A$ of level $n$ over $X$ and terms $a,b$ of $A$, the object $X.\Id_A(a,b)$ is the equalizer of the sections $a$ and $b$ of $p_A$.
        \item Let $A$ and $B$ be types of level $n$ over $X$ and let $f$ be a term of $A \to B$ with corresponding morphism $\tilde{f} \colon X.A \to X.B$ over $X$. Then $X.\isEquiv(f) \to X$ is a monomorphism, and it is invertible if and only if $\tilde{f}$ is invertible. Moreover, $X.(A \simeq B)$ is an object of equivalences between $X.A$ and $X.B$ in $\cDi/X$.
        \item The morphism $\Fext_n \to \FG_n$ is invertible.
        \item The morphism $\Uvt_n \to U_n \times U_n$ is a monomorphism, and it is invertible if and only if $\partial_n$ is univalent.
    \end{enumerate}
\end{lemma}

\begin{proof}
    (1) If $r_n$ is invertible, then $\delta \colon E_n \to E_n \times_{U_n} E_n$ is equivalent to the pullback $q_n$ of $\partial_n$ along $\Id_n$, so the square is a pullback. Moreover, precomposition with $r_n$ induces equivalences $(I_n \Rightarrow_{U_n} Z) \simeq (E_n \Rightarrow_{U_n} Z)$ for all objects $Z$ over $U_n$, from which it follows that \eqref{eq: lifting map for identity types} is invertible. The last claim holds since $X.\Id_A(a,b)$ is the pullback of $q_n \simeq \delta$ along $(a,b)$.

    (2) By Construction \ref{constr: internal language}, $X.(A \to B)$ is the exponential of $X.A$ and $X.B$ in $\cDi/X$. By (1), identity types are interpreted as equalizers. Thus, by its definition, the object $X.(A \simeq B)$ represents the right fibration of bi-invertible morphisms between $X.A$ and $X.B$ over $X$, that is, of tuples consisting of a morphism together with a left inverse and a right inverse and homotopies witnessing this. This right fibration is equivalent to the right fibration of equivalences, which is a subfibration of the right fibration of all morphisms, see \cite[Prop. 5.10]{Nguyen_uemura_2025} and Propositions \ref{prop: right fibration of equivalences is always representable} and \ref{proposition: projection from equivalence (biinv) to hom is monomorphism  infinity category}. Hence, $X.(A \simeq B) \to X.(A \to B)$ is a monomorphism through which a morphism $Y \to X.(A \to B)$ factors if and only if the corresponding morphism $Y \times_X X.A \to Y \times_X X.B$ is invertible. Since $X.\isEquiv(f) \to X$ is the pullback of this monomorphism along the section of $X.(A \to B)$ corresponding to $f$, the claim follows.

    (3) We work over $X = \FG_n$ with the generic quadruple $(A,B,f,g)$ and write $P := \Id_{\Pi(A,B)}(f,g)$ and $Q := \Pi_{x \colon A}\Id_{B(x)}(\mathsf{app}(f,x),\mathsf{app}(g,x))$. By (1), $X.P$ is the equalizer of the sections $f$ and $g$ of $X.\Pi(A,B) \to X$. By (1) and the $\Pi$-type structure, $X.Q$ is the pushforward along $p_A$ of the equalizer of the sections $\mathsf{app}(f,-)$ and $\mathsf{app}(g,-)$ of $p_B$. Since the pushforward functor along $p_A$ preserves limits and sends $p_B$ to $X.\Pi(A,B) \to X$ and the sections $\mathsf{app}(f,-)$ and $\mathsf{app}(g,-)$ to $f$ and $g$, we obtain a canonical equivalence $k \colon X.P \simeq X.Q$ over $X$, which sends the canonical point $\refl_f$ over the locus where $f$ and $g$ agree to $\lambda x.\refl_{\mathsf{app}(f,x)}$. Now $\happly_{f,g}$ also corresponds to a morphism $X.P \to X.Q$ over $X$ with this property, and since $r_n$ is invertible, a morphism out of $X.P$ over $X$ is determined by its composite with the equivalence from the locus where $f$ and $g$ agree to $X.P$ given by $\refl$. Thus $\happly_{f,g}$ corresponds to a morphism homotopic to $k$, which is invertible, and by (2) the morphism $\Fext_n = X.\isEquiv(\happly_{f,g}) \to X$ is invertible.

    (4) By the universe structure and (1) for $n+1$, the object $(U_n \times U_n).\Id_{c_n}(x,y)$ is the equalizer of the two projections $U_n \times U_n \to U_n$, that is, it is $U_n$ with the diagonal as projection, and $\refl$ is the identity under this identification. By (2) for level $n$ and the cumulativity structure, $(U_n \times U_n).{\Uparrow}(x \simeq y)$ is the object of equivalences $\myuline{\mathpzc{Eq}}(\partial_n)$ over $U_n \times U_n$. Since $\idtoeqv_{x,x}(\refl_x) \simeq \mathsf{id}_x$, the morphism over $U_n \times U_n$ corresponding to $\idtoeqv_{x,y}$ is homotopic to the morphism $|id| \colon U_n \to \myuline{\mathpzc{Eq}}(\partial_n)$. The claim now follows from (2) for level $n+1$ and the characterisation of univalence recalled after Definition \ref{def: univalent arrow general}.
\end{proof}

\begin{proposition}[Cf.~{\cite[Prop.~5.13, 5.23]{Nguyen_uemura_2025}}]
\label{prop: extensional HoTT structures}
    Let $\cDi$ be an $\infty$-category with representable maps. The map from $\REP(\EU,\cDi)$ to the space of sequences of representable arrows of $\cDi$, which sends an extensional $\mathsf{HoTT}$-structure to its underlying graded universe, is $(-1)$-truncated. Its image consists of the sequences $(\partial_n \colon E_n \to U_n)_{n \in \N}$ such that for all $n \in \N$, writing $S_n$ for the class of pullbacks of $\partial_n$,
    \begin{enumerate}
        \item $\partial_n$ is univalent,
        \item $S_n$ contains all identities and is closed under composition, fibered diagonals, and under pushforwards of morphisms in $S_n$ along morphisms in $S_n$,
        \item $\partial_n \in S_{n+1}$, and
        \item the morphism $U_n \to 1$ is in $S_{n+1}$.
    \end{enumerate}
\end{proposition}

\begin{proof}
    Let an extensional $\mathsf{HoTT}$-structure be given. By Lemma \ref{lemma: extensional HoTT structures} (4), the morphism $\Uvt_n \to U_n \times U_n$ is a monomorphism which has the section $\uvt_n$. Thus it is invertible and $\partial_n$ is univalent. The remaining conditions hold by Proposition \ref{prop: type structures on univalent arrows} and the existence of the cumulativity and universe structures.

    Conversely, let $(\partial_n)_{n \in \N}$ be a sequence of representable arrows satisfying (1)--(4). We determine the space of extensional $\mathsf{HoTT}$-structures on it stage by stage. By Proposition \ref{prop: type structures on univalent arrows}, the spaces of $1$-, $\Sigma$-, $\Pi$-, and $\Id$-type structures on $\partial_n$ are contractible. An $\Id^+$-type structure with invertible $r_n$ is the same as an $\Id$-type structure together with a section of the morphism \eqref{eq: lifting map for identity types}, which is invertible by Lemma \ref{lemma: extensional HoTT structures} (1), so the space of such structures is contractible as well. The spaces of cumulativity structures and of universe structures are spaces of pullback squares into the univalent arrows $\partial_{n+1}$, and thus they are contractible by Lemma \ref{lemma: squares into a univalent arrow} and conditions (3) and (4). Finally, by Lemma \ref{lemma: extensional HoTT structures} (3) and (4), the morphisms $\Fext_n \to \FG_n$ and $\Uvt_n \to U_n \times U_n$ are invertible, so their spaces of sections are contractible. Thus, the space of extensional $\mathsf{HoTT}$-structures on $(\partial_n)_{n \in \N}$ is contractible.
\end{proof}

\begin{corollary}
\label{cor: models of EU}
    The functor $\gamma^* \colon \Mod(\EU) \to \Mod(\IUi)$ given by precomposition with $\gamma$ is fully faithful, and its essential image consists of the models $\cM$ of $\IUi$ for which $\cM(r_n)$ is invertible for all $n \in \N$. It preserves and detects democratic models, and under the equivalences of Theorem \ref{thm: theories are democratic models} it corresponds to the functor $\gamma^* \colon \Th(\EU) \to \Th(\IUi)$. For every model $\cM$ of $\EU$ and every $n \in \N$, the representable map $\cM(\partial_n)$ is univalent, and the maps $\cM(\Fext_n) \to \cM(\FG_n)$ and $\cM(\Uvt_n) \to \cM(U_n \times U_n)$ as well as the image under $\cM$ of the morphism \eqref{eq: lifting map for identity types} for $\partial_n$ are equivalences.
\end{corollary}

\begin{proof}
    By the universal property of $\EU$, a morphism $\IUi \to \cDi$ factors through $\gamma$, in an essentially unique way, if and only if it sends the morphisms $r_n$ to equivalences. Applying this to $\cDi = \RFib_{\cM(\star)}$ gives the statement about objects. For morphisms we apply it to $\cDi = \RFib_F$ and use Proposition \ref{prop: morphisms of models as lifts} together with the fact that a morphism of $\RFib_F$ is an equivalence if and only if both of its components are. The statement about democratic models and theories follows as in the proof of Proposition \ref{prop: models of IU}. The last statement follows from Lemma \ref{lemma: extensional HoTT structures} and Proposition \ref{prop: extensional HoTT structures} applied to the extensional $\mathsf{HoTT}$-structure in $\RFib_{\cM(\star)}$ given by $\cM$.
\end{proof}

\subsection{Theories over $\EU$ are Elementary $\infty$-Toposes}
\label{sect: theories over EU}

We now show that the $\infty$-category of theories over $\EU$ is equivalent to the $\infty$-category $\ElTopinf$ of elementary $\infty$-toposes with a universe hierarchy from Definition \ref{def: infinity category of elementary infinity toposes}. This is the analogue of \cite[Thm. 5.15 and 5.25]{Nguyen_uemura_2025} recalled in Theorem \ref{thm: Nguyen Uemura}.

\begin{lemma}[Cf.~{\cite[Lem.~5.20]{Nguyen_uemura_2025}}]
\label{lemma: democratic models of EU}
    Let $\cN$ be a democratic model of $\EU$ and let $p_n := p_n^{\cN}$ be the morphisms of Remark \ref{remark: universe objects in models}. Then,
    \begin{enumerate}
        \item every morphism of $\cN(\star)$ is a display map of level $n$ for some $n \in \N$.
        \item $\cN(\star)$ has finite limits and is locally cartesian closed. For a type $A$ of level $n$ over $\Gamma$ and a type $B$ of level $n$ over $\Gamma.A$, the display map $\Gamma.\Pi(A,B) \to \Gamma$ is the pushforward of $p_B$ along $p_A$.
        \item the sequence $(p_n)_{n \in \N}$ is a universe hierarchy on $\cN(\star)$, and $S_{p_n}$ is the class of display maps of level $n$.
    \end{enumerate}
\end{lemma}

\begin{proof}
    Let $D_n$ be the class of display maps of level $n$. By Remark \ref{remark: universe objects in models}, $D_n$ is the class $S_{p_n}$ of pullbacks of $p_n$, and pullbacks of morphisms in $D_n$ along arbitrary morphisms exist. Since $\cN$ is a morphism of $\infty$-categories with representable maps, the representable map $\cN(\partial_n)$ carries $1$-, $\Sigma$-, $\Pi$-, and $\Id$-type structures, the latter by Lemma \ref{lemma: extensional HoTT structures} (1), and it is univalent by Corollary \ref{cor: models of EU}. Evaluating the corresponding pullback squares at objects of $\cN(\star)$ shows that $D_n$ contains the identities, is closed under composition, and that the fibered diagonal of a morphism in $D_n$ is again in $D_n$. By the cumulativity structure, $D_n \subseteq D_{n+1}$.

    (1) Let $D$ be the union of the classes $D_n$. It is stable under pullback, contains the identities, and is closed under composition, since two display maps are display maps of a common level. Moreover, if $u \colon x \to y$ is in $D$ and $v_1,v_2 \colon x' \to x$ are morphisms with $uv_1 \simeq uv_2$, then the equalizer of $v_1$ and $v_2$ in $\cN(\star)/y$ exists and is in $D$, since it is the pullback of the fibered diagonal of $u$ along $(v_1,v_2) \colon x' \to x \times_y x$. Since $\cN$ is democratic, for every object $x$ the morphism $x \to 1$ is a composite of display maps and hence in $D$. By \cite[Lem. 5.19]{Nguyen_uemura_2025}, a morphism $u \colon x \to y$ is in $D$ as soon as $y \to 1$ and $x \to 1$ are in $D$. Thus every morphism is in $D$.

    (2) By (1), every morphism of $\cN(\star)$ has pullbacks along arbitrary morphisms. Together with the terminal object this gives all finite limits. Let $f \colon x \to y$ and $g \colon z \to x$ be morphisms. By (1) there is $n$ such that $f \simeq p_A$ for a type $A$ of level $n$ over $y$ and $g \simeq p_B$ for a type $B$ of level $n$ over $y.A$. For every $t \colon w \to y$, the morphisms from $t$ to $y.\Pi(A,B) \to y$ over $y$ are the terms of $\Pi(A,B)t$ over $w$. Since $\cN$ preserves the pullback square of the $\Pi$-type structure and the polynomial functor $P_{\partial_n}$, they correspond by \eqref{eq: universal property of polynomial functor} to the terms of $B$ over $w \times_y y.A$, that is, to the morphisms from $f^*t$ to $g$ over $x$. This equivalence is natural in $t$, so $y.\Pi(A,B) \to y$ is the pushforward of $g$ along $f$. Hence $f^*$ has a right adjoint and $\cN(\star)$ is locally cartesian closed.

    (3) Since $\cN(\partial_n)$ is univalent and is the image of $p_n$ under the Yoneda embedding, $p_n$ is univalent by Lemma \ref{lemma: yoneda preserves univalence}, which is (U1). We have seen that $D_n = S_{p_n}$ contains the identities and is closed under composition and fibered diagonals, and by (2) it is closed under pushforwards, which is (U2). Since $p_n$ is a display map of level $n$, hence of level $n+1$, we get (U3). The object $\cU_n^{\cN}$ is the context comprehension of the closed type $\cN(c_n)$ of level $n+1$, which gives (U4), and (U5) is (1).
\end{proof}

The following proposition makes precise in which sense a morphism into a model of $\EU$ is determined by its base functor. It will also be the key to the identification of the functor $\gamma_!\tau^*$ in Section \ref{sect: establishing the equivalence}.

\begin{proposition}[Cf.~{\cite[proof of Lem.~6.17]{Nguyen_uemura_2025}}]
\label{prop: rigidity}
    Let $\cM$ be a model of $\IUi$, let $\cN$ be a democratic model of $\EU$, and let $F \colon \cM(\star) \to \cN(\star)$ be a functor. The space of morphisms $\cM \to \gamma^*\cN$ of models of $\IUi$ with base functor $F$ is empty or contractible. It is non-empty if and only if the following conditions are satisfied.
    \begin{enumerate}
        \item[(R1)] $F$ preserves terminal objects.
        \item[(R2)] $F$ preserves pullbacks of display maps: for every $n \in \N$, every type $A$ of level $n$ over $\Gamma \in \cM(\star)$ and every morphism $\sigma \colon \Delta \to \Gamma$, the image under $F$ of the pullback square exhibiting $\Delta.A\sigma$ as the pullback of $\Gamma.A$ along $\sigma$ is a pullback square.
        \item[(R3)] $F$ preserves the universes: $F(p_n^{\cM}) \simeq p_n^{\cN}$ in $\Fun(\Delta^1,\cN(\star))$ for every $n \in \N$.
        \item[(R4)] $F$ preserves $\Pi$-types: for every $n \in \N$, every type $A$ of level $n$ over $\Gamma$ and every type $B$ of level $n$ over $\Gamma.A$, the canonical morphism from $F(\Gamma.\Pi(A,B))$ to the pushforward of $F(p_B)$ along $F(p_A)$, which is the transpose of the image under $F$ of the evaluation morphism $\Gamma.\Pi(A,B) \times_{\Gamma} \Gamma.A \to \Gamma.A.B$, is an equivalence.
        \item[(R5)] $F$ inverts reflexivity: for every $n \in \N$ and every type $A$ of level $n$ over $\Gamma$, the morphism $F(r_A) \colon F(\Gamma.A) \to F(\Gamma.A.A.\Id_A)$ is an equivalence.
    \end{enumerate}
\end{proposition}

\begin{proof}
    If the space is non-empty, then (R1) holds by the definition of a morphism of models, so we may assume (R1). By Proposition \ref{prop: morphisms of models as lifts} and the universal property of $\IUi$, the space in question is the space of $\mathsf{HoTT}$-structures in $\RFib_F$ whose images under $ev_0$ and $ev_1$ are the $\mathsf{HoTT}$-structures in $\RFib_{\cM(\star)}$ and $\RFib_{\cN(\star)}$ given by $\cM$ and $\gamma^*\cN$. This space is the limit of a tower in which the fibers of the transition maps are the spaces of lifts of the individual pieces of data. We show that each of these fibers is empty or contractible and determine when it is non-empty. Then the limit is empty or contractible as well, and it is non-empty if and only if all the fibers are. Recall from Corollary \ref{cor: models of EU} that the representable maps $\cN(\partial_n)$ are univalent and from Lemma \ref{lemma: democratic models of EU} that $\cN(\star)$ has finite limits, and thus the results of Section \ref{sect: squares into univalent maps} apply. Recall also that $ev_0$ and $ev_1$ are morphisms of $\infty$-categories with representable maps, so that all objects and morphisms of $\RFib_F$ constructed from a partial lift of the structure have the corresponding objects and morphisms for $\cM$ and $\cN$ as their components.

    \textit{The graded universe.} By Lemma \ref{lemma: lifting pullback squares} (1), the space of representable arrows $\hat{\partial}_n$ of $\RFib_F$ with components $\cM(\partial_n)$ and $\cN(\partial_n)$ is empty or contractible, and it is non-empty if and only if $\cM(\partial_n)$ is $F$-stable, which is (R2) for the level $n$, and
    \begin{enumerate}
        \item[(R2')] $F$ sends display maps of level $n$ of $\cM$ to display maps of level $n$ of $\cN$.
    \end{enumerate}
    For the remainder of the proof we assume that the arrows $\hat{\partial}_n = (\cM(\partial_n),\cN(\partial_n),\theta_n)$ are given.

    \textit{$1$-types, $\Sigma$-types, and cumulativity.} These structures are pullback squares from $\hat{f}$ to $\hat{\partial}_n$, respectively $\hat{\partial}_{n+1}$, where $\hat{f}$ is the identity of the terminal object, the arrow $\hat{\partial}_n \otimes \hat{\partial}_n$, or the arrow $\hat{\partial}_n$. In each case $\hat{f}$ is a representable arrow of $\RFib_F$. For $\hat{\partial}_n \otimes \hat{\partial}_n$ this holds because it is a composite of two pullbacks of $\hat{\partial}_n$. By Lemma \ref{lemma: lifting pullback squares} (2) the spaces of lifts are contractible.

    \textit{$\Pi$-types.} A lift of the $\Pi$-type structure is a pullback square from $\hat{f} = P_{\hat{\partial}_n}(\hat{\partial}_n)$ to $\hat{\partial}_n$ lifting the given ones. By Lemma \ref{lemma: lifting pullback squares} (2), the space of lifts is contractible if the square $\theta_f$ from $\cM(P_{\partial_n}(\partial_n))$ to $F^*\cN(P_{\partial_n}(\partial_n))$ satisfies the Beck--Chevalley condition, and empty otherwise. A point of $\cM(P_{\partial_n}(U_n))$ over $\Gamma$ is a pair $(A,B)$ as in (R4), and by the $\Pi$-type structure of $\cM$ the context comprehension of $(A,B)$ with respect to $\cM(P_{\partial_n}(\partial_n))$ is $\Gamma.\Pi(A,B)$. The image of $(A,B)$ in $\cN(P_{\partial_n}(U_n))$ is a pair of types with display maps $F(p_A)$ and $F(p_B)$, and by Lemma \ref{lemma: democratic models of EU} (2) its context comprehension is the pushforward of $F(p_B)$ along $F(p_A)$. Unwinding the definitions, the morphism \eqref{eq: Beck Chevalley map} is the canonical morphism of (R4). Thus the space of lifts of the $\Pi$-type structure of level $n$ is contractible if (R4) holds for the level $n$ and empty otherwise.

    \textit{The universe structure.} A lift of the universe structure is a pullback square from $\hat{f} = (\hat{U}_n \to \hat{1})$ to $\hat{\partial}_{n+1}$ lifting the given ones. The components of $\hat{f}$ are the maps from $\cM(U_n)$ and $\cN(U_n)$ to the terminal right fibrations, which are representable by Remark \ref{remark: universe objects in models}. Their context comprehensions at the unique points over $\Gamma$ and $F(\Gamma)$ are $\Gamma \times \cU_n^{\cM}$ and $F(\Gamma) \times \cU_n^{\cN}$. By (R1) and (R2), the functor $F$ preserves the product $\Gamma \times \cU_n^{\cM}$, which is a pullback of the display map $\cU_n^{\cM} \to 1$. Thus, by Lemma \ref{lemma: lifting pullback squares} (2), the space of lifts is contractible if the morphism $\chi_n \colon F(\cU_n^{\cM}) \to \cU_n^{\cN}$ induced by the map $\cM(U_n) \to F^*\cN(U_n)$ is an equivalence, and empty otherwise. Since $\theta_n$ satisfies the Beck--Chevalley condition, $\chi_n$ is the bottom morphism of a pullback square from $F(p_n^{\cM})$ to $p_n^{\cN}$. If $\chi_n$ is an equivalence, this pullback square is an equivalence $F(p_n^{\cM}) \simeq p_n^{\cN}$. Conversely, an equivalence $F(p_n^{\cM}) \simeq p_n^{\cN}$ is a pullback square, hence homotopic to the former square by Lemma \ref{lemma: squares into univalent morphism are unique}, and thus $\chi_n$ is an equivalence. Therefore, the space of lifts is contractible if (R3) holds for $n$ and empty otherwise.

    \textit{Identity types.} By Lemma \ref{lemma: extensional HoTT structures} (1), the commutative square of the $\Id^+$-type structure of $\cN(\partial_n)$ is a pullback square. By Lemma \ref{lemma: lifting identity type structures}, the space of lifts of the commutative square of the $\Id^+$-type structure of level $n$ is contractible if (R5) holds for the level $n$ and empty otherwise. Given such a lift, the eliminator is a section of the morphism \eqref{eq: lifting map for identity types} formed in $\RFib_F$, whose component in $\RFib_{\cN(\star)}$ is an equivalence by Corollary \ref{cor: models of EU}. By Lemma \ref{lemma: lifting sections} the space of lifts of the eliminator is contractible.

    \textit{Function extensionality and univalence.} Given lifts of all the previous structures, a lift of $\fe_n$ is a section of the arrow $\hat{\Fext}_n \to \hat{\FG}_n$ of $\RFib_F$ lifting the given sections, and similarly for $\uvt_n$. The components of these arrows in $\RFib_{\cN(\star)}$ are equivalences by Corollary \ref{cor: models of EU}, so the spaces of lifts are contractible by Lemma \ref{lemma: lifting sections}.

    Altogether, the space of morphisms with base functor $F$ is empty or contractible, and it is non-empty if and only if (R1), (R2), (R2'), (R3), (R4), and (R5) hold. Finally, (R2') follows from (R2) and (R3). This is because a display map of level $n$ of $\cM$ is a pullback of $p_n^{\cM}$ by Remark \ref{remark: universe objects in models}, this pullback is preserved by $F$ by (R2), and hence its image is a pullback of $F(p_n^{\cM}) \simeq p_n^{\cN}$.
\end{proof}

\begin{construction}[Cf.~{\cite[proof of Thm.~5.15]{Nguyen_uemura_2025}}]
\label{constr: model from hierarchy}
    Let $(\cCi,\mathfrak{p})$ be an elementary $\infty$-topos with a universe hierarchy such that $\cCi$ is small. We regard $\cCi$ as an $\infty$-category with representable maps in which all morphisms are representable arrows. The conditions (U1)--(U4) of Definition \ref{def: universe hierarchy infty cat} are precisely the conditions of Proposition \ref{prop: extensional HoTT structures} for the sequence $\mathfrak{p}$, so there is an essentially unique extensional $\mathsf{HoTT}$-structure in $\cCi$ with underlying graded universe $\mathfrak{p}$, i.e. an essentially unique morphism $H_{\mathfrak{p}} \colon \EU \to \cCi$ of $\infty$-categories with representable maps with $H_{\mathfrak{p}}(\partial_n) \simeq p_n$. Composing with the Yoneda embedding of $\cCi$, which is a morphism of $\infty$-categories with representable maps, we obtain a model
    $$\cR_{(\cCi,\mathfrak{p})} \colon \EU \xrightarrow{H_{\mathfrak{p}}} \cCi \to \RFib_{\cCi}$$
    of $\EU$ with base $\cCi$. The representable map $\cR_{(\cCi,\mathfrak{p})}(\partial_n)$ is the image of $p_n$ under the Yoneda embedding, so that the types of level $n$ over $x \in \cCi$ are the morphisms $x \to u_n$, the display maps of level $n$ are the morphisms in $S_{p_n}$, and $p_n^{\cR_{(\cCi,\mathfrak{p})}} \simeq p_n$. By (U5), for every object $x$ the morphism $x \to 1$ is a display map, so $\cR_{(\cCi,\mathfrak{p})}$ is democratic.
\end{construction}

\begin{theorem}[Cf.~{\cite[Thm.~5.15, 5.25]{Nguyen_uemura_2025}}]
\label{thm: theories over EU are elementary infinity toposes}
    The assignment $\cN \mapsto (\cN(\star),(p_n^{\cN})_{n \in \N})$ extends to an equivalence of $\infty$-categories
    $$\Psi \colon \Moddem(\EU) \xrightarrow{\ \simeq\ } \ElTopinf.$$
    Consequently, $\Th(\EU) \simeq \ElTopinf$. An inverse of $\Psi$ is given on objects by the models $\cR_{(\cCi,\mathfrak{p})}$ of Construction \ref{constr: model from hierarchy}.
\end{theorem}

\begin{proof}
    By Remark \ref{remark: universe objects in models}, applied to the models $\gamma^*\cN$, the assignment $\cN \mapsto (\cN(\star),(p_n^{\cN})_{n \in \N})$ is a functor from $\Moddem(\EU)$ to the unstraightening of the functor $\Catinf \to \Spc$ sending $\cCi$ to $\prod_{n \in \N}\Fun(\Delta^1,\cCi)^{\gpd}$, compatible with the forgetful functors to $\Catinf$. By Lemma \ref{lemma: democratic models of EU}, it sends objects to elementary $\infty$-toposes with a universe hierarchy. Let $G \colon \cN' \to \cN$ be a morphism of democratic models of $\EU$. Its base functor satisfies the conditions (R1)--(R5) of Proposition \ref{prop: rigidity}, applied to $\cM = \gamma^*\cN'$. Since every morphism of $\cN'(\star)$ is a display map by Lemma \ref{lemma: democratic models of EU}, (R1) and (R2) say that the base functor preserves finite limits, and by Lemma \ref{lemma: democratic models of EU} (2), (R4) says that it preserves pushforwards. Thus the base functor is locally cartesian closed. Since the inclusion of $\LCCCinf$ into $\Catinf$ induces $(-1)$-truncated maps on mapping spaces, it follows that the functor above factors through a functor $\Psi \colon \Moddem(\EU) \to \ElTopinf$.

    We show that $\Psi$ is fully faithful. Let $\cN'$ and $\cN$ be democratic models of $\EU$ and consider the commutative triangle
    \[\begin{tikzcd}
    	{\Map_{\Moddem(\EU)}(\cN',\cN)} && {\Map_{\ElTopinf}(\Psi(\cN'),\Psi(\cN))} \\
    	& {\Map_{\Catinf}(\cN'(\star),\cN(\star)).}
    	\arrow["\Psi", from=1-1, to=1-3]
    	\arrow[from=1-1, to=2-2]
    	\arrow[from=1-3, to=2-2]
    \end{tikzcd}\]
    Since $\gamma^*$ is fully faithful by Corollary \ref{cor: models of EU}, the left map is $(-1)$-truncated by Proposition \ref{prop: rigidity}, and its image consists of the functors satisfying (R1)--(R5). The right map is $(-1)$-truncated by Proposition \ref{prop: mapping spaces of ElTop}, and its image consists of the logical functors. As we have just seen, a functor satisfying (R1)--(R5) is locally cartesian closed and it is logical by (R3). Conversely, a logical functor satisfies (R1)--(R4), and it satisfies (R5) since the morphisms $r_A$ are already equivalences in $\cN'(\star)$, because $\cN'(r_n)$ is invertible. Thus, both maps are $(-1)$-truncated with the same image, and therefore the top map is an equivalence.

    Finally, $\Psi$ is essentially surjective since $\Psi(\cR_{(\cCi,\mathfrak{p})}) \simeq (\cCi,\mathfrak{p})$ for every object $(\cCi,\mathfrak{p})$ of $\ElTopinf$ by Construction \ref{constr: model from hierarchy}. The equivalence $\Th(\EU) \simeq \Moddem(\EU)$ is Theorem \ref{thm: theories are democratic models}.
\end{proof}

\begin{remark}
    The proof of Theorem \ref{thm: theories over EU are elementary infinity toposes} shows that an elementary $\infty$-topos with a universe hierarchy $(\cCi,\mathfrak{p})$ is the same as a small finitely complete locally cartesian closed $\infty$-category $\cCi$ together with a morphism of $\infty$-categories with representable maps $H \colon \EU \to \cCi$ such that every morphism of $\cCi$ is a pullback of $H(\partial_n)$ for some $n$, and that a logical functor is a locally cartesian closed functor commuting with these morphisms. In this sense $\EU$ is the \textit{theory of elementary $\infty$-toposes}. In the same way, the type theories $\mathbb{E}_{\infty}$ and $\EPi$ of \cite{Nguyen_uemura_2025} are the theories of finitely complete and of locally cartesian closed $\infty$-categories.
\end{remark}

\section{Establishing the Equivalence}
\label{sect: establishing the equivalence}

In this section we prove that the $\infty$-localisation is a Dwyer--Kan equivalence between the category of models of HoTT and the $\infty$-category $\ElTopinf$ of elementary $\infty$-toposes. We keep the notation of Section \ref{sect: internal language}, in particular the type theories $\IU \xleftarrow{\tau} \IUi \xrightarrow{\gamma} \EU$ of Definition \ref{def: the three type theories}. The structure of the argument is the one of \cite[§6]{Nguyen_uemura_2025}. Since the proof of the corresponding statement for $\Pi$-types in \cite[Thm. 6.25]{Nguyen_uemura_2025} is only sketched there, and since several steps of the argument for identity types in loc. cit. are stated without proof, we give complete arguments for all steps. The case of $\Pi$-types without universes is then obtained by specialisation in Theorem \ref{thm: internal language LCCC}.

The section is organised as follows. In Section \ref{sect: models of HoTT} we define the category $\CxlHoTT$ of models of homotopy type theory as the category of democratic models of $\IU$, unwind this definition in type-theoretic terms, and identify its weak equivalences. In Section \ref{sect: the functor Cl} we show that the composite $\gamma_!\tau^*$ computes the $\infty$-localisation of a model, so that, combined with Theorem \ref{thm: theories over EU are elementary infinity toposes}, it is identified with the functor $\Cl$ of the conjecture. To show that $\Cl$ induces an equivalence after localisation we use Cisinski's criterion, which requires classes of cofibrations and trivial fibrations. These are introduced in Section \ref{sect: cofibrations and trivial fibrations}. The main technical input is the coherence theorem of Section \ref{sect: coherence}, which says that cofibrant models of $\IUi$ can be strictified to models of $\IU$. In Section \ref{sect: the internal language theorem} we assemble these results to prove the internal language theorem (Theorem \ref{thm: internal language theorem}), and in Section \ref{sect: the case of Pi types} we explain how the same arguments give a complete proof of the result of Nguyen and Uemura for locally cartesian closed $\infty$-categories.

\subsection{Models of Homotopy Type Theory}
\label{sect: models of HoTT}

\begin{definition}
\label{def: CxlCat HoTT}
    We define the category of models of homotopy type theory as the category
    $$\CxlHoTT := \Moddem(\IU) \simeq \Th(\IU)$$
    of democratic models of the $1$-type theory $\IU$. A morphism $F$ in $\CxlHoTT$ is a \textit{weak equivalence} if $\gamma_!\tau^*(F)$ is an equivalence in $\Th(\EU)$. We write $L(\CxlHoTT)$ for the $\infty$-localisation of $\CxlHoTT$ at the weak equivalences.
\end{definition}

By Proposition \ref{prop: models of IU}, $\CxlHoTT$ is (equivalent to) an ordinary category, namely the locally finitely presentable category $\Th(\IU)$ of finite limit preserving functors from $\IU$ to sets. We will see in Corollary \ref{cor: weak equivalences} that the weak equivalences are precisely the type-theoretic equivalences of \cite[Def. 3.1]{kapulkin_homotopy_2018}.

\begin{remark}
\label{remark: syntax of IU}
    By \cite{uemura_general_2023}, the democratic models of a $1$-type theory are the contextual models of the corresponding type theory in the usual sense, cf. \cite[§6]{Nguyen_uemura_2025}. Unwinding Definitions \ref{def: graded universe} and \ref{def: funext and univalence structure}, a model $\cM \in \CxlHoTT$ is thus a model of the following dependent type theory. There are judgements $\Gamma \vdash A \ \mathsf{type}_n$ for every level $n \in \N$, and $\Gamma \vdash a : A$. For every level $n$, the types of level $n$ are closed under the unit type, $\Sigma$-types, $\Pi$-types with the $\beta$- and $\eta$-rule, and intensional identity types, and function extensionality holds. Every type $A$ of level $n$ has a lift ${\Uparrow}A$ of level $n+1$ with the same terms. For every level $n$ there is a closed type $\cU_n$ of level $n+1$ whose terms in context $\Gamma$ are the types of level $n$ in context $\Gamma$, and $\cU_n$ satisfies the univalence axiom. Contexts are finite lists of types of arbitrary levels, and every object of $\cM(\star)$ is of the form $1.A_1.\cdots.A_k$ for such a list.

    In terms of Section \ref{sect: univalence in TT}, the underlying category $\cM(\star)$ is a categorical model with $\Sigma$-, $\Pi$-, and $\mathtt{Id}$-structure, where types of different levels are combined by first lifting them to a common level, satisfying the $\Pi$-$\eta$ rule and function extensionality. The context comprehension $\cU_n := \cU_n^{\cM}$ of the $n$-th universe together with the generic type of level $n$ over it, whose dependent projection is the morphism $p_n^{\cM}$ of Remark \ref{remark: universe objects in models}, is a universe which is closed under the type constructors and satisfies the univalence axiom in the sense of Definition \ref{def: univalent universe in contextual category}, because the section $\uvt_n$ is by construction a term witnessing that $\mathsf{idToEquiv}$ is an equivalence. Every type of level $n$ is classified by this universe, and every type of a level $m \leq n$ is classified by it up to the canonical isomorphism between the context extensions by a type and by its lift. In this sense, $\cM(\star)$ has enough univalent universes. Hence, the objects of $\CxlHoTT$ are models of HoTT in the sense of \cite{apol_petrowitsch_2026} in which, in addition, the universes are organised in a cumulative hierarchy indexed by $\N$ that exhausts all types, and the morphisms are the functors preserving all of this structure strictly. This is the semantic counterpart of the type theory of \cite{the_univalent_foundations_program_homotopy_2013} without higher inductive types.
\end{remark}

\begin{proposition}
\label{prop: models of IU are tribes}
    Let $\cM \in \CxlHoTT$. Call a morphism of $\cM(\star)$ a fibration if it is isomorphic to a display map.
    \begin{enumerate}
        \item With this class of fibrations, $\cM(\star)$ is a $\pi$-tribe. For a type $A$ of level $n$ over $\Gamma$, the factorisation $\Gamma.A \xrightarrow{r_A} \Gamma.A.A.\Id_A \to \Gamma.A.A$ of the diagonal is a fibered path object of $p_A$, and for a type $B$ of level $n$ over $\Gamma.A$ we have $\Pi_{p_A}(p_B) \cong (\Gamma.\Pi(A,B) \to \Gamma)$.
        \item The sequence $(p_n^{\cM})_{n \in \N}$ is a universe hierarchy on the $\pi$-tribe $\cM(\star)$ in the sense of Definition \ref{def: universe hierarchy tribe}, and $S_{p_n^{\cM}}$ is the class of morphisms isomorphic to display maps of level $n$.
        \item Every morphism $F \colon \cM \to \cM'$ in $\CxlHoTT$ induces a functor $F(\star)$ which preserves the terminal object, fibrations, pullbacks along fibrations, and homotopy equivalences.
    \end{enumerate}
\end{proposition}

\begin{proof}
    (1) By Lemma \ref{lemma: representable arrows are pullbacks of generators}, the display maps of $\cM$ are the display maps of some level, and by the cumulativity and $\Sigma$-type structures every composite of display maps is isomorphic to a display map, as in the proof of that lemma. By Remark \ref{remark: syntax of IU}, $\cM(\star)$ is a categorical model with $\Sigma$- and $\mathtt{Id}$-structure, hence a tribe by \cite[Prop. 9.7]{kapulkin_internal_2019}, in which the identity contexts provide fibered path objects, and since it has a $\Pi$-structure satisfying the $\eta$-rule and function extensionality, it is a $\pi$-tribe by \cite[Prop. 5.4]{kapulkin_locally_2017}, with $\Pi_{p_A}(p_B)$ given by the $\Pi$-structure.

    (2) By Remark \ref{remark: universe objects in models}, the class $S_{p_n^{\cM}}$ of pullbacks of $p_n^{\cM}$ is the class of morphisms isomorphic to display maps of level $n$. By Remark \ref{remark: syntax of IU} and Proposition \ref{prop: univalent universe is univalent fibration}, $p_n^{\cM}$ is a univalent fibration, which is (T1). The class $S_{p_n^{\cM}}$ contains the identity of the terminal object by the $1$-type structure of level $n$, and it is closed under composition, path objects, and $\Pi$ by the $\Sigma$-, $\Id^+$-, and $\Pi$-type structures of level $n$ together with (1). This is (T2). The conditions (T3) and (T4) hold by the cumulativity and universe structures, and (T5) holds since every fibration is isomorphic to a display map of some level.

    (3) A morphism of models preserves terminal objects and context comprehension, hence display maps and their pullbacks. Since it commutes with the $\Id^+$-type structures, it sends the path objects of (1) to path objects and therefore preserves homotopies and homotopy equivalences.
\end{proof}

\subsection{The Functor $\Cl$}
\label{sect: the functor Cl}

For $\cM \in \CxlHoTT$ we write $\gamma_{\cM} \colon \cM(\star) \to \cM(\star)_{\infty}$ for the $\infty$-localisation of the tribe $\cM(\star)$ at the homotopy equivalences and $\mathfrak{p}^{\cM}$ for the sequence $(p_n^{\cM})_{n \in \N}$. The functor $\gamma^* \colon \Moddem(\EU) \to \Moddem(\IUi)$ corresponds to $\gamma^* \colon \Th(\EU) \to \Th(\IUi)$ by Corollary \ref{cor: models of EU} and hence has a left adjoint, which we also denote as $\gamma_!$. The following theorem says that, for $\cM \in \CxlHoTT$, the elementary $\infty$-topos corresponding to $\gamma_!\tau^*\cM$ under Theorem \ref{thm: theories over EU are elementary infinity toposes} is the $\infty$-localisation of $\cM(\star)$. In other words, $\gamma_!\tau^*$ is a type-theoretic description of the functor $\Cl$.

\begin{theorem}
\label{thm: gamma shriek is the localisation}
    Let $\cM \in \CxlHoTT$.
    \begin{enumerate}
        \item The pair $(\cM(\star)_{\infty},\gamma_{\cM}(\mathfrak{p}^{\cM}))$ is an elementary $\infty$-topos with a universe hierarchy.
        \item For every democratic model $\cN$ of $\EU$ there is an equivalence
        $$\Map_{\Mod(\IUi)}(\tau^*\cM,\gamma^*\cN) \simeq \Map_{\ElTopinf}((\cM(\star)_{\infty},\gamma_{\cM}(\mathfrak{p}^{\cM})),\Psi(\cN))$$
        which is natural in $\cN$ and sends a morphism with base functor $F$ to the essentially unique functor $G$ with $G\gamma_{\cM} \simeq F$.
        \item There is an equivalence $\Psi(\gamma_!\tau^*\cM) \simeq (\cM(\star)_{\infty},\gamma_{\cM}(\mathfrak{p}^{\cM}))$ in $\ElTopinf$ under which the base functor of the unit $\tau^*\cM \to \gamma^*\gamma_!\tau^*\cM$ corresponds to $\gamma_{\cM}$.
    \end{enumerate}
\end{theorem}

\begin{proof}
    (1) follows from Proposition \ref{prop: models of IU are tribes} and Theorem \ref{theorem: tribe with hierarchy presents topos with hierarchy}.

    (2) Write $\cCi := \cM(\star)_{\infty}$. By Proposition \ref{prop: rigidity}, the forgetful map from the left hand side to $\Map_{\Catinf}(\cM(\star),\cN(\star))$ is $(-1)$-truncated and its image consists of the functors satisfying (R1)--(R5). By Proposition \ref{prop: mapping spaces of ElTop} and the universal property of the localisation, the map from the right hand side to $\Map_{\Catinf}(\cM(\star),\cN(\star))$ sending $G$ to $G\gamma_{\cM}$ is $(-1)$-truncated as well, and its image consists of the functors of the form $G\gamma_{\cM}$ for a logical functor $G \colon \cCi \to \cN(\star)$. Both maps are natural in $\cN$. It therefore suffices to show that a functor $F \colon \cM(\star) \to \cN(\star)$ satisfies (R1)--(R5) if and only if $F \simeq G\gamma_{\cM}$ for a logical functor $G$.

    Suppose that $F$ satisfies (R1)--(R5). We first show that $F$ sends homotopy equivalences to equivalences. Let $\Gamma \in \cM(\star)$. Since $\Gamma \to 1$ is a fibration, $\Gamma \cong 1.A$ for a closed type $A$ of some level, and by Proposition \ref{prop: models of IU are tribes} the object $P\Gamma := 1.A.A.\Id_A$ with the morphisms $r_A \colon \Gamma \to P\Gamma$ and $(\partial_0,\partial_1) \colon P\Gamma \to \Gamma \times \Gamma$ is a path object of $\Gamma$. Since $\partial_0r_A = \partial_1r_A = id$ and $F(r_A)$ is an equivalence by (R5), the morphisms $F(\partial_0)$ and $F(\partial_1)$ are both inverse to $F(r_A)$ and hence homotopic. If $f,g \colon \Delta \to \Gamma$ are homotopic via a homotopy $H \colon \Delta \to P\Gamma$, then $F(f) = F(\partial_0)F(H)$ and $F(g) = F(\partial_1)F(H)$ are homotopic. It follows that $F$ sends homotopy equivalences to equivalences. Thus $F \simeq G\gamma_{\cM}$ for an essentially unique functor $G \colon \cCi \to \cN(\star)$. By (R1), (R2), and \cite[Prop. 7.5.6]{cisinski_higher_2019} (see also \cite[Cor. 6.16]{Nguyen_uemura_2025}), the functor $G$ preserves finite limits, since $F$ preserves the terminal object and pullbacks along fibrations. To see that $G$ preserves pushforwards, let $g_1 \colon a \to b$ and $g_2 \colon z \to a$ be morphisms of $\cCi$. By Theorem \ref{theorem: tribe with hierarchy presents topos with hierarchy} and its proof, there are $n \in \N$, a type $A$ of level $n$ over some $\Gamma$, and a type $B$ of level $n$ over $\Gamma.A$ such that $g_1 \simeq \gamma_{\cM}(p_A)$ and $g_2 \simeq \gamma_{\cM}(p_B)$ compatibly, and the canonical morphism from $\gamma_{\cM}(\Gamma.\Pi(A,B))$ to the pushforward of $\gamma_{\cM}(p_B)$ along $\gamma_{\cM}(p_A)$ is an equivalence. The canonical comparison morphism of (R4) for $F \simeq G\gamma_{\cM}$ is the composite of the image under $G$ of this equivalence and of the canonical comparison morphism from $G$ applied to the pushforward of $g_2$ along $g_1$ to the pushforward of $G(g_2)$ along $G(g_1)$. By (R4), the latter is an equivalence. Thus $G$ is locally cartesian closed, and it is logical by (R3).

    Conversely, let $G$ be a logical functor and $F := G\gamma_{\cM}$. Since $\gamma_{\cM}$ preserves the terminal object and pullbacks along fibrations and $G$ preserves finite limits, $F$ satisfies (R1) and (R2). It satisfies (R3) since $G$ is logical, and (R4) since $\gamma_{\cM}$ commutes with the pushforward of fibrations along fibrations as recalled above and $G$ is locally cartesian closed. Finally, $r_A$ is a homotopy equivalence, so $\gamma_{\cM}(r_A)$ is an equivalence, which gives (R5).

    (3) For every democratic model $\cN$ of $\EU$ we have equivalences
    $$\Map(\gamma_!\tau^*\cM,\cN) \simeq \Map(\tau^*\cM,\gamma^*\cN) \simeq \Map_{\ElTopinf}((\cCi,\gamma_{\cM}(\mathfrak{p}^{\cM})),\Psi(\cN))$$
    which are natural in $\cN$, by adjunction and (2). Since $\Psi$ is an equivalence by Theorem \ref{thm: theories over EU are elementary infinity toposes}, the Yoneda lemma yields the equivalence $\Psi(\gamma_!\tau^*\cM) \simeq (\cCi,\gamma_{\cM}(\mathfrak{p}^{\cM}))$. Under these equivalences, the unit of the adjunction corresponds to the identity of $(\cCi,\gamma_{\cM}(\mathfrak{p}^{\cM}))$, whose associated base functor is $\gamma_{\cM}$ by (2).
\end{proof}

\begin{definition}
\label{def: the functor Cl}
    We define the functor $\Cl \colon \CxlHoTT \to \ElTopinf$ as the composite
    $$\CxlHoTT = \Moddem(\IU) \xrightarrow{\ \tau^*\ } \Moddem(\IUi) \xrightarrow{\ \gamma_!\ } \Moddem(\EU) \xrightarrow{\ \Psi\ } \ElTopinf.$$
\end{definition}

\begin{corollary}
\label{cor: Cl is the localisation}
    For every $\cM \in \CxlHoTT$ we have $\Cl(\cM) \simeq (\cM(\star)_{\infty},\gamma_{\cM}(\mathfrak{p}^{\cM}))$. Moreover, the composite of $\Cl$ with the forgetful functor $\ElTopinf \to \LCCCinf$ is naturally equivalent to the functor which sends a model $\cM$ to the $\infty$-localisation $\cM(\star)_{\infty}$ of its underlying category and a morphism $F$ to the functor induced by $F(\star)$. In particular, the diagram
    \[\begin{tikzcd}
    	{\CxlHoTT} && {\ElTopinf} \\
    	{\mathbf{CxlCat}_{\mathtt{Id},1,\Sigma,\Pi}} && {\LCCCinf}
    	\arrow["{\Cl}", from=1-1, to=1-3]
    	\arrow[from=1-1, to=2-1]
    	\arrow[from=1-3, to=2-3]
    	\arrow["{Cl_{\infty}^{\mathtt{Id},1,\Sigma,\Pi}}"', from=2-1, to=2-3]
    \end{tikzcd}\]
    from the introduction commutes, where the left vertical functor forgets the levels and the universes.
\end{corollary}

\begin{proof}
    The first claim is Theorem \ref{thm: gamma shriek is the localisation} (3). The base functors of the units $\tau^*\cM \to \gamma^*\gamma_!\tau^*\cM$ form a natural transformation from the functor $\cM \mapsto \cM(\star)$ to the functor $\cM \mapsto (\gamma_!\tau^*\cM)(\star)$, and by Theorem \ref{thm: gamma shriek is the localisation} (3) each of its components exhibits its target as the localisation of $\cM(\star)$ at the homotopy equivalences. By Proposition \ref{prop: models of IU are tribes} (3), the assignment $\cM \mapsto \cM(\star)$ is a functor to categories with weak equivalences, and by the universal property of the localisation the natural transformation induces a natural equivalence between $\cM \mapsto \cM(\star)_{\infty}$ and $\cM \mapsto (\gamma_!\tau^*\cM)(\star)$.
\end{proof}

\subsection{Cofibrations and Trivial Fibrations}
\label{sect: cofibrations and trivial fibrations}

To show that $\Cl$ induces an equivalence after localisation we will use Cisinski's criterion \cite[Prop. 7.6.15]{cisinski_higher_2019} in the form of \cite[Prop. 6.6]{Nguyen_uemura_2025}, which we recall in Section \ref{sect: the internal language theorem}. For this we need classes of cofibrations and trivial fibrations in the categories of theories, generalising those of \cite[§3.3]{kapulkin_homotopy_2018}.

Let $\T$ be one of the type theories $\IU$, $\IUi$, and $\EU$. For a finite word $w = (w_1,\dots,w_k)$ of natural numbers we write
$$P_w := P_{\partial_{w_1}} \circ \dots \circ P_{\partial_{w_k}} \colon \T \to \T$$
for the composite of the polynomial functors, with $P_w$ the identity for the empty word. Recall that $y \colon \T^{op} \to \Th(\T)$ denotes the Yoneda embedding.

\begin{definition}[Cf.~{\cite[Def.~6.7, 6.10]{Nguyen_uemura_2025}}]
\label{def: generating cofibrations}
    The \textit{generating cofibrations} in $\Th(\T)$ are the morphisms
    $$y(P_w(1)) \to y(P_w(U_n)) \qquad \text{and} \qquad y(P_w(U_n)) \to y(P_w(E_n))$$
    induced by $U_n \to 1$ and $\partial_n \colon E_n \to U_n$, for all finite words $w$ and all $n \in \N$. A morphism $i \colon A \to B$ in $\Th(\T)$ has the \textit{left lifting property} with respect to a morphism $f \colon K \to L$, and $f$ has the \textit{right lifting property} with respect to $i$, if the map
    $$\Map(B,K) \to \Map(A,K) \times_{\Map(A,L)} \Map(B,L)$$
    is surjective on path components. A morphism of $\Th(\T)$ is a \textit{trivial fibration} if it has the right lifting property with respect to all generating cofibrations, and a \textit{cofibration} if it has the left lifting property with respect to all trivial fibrations. An object $K$ is \textit{cofibrant} if the morphism from the initial object to $K$ is a cofibration. A \textit{relative cell complex} is a morphism which is a transfinite composite of pushouts of coproducts of generating cofibrations, and a \textit{cell complex} is an object $K$ such that the morphism from the initial object to $K$ is a relative cell complex.
\end{definition}

For $\T = \IU$, where $\Th(\T)$ is an ordinary category, these are the usual lifting properties. In general, the class of cofibrations contains the generating cofibrations and is closed under composition, pushouts along arbitrary morphisms, transfinite composition, and retracts, by the usual arguments. In particular, relative cell complexes are cofibrations. Since $\tau$ and $\gamma$ commute with the polynomial functors $P_w$, the functors $\tau_!$ and $\gamma_!$ send generating cofibrations to generating cofibrations. By adjunction we conclude the following.

\begin{lemma}
\label{lemma: adjunctions and trivial fibrations}
    A morphism $f$ in $\Th(\IU)$ is a trivial fibration if and only if $\tau^*f$ is a trivial fibration in $\Th(\IUi)$, and a morphism $f$ in $\Th(\EU)$ is a trivial fibration if and only if $\gamma^*f$ is a trivial fibration in $\Th(\IUi)$. The functors $\tau_!$ and $\gamma_!$ preserve cofibrations, cofibrant objects, and relative cell complexes. \qed
\end{lemma}

\begin{lemma}[Small object argument]
\label{lemma: small object argument}
    Every morphism $f \colon K \to L$ in $\Th(\T)$ factors as a relative cell complex $j \colon K \to K'$ followed by a trivial fibration $p \colon K' \to L$. In particular, every cofibrant object is a retract of a cell complex.
\end{lemma}

\begin{proof}
    This is the usual small object argument, which we spell out since $\Th(\T)$ is an $\infty$-category in general. We define a sequence $K = K_0 \to K_1 \to K_2 \to \dots$ of objects over $L$. Given $f_m \colon K_m \to L$, choose a set of representatives $(i_s \colon A_s \to B_s, u_s, v_s)_{s \in S_m}$ for the path components of the spaces $\Map(A,K_m) \times_{\Map(A,L)} \Map(B,L)$ of lifting problems, where $i \colon A \to B$ ranges over the generating cofibrations. Let $K_{m+1}$ be the pushout of the coproduct of the $i_s$ along the morphism $\coprod_s A_s \to K_m$ given by the $u_s$, and let $f_{m+1} \colon K_{m+1} \to L$ be induced by $f_m$ and the $v_s$. Let $K'$ be the colimit of the sequence, $j \colon K \to K'$ the canonical morphism, and $p \colon K' \to L$ the induced one. Then $j$ is a relative cell complex. Let $i \colon A \to B$ be a generating cofibration. Since $A$ and $B$ are compact objects of $\Th(\T)$ and filtered colimits of spaces commute with pullbacks, the space of lifting problems of $i$ against $p$ is the colimit of the spaces of lifting problems of $i$ against the $f_m$. Thus every lifting problem of $i$ against $p$ is homotopic to the image of a lifting problem against some $f_m$, which by construction has a solution after composing with $K_m \to K_{m+1}$. Hence $p$ is a trivial fibration. For the last claim, apply the factorisation to the morphism from the initial object to a cofibrant object $K$ and lift the identity of $K$ along the resulting trivial fibration $K' \to K$.
\end{proof}

Next, we describe trivial fibrations in terms of democratic models as in \cite[Prop. 3.14]{kapulkin_homotopy_2018} and \cite[Lem. 6.18]{Nguyen_uemura_2025}.

\begin{remark}
\label{remark: generating cofibrations}
    Let $K \in \Th(\T)$ and let $\cM$ be the corresponding democratic model of $\T$, so that $K(x)$ is the fiber of $\cM(x)$ over the terminal object of $\cM(\star)$. Since $\cM$ commutes with the polynomial functors, \eqref{eq: universal property of polynomial functor} shows that a point of $K(P_{\partial_n}(x))$ is a pair of a closed type $A$ of level $n$ and a point of $\cM(x)$ over $1.A$. Inductively, for a word $w = (w_1,\dots,w_k)$, a point of $K(P_w(1))$ is a \textit{context of shape $w$}, that is, a sequence $(A_1,\dots,A_k)$ in which $A_i$ is a type of level $w_i$ over $1.A_1.\cdots.A_{i-1}$, and the fiber of the map $K(P_w(x)) \to K(P_w(1))$ over such a context is $\cM(x)_{1.A_1.\cdots.A_k}$. Thus, a morphism $y(P_w(U_n)) \to K$ is a context of shape $w$ together with a type of level $n$ over it, and a morphism $y(P_w(E_n)) \to K$ is such a context together with a type of level $n$ and a term of it. Since $\cM$ is democratic and all representable arrows of $\T$ are pullbacks of the $\partial_n$ (Lemma \ref{lemma: representable arrows are pullbacks of generators}), every object of $\cM(\star)$ is equivalent to $1.A_1.\cdots.A_k$ for a context of some shape. In this sense, the cell complexes are the theories which are freely generated by types and terms.
\end{remark}

\begin{lemma}[Cf.~{\cite[Lem.~6.18]{Nguyen_uemura_2025}}]
\label{lemma: characterisation of trivial fibrations}
    Let $F \colon \cM \to \cN$ be a morphism in $\Moddem(\T)$. The corresponding morphism in $\Th(\T)$ is a trivial fibration if and only if for every $n \in \N$ the following two conditions hold.
    \begin{enumerate}
        \item[] \textit{Type lifting:} for every $\Gamma \in \cM(\star)$ and every type $A$ of level $n$ over $F(\Gamma)$ in $\cN$ there is a type $A'$ of level $n$ over $\Gamma$ in $\cM$ such that $F(A') \simeq A$ in $\cN(U_n)_{F(\Gamma)}$.
        \item[] \textit{Term lifting:} for every $\Gamma \in \cM(\star)$, every type $A'$ of level $n$ over $\Gamma$ in $\cM$, and every term $a$ of $F(A')$ over $F(\Gamma)$ there is a term $a'$ of $A'$ over $\Gamma$ such that $F(a') \simeq a$ in the space of terms of $F(A')$.
    \end{enumerate}
\end{lemma}

\begin{proof}
    Let $K$ and $L$ be the theories corresponding to $\cM$ and $\cN$. The right lifting property with respect to $y(P_w(1)) \to y(P_w(U_n))$ says that the map from $K(P_w(U_n))$ to $K(P_w(1)) \times_{L(P_w(1))} L(P_w(U_n))$ is surjective on path components. By Remark \ref{remark: generating cofibrations}, this means that for every context $(A_1,\dots,A_k)$ of shape $w$ in $\cM$ with $\Gamma = 1.A_1.\cdots.A_k$, every type of level $n$ over $F(\Gamma)$ is equivalent to the image of a type of level $n$ over $\Gamma$. Since every object of $\cM(\star)$ is equivalent to one of this form, the right lifting property with respect to these generating cofibrations for all words $w$ is equivalent to type lifting. In the same way, the right lifting property with respect to the morphisms $y(P_w(U_n)) \to y(P_w(E_n))$ is equivalent to term lifting.
\end{proof}

\begin{proposition}
\label{prop: trivial fibrations over EU}
    In $\Th(\EU)$, the trivial fibrations are precisely the equivalences. Consequently, every morphism of $\Th(\EU)$ is equivalent to a relative cell complex.
\end{proposition}

\begin{proof}
    Equivalences are trivial fibrations. Conversely, let $F \colon \cN' \to \cN$ be a morphism of democratic models of $\EU$ satisfying type lifting and term lifting, and let $G := F(\star) \colon \cCi' \to \cCi$ be its base functor. By Theorem \ref{thm: theories over EU are elementary infinity toposes} and Proposition \ref{prop: mapping spaces of ElTop}, $G$ is a logical functor between elementary $\infty$-toposes with universe hierarchies, and it suffices to show that $G$ is an equivalence of $\infty$-categories. Recall from Lemma \ref{lemma: democratic models of EU} that every morphism of $\cCi'$ and of $\cCi$ is a display map.

    $G$ is essentially surjective. For $x \in \cCi$, the morphism $x \to 1$ is equivalent to $p_A$ for a closed type $A$ of some level $n$ in $\cN$. By type lifting there is a closed type $A'$ in $\cN'$ with $F(A') \simeq A$, and then $G(1.A') \simeq 1.A \simeq x$.

    For a morphism $e \colon a \to c$ of $\cCi'$, let $\mathpzc{Sect}(e)$ be the space of sections of $e$. We claim that the map
    \begin{equation}
    \label{eq: map on sections}
        \mathpzc{Sect}(e) \to \mathpzc{Sect}(G(e))
    \end{equation}
    induced by $G$ is an equivalence for every morphism $e$ of $\cCi'$. Since $e$ is equivalent to $p_{A'}$ for a type $A'$ of some level over $c$, and sections of $p_{A'}$ are terms of $A'$, the map \eqref{eq: map on sections} is surjective on path components by term lifting. Now let $s_1,s_2$ be sections of $e$ and let $e' \colon a' \to c$ be their equalizer in $\cCi'/c$. The space of paths from $s_1$ to $s_2$ in $\mathpzc{Sect}(e)$ is $\mathpzc{Sect}(e')$, and since $G$ preserves finite limits, the map induced by \eqref{eq: map on sections} on these path spaces is the map \eqref{eq: map on sections} for $e'$. Hence, the class of maps of the form \eqref{eq: map on sections} consists of maps which are surjective on path components and is closed under passing to the induced maps on path spaces. Any map $\varphi \colon X \to Y$ in such a class is an equivalence. It is injective on path components, because the induced maps on path spaces are surjective on path components, and by induction on $k$ it induces isomorphisms on all homotopy groups $\pi_k$ at all base points, since $\pi_k(X,x)$ is $\pi_{k-1}$ of the space of paths from $x$ to $x$. This proves the claim. Applying it to the projections $x \times y \to x$, whose sections are the morphisms $x \to y$, and using that $G$ preserves products, we see that $G$ is fully faithful.

    The last statement follows from Lemma \ref{lemma: small object argument}, since a morphism $f$ factors as a relative cell complex followed by a trivial fibration, and the latter is an equivalence.
\end{proof}

\begin{proposition}[Cf.~{\cite[Lem.~6.14]{Nguyen_uemura_2025}}]
\label{prop: unit is trivial fibration}
    For every $K \in \Th(\IU)$, the unit $\tau^*K \to \gamma^*\gamma_!\tau^*K$ is a trivial fibration in $\Th(\IUi)$.
\end{proposition}

\begin{proof}
    Let $\cM \in \CxlHoTT$ be the model corresponding to $K$ and write $\cCi := \cM(\star)_{\infty}$ and $\gamma := \gamma_{\cM}$. By Theorem \ref{thm: gamma shriek is the localisation}, the unit is a morphism of models $\eta \colon \tau^*\cM \to \gamma^*\cN$ with base functor $\gamma$, where $\cN$ is a democratic model of $\EU$ with $\Psi(\cN) \simeq (\cCi,\gamma(\mathfrak{p}^{\cM}))$. We verify the conditions of Lemma \ref{lemma: characterisation of trivial fibrations}.

    \textit{Type lifting.} Let $\Gamma \in \cM(\star)$. By Remark \ref{remark: universe objects in models}, the types of level $n$ over $\Gamma$ in $\cM$ are the morphisms $\Gamma \to \cU_n^{\cM}$ of $\cM(\star)$, the types of level $n$ over $\gamma(\Gamma)$ in $\cN$ are the points of $\Map_{\cCi}(\gamma(\Gamma),\cU_n^{\cM})$, and since $\eta$ commutes with the universe structures, the map $\eta(U_n)$ is given by $\gamma$ on these morphisms. By Lemma \ref{lemma: morphisms in localisation of tribe are represented} (1), every morphism $\gamma(\Gamma) \to \cU_n^{\cM}$ in $\cCi$ is homotopic to the image of a morphism of $\cM(\star)$. Note that this uses the univalent universes in an essential way, since we need to lift a type of a prescribed level $n$ and not merely an object over $\gamma(\Gamma)$.

    \textit{Term lifting.} Let $A'$ be a type of level $n$ over $\Gamma$ in $\cM$. Since $\eta$ preserves context comprehension, the terms of $\eta(A')$ are the sections of $\gamma(p_{A'})$ in $\cCi$, and $\eta$ sends a section $s$ of $p_{A'}$ to $\gamma(s)$. The fibrant slice $\cM(\star)/\!\!/\Gamma$ is a tribe whose terminal object is the identity of $\Gamma$, and its localisation is equivalent to $\cCi/\gamma(\Gamma)$ compatibly with the localisation functors by \cite[Cor. 7.6.13]{cisinski_higher_2019}. Under this equivalence, a section of $\gamma(p_{A'})$ is a morphism from the terminal object to $p_{A'}$ in the localisation of $\cM(\star)/\!\!/\Gamma$. By Lemma \ref{lemma: morphisms in localisation of tribe are represented} (1) applied to the tribe $\cM(\star)/\!\!/\Gamma$, it is homotopic to the image of a morphism from the identity of $\Gamma$ to $p_{A'}$ in $\cM(\star)/\!\!/\Gamma$, that is, of a section of $p_{A'}$.
\end{proof}

\begin{lemma}
\label{lemma: cancellation for trivial fibrations}
    The domains and codomains of the generating cofibrations of $\Th(\T)$ are cell complexes. Consequently, if $p \colon K \to K'$ and $q \colon K' \to K''$ are morphisms of $\Th(\T)$ such that $p$ and $qp$ are trivial fibrations, then $q$ is a trivial fibration.
\end{lemma}

\begin{proof}
    Since $P_{\partial_n}(1) \simeq U_n$, we have $P_{(w',n)}(1) \simeq P_{w'}(U_n)$ for every word $w'$ and every $n$, so that $y(P_{(w',n)}(1))$ is the codomain of the generating cofibration $y(P_{w'}(1)) \to y(P_{w'}(U_n))$. By induction on the length of $w$, the object $y(P_w(1))$ is obtained from the initial object $y(1)$ by attaching finitely many cells, and $y(P_w(U_n))$ and $y(P_w(E_n))$ are obtained from it by attaching one, respectively two, further cells.

    Now let $i \colon A \to B$ be a generating cofibration and consider a lifting problem for $i$ against $q$ given by $u \colon A \to K'$ and $v \colon B \to K''$. Since $A$ is cofibrant, $u$ lifts along the trivial fibration $p$ to a morphism $u' \colon A \to K$. The lifting problem for $i$ against $qp$ given by $u'$ and $v$ has a solution $B \to K$, and its composite with $p$ is a solution of the original lifting problem.
\end{proof}

\begin{proposition}[Cf.~{\cite[Prop.~6.12]{Nguyen_uemura_2025}}]
\label{prop: trivial fibrations are weak equivalences}
    Let $f$ be a trivial fibration in $\Th(\IU)$. Then $\gamma_!\tau^*f$ is an equivalence. That is, trivial fibrations in $\CxlHoTT$ are weak equivalences.
\end{proposition}

\begin{proof}
    Let $f \colon K \to L$ be a trivial fibration in $\Th(\IU)$ and consider the naturality square
    \[\begin{tikzcd}
    	{\tau^*K} & {\gamma^*\gamma_!\tau^*K} \\
    	{\tau^*L} & {\gamma^*\gamma_!\tau^*L}
    	\arrow["{\eta_K}", from=1-1, to=1-2]
    	\arrow["{\tau^*f}"', from=1-1, to=2-1]
    	\arrow["{\gamma^*\gamma_!\tau^*f}", from=1-2, to=2-2]
    	\arrow["{\eta_L}"', from=2-1, to=2-2]
    \end{tikzcd}\]
    of the unit. By Lemma \ref{lemma: adjunctions and trivial fibrations} and Proposition \ref{prop: unit is trivial fibration}, the morphisms $\tau^*f$, $\eta_K$, and $\eta_L$ are trivial fibrations, and trivial fibrations are closed under composition. By Lemma \ref{lemma: cancellation for trivial fibrations}, applied to $p = \eta_K$ and $q = \gamma^*\gamma_!\tau^*f$, the morphism $\gamma^*\gamma_!\tau^*f$ is a trivial fibration. By Lemma \ref{lemma: adjunctions and trivial fibrations}, $\gamma_!\tau^*f$ is a trivial fibration in $\Th(\EU)$, and thus an equivalence by Proposition \ref{prop: trivial fibrations over EU}.
\end{proof}

\subsection{Coherence}
\label{sect: coherence}

The hardest step is the following coherence theorem, which is the analogue of \cite[Thm. 6.19]{Nguyen_uemura_2025}. A general democratic model of $\IUi$ may contain many non-trivial homotopies, for instance between two types in the same context. The theorem says that this does not happen in models that are freely generated by types and terms.

\begin{theorem}[Cf.~{\cite[Thm.~6.19]{Nguyen_uemura_2025}}]
\label{thm: coherence}
    Suppose that Assumption \ref{assumption: universes} below holds. Then every cofibrant object of $\Th(\IUi)$ lies in the essential image of $\tau^* \colon \Th(\IU) \to \Th(\IUi)$.
\end{theorem}

Following \cite[§6.1]{Nguyen_uemura_2025}, we prove this by constructing for every democratic model $\cM$ of $\IUi$ a democratic model $\Sp\cM$ of $\IU$ together with a trivial fibration $\varepsilon \colon \tau^*\Sp\cM \to \cM$. The construction uses Shulman's theorem \cite{shulman_all_2019} that every Grothendieck $\infty$-topos, in particular $\RFib_{\cM(\star)}$, can be presented by a model category with strict univalent universes. In contrast to the case of \cite[Thm. 6.19]{Nguyen_uemura_2025}, where a single universe suffices and no closure properties beyond $\Sigma$-types are needed, we need an increasing sequence of universes, each of which is closed under $\Pi$-types and contains the previous one. This requires inaccessible cardinals.

The proof is organised as follows. In Section \ref{sect: type-theoretic model toposes} we recall the properties of Shulman's model categories that we use (Proposition \ref{prop: Shulman}) and prove the key technical lemma, Lemma \ref{lemma: strict pullbacks}, which allows us to replace pullback squares in the $\infty$-category $L(\cX)$ by strict pullback squares in $\cX$ without leaving a given path component. In Section \ref{sect: strictification} we use it to realise the $\mathsf{HoTT}$-structure of $\cM$, which is only given up to coherent homotopy, by a strict $\mathsf{HoTT}$-structure in $\cX$ (Proposition \ref{prop: strictification}). Restricting the Yoneda embedding of $\cX$ to the contexts of this strict structure gives the model $\Sp\cM$ of $\IU$ (Construction \ref{constr: SpM}), and the localisation functor $\gamma_{\cX}$ gives the comparison morphism $\varepsilon$, which is a trivial fibration because every morphism in $L(\cX)$ from a context to a fibrant object is represented by a strict morphism (Lemma \ref{lemma: epsilon is trivial fibration}).

\begin{assumption}
\label{assumption: universes}
    The ambient Grothendieck universe $\fU$, with respect to which smallness is understood, is contained in a Grothendieck universe $\fV$ in which the inaccessible cardinals are unbounded, that is, for every cardinal $\mu \in \fV$ there is an inaccessible cardinal $\kappa \in \fV$ with $\mu < \kappa$. We allow $\fV = \fU$.
\end{assumption}

The assumption holds with $\fV = \fU$ if $\fU$ is $1$-accessible in the terminology of \cite[§6.2]{Nguyen_uemura_2025}, and it holds for every $\fU$ if there is a $1$-inaccessible cardinal above the cardinality of $\fU$. We refer to Remark \ref{remark: the assumption} for a discussion. In this section, we call sets, categories, and models \textit{$\fV$-small} if they belong to $\fV$, and we write $\RFib^{\fV}_{\cCi}$ for the $\infty$-category of $\fV$-small right fibrations over a $\fV$-small $\infty$-category $\cCi$, and similarly $\Th^{\fV}(\T)$ and $\Mod^{\fV}(\T)$. All results of the previous sections apply to $\fV$ in place of $\fU$.

\subsubsection{Type-theoretic model toposes}
\label{sect: type-theoretic model toposes}

We collect the results from \cite{shulman_all_2019} that we need. For a model category $\cX$, we write $\gamma_{\cX} \colon \cX \to L(\cX)$ for its $\infty$-localisation at the weak equivalences and $\cX_f$ for the full subcategory of fibrant objects.

\begin{proposition}[Cf.~{\cite[Def.~6.1, Thm.~5.22, Cor.~8.29]{shulman_all_2019}}]
\label{prop: Shulman}
    Let $\cCi$ be a $\fV$-small $\infty$-category. There is a model category $\cX$ together with an equivalence $L(\cX) \simeq \RFib^{\fV}_{\cCi}$ with the following properties.
    \begin{enumerate}
        \item[(S1)] The underlying category of $\cX$ is a Grothendieck topos (in $\fV$), the cofibrations are the monomorphisms, and the model structure is simplicial and right proper. In particular, every object is cofibrant, every morphism of $\cX$ is exponentiable, and for a cofibrant object $Z$ and a fibration $\varpi \colon Y \to Y'$ between fibrant objects, the map of simplicial mapping spaces $\cX(Z,Y) \to \cX(Z,Y')$ is a Kan fibration which presents the map $\Map(\gamma_{\cX}Z,\gamma_{\cX}Y) \to \Map(\gamma_{\cX}Z,\gamma_{\cX}Y')$.
        \item[(S2)] For every fibrant object $A$, the functor $\gamma_{\cX}$ induces an equivalence between the localisation of the slice model category $\cX/A$ and $L(\cX)/\gamma_{\cX}(A)$. In particular, for every object $Z \to A$ of $\cX/A$ and every fibration $Y \to A$, every morphism from $\gamma_{\cX}(Z)$ to $\gamma_{\cX}(Y)$ over $\gamma_{\cX}(A)$ is homotopic over $\gamma_{\cX}(A)$ to the image of a morphism $Z \to Y$ over $A$.
        \item[(S3)] The functor $\gamma_{\cX}$ preserves the terminal object and pullbacks along fibrations between fibrant objects. For a fibration $u \colon A \to B$ between fibrant objects, the pushforward $u_*$ preserves fibrations and trivial fibrations, and for a fibration $g \colon Y \to A$ the canonical morphism $\gamma_{\cX}(u_*g) \to \gamma_{\cX}(u)_*\gamma_{\cX}(g)$ is an equivalence.
        \item[(S4)] There is a regular cardinal $\lambda_{\cX} \in \fV$ such that for every inaccessible cardinal $\kappa \in \fV$ with $\kappa > \lambda_{\cX}$ the $\kappa$-presentable objects of $\cX$ are closed under finite limits and there is a fibration $\pi^{\kappa} \colon \tilde{U}^{\kappa} \to U^{\kappa}$ with fibrant codomain such that $\pi^{\kappa}$ is \textit{$\kappa$-small}, i.e. relatively $\kappa$-presentable, every $\kappa$-small fibration is a pullback of $\pi^{\kappa}$ in $\cX$, and $\gamma_{\cX}(\pi^{\kappa})$ is a univalent morphism of $L(\cX)$.
        \item[(S5)] For $\kappa$ as in (S4), the $\kappa$-small fibrations are stable under pullback and closed under composition, and for $\kappa$-small fibrations $u \colon A \to B$ and $g \colon Y \to A$ the fibration $u_*g$ is $\kappa$-small. A fibrant object $A$ is $\kappa$-presentable if and only if $A \to 1$ is a $\kappa$-small fibration. Every morphism of $\cX$ is relatively $\mu$-presentable for some regular cardinal $\mu \in \fV$, and then it is relatively $\kappa$-presentable for every inaccessible $\kappa > \mu$.
    \end{enumerate}
\end{proposition}

\begin{proof}
    Choose a $\fV$-small simplicially enriched category presenting $\cCi$ and let $\cX$ be the category of simplicial presheaves on it with the injective model structure, which presents $\RFib^{\fV}_{\cCi} \simeq \Fun(\cCi^{op},\Spc)$ by \cite[Prop. 4.2.4.4]{lurie_higher_2009}. By \cite[Cor. 8.29]{shulman_all_2019}, applied to the type-theoretic model topos $\sSet$, it is a type-theoretic model topos in the sense of \cite[Def. 6.1]{shulman_all_2019}, see also \cite[Thm. 11.1]{shulman_all_2019}. (S1) is part of this definition together with the axioms of a simplicial model category. (S2) is the standard fact that slices of a model category over fibrant objects present the slices of the localisation, together with the fact that in $\cX/A$ every object is cofibrant and the fibrations $Y \to A$ are the fibrant objects. For (S3), the first statement holds since pullbacks along fibrations between fibrant objects are homotopy pullbacks. For a fibration $u$, the pullback functor $u^* \colon \cX/B \to \cX/A$ preserves monomorphisms and, by right properness, weak equivalences. Thus $u^* \dashv u_*$ is a Quillen adjunction. In particular, $u_*$ preserves fibrations and trivial fibrations, and the derived adjunction is, by (S2), the adjunction between pullback and pushforward along $\gamma_{\cX}(u)$, compare \cite[§6.1]{Nguyen_uemura_2025}. (S4) is \cite[Thm. 5.22]{shulman_all_2019} applied to the notion of fibred structure of \cite[Def. 6.1]{shulman_all_2019}, noting that an inaccessible cardinal is sharply larger than every smaller regular cardinal \cite[§4]{shulman_all_2019}. Here we choose $\lambda_{\cX}$ at least as large as the regular cardinals $\lambda$ of \cite[Thm. 5.22]{shulman_all_2019} and of \cite[Lem. 4.15]{shulman_all_2019}. The univalence axiom for $\pi^{\kappa}$ in the sense of loc. cit. says that the canonical morphism from $U^{\kappa}$ to the fibration of equivalences of $\pi^{\kappa}$ is a weak equivalence, and since $\gamma_{\cX}$ preserves the constructions involved by (S3), this implies that $\gamma_{\cX}(\pi^{\kappa})$ is univalent, cf. \cite[Rmk. 6.7]{shulman_all_2019}, and see also \cite[Cor.~4.1]{stenzel_notions_2023} for the relation between such universes and object classifiers. (S5) is \cite[§4]{shulman_all_2019}, in particular Lemma 4.11 and Lemma 4.15 of loc. cit. for composition and pushforward, together with the closure of $\kappa$-presentable objects under finite limits from (S4).
\end{proof}

The next lemma is the key to turning homotopy pullbacks into strict pullbacks. It replaces the construction of a generic homotopy pullback in the proof of \cite[Lem. 6.22]{Nguyen_uemura_2025} by an argument that only uses the homotopy lifting property.

\begin{lemma}
\label{lemma: strict pullbacks}
    Let $\cX$ and $\kappa$ be as in Proposition \ref{prop: Shulman} (S4). Let $\varpi \colon U' \to U^{\kappa}$ be a fibration and let $\partial' \colon E' \to U'$ be the pullback of $\pi^{\kappa}$ along $\varpi$. Let $f \colon Y \to A$ be a $\kappa$-small fibration between fibrant objects. Then every path component of the space $\Pb(\gamma_{\cX}(f),\gamma_{\cX}(\partial'))$ of pullback squares in $L(\cX)$ contains the image under $\gamma_{\cX}$ of a pullback square from $f$ to $\partial'$ in $\cX$.
\end{lemma}

\begin{proof}
    Write $\gamma := \gamma_{\cX}$. Since $f$ is $\kappa$-small, there is a morphism $c \colon A \to U^{\kappa}$ and a pullback square $\sigma$ from $f$ to $\pi^{\kappa}$ in $\cX$ with bottom morphism $c$. Since $\gamma(\pi^{\kappa})$ is univalent, the pullback map $\Map(\gamma A,\gamma U^{\kappa}) \to (L(\cX)/\gamma A)^{\gpd}$ is $(-1)$-truncated, and $\gamma(c)$ is a point of its fiber over $\gamma(f)$. Since $\gamma(\partial')$ is the pullback of $\gamma(\pi^{\kappa})$ along $\gamma(\varpi)$ by (S3), a pullback square from $\gamma(f)$ to $\gamma(\partial')$ is a morphism $g \colon \gamma A \to \gamma U'$ together with an equivalence between $\gamma(f)$ and the pullback of $\gamma(\pi^{\kappa})$ along $\gamma(\varpi)g$. Thus, $\Pb(\gamma(f),\gamma(\partial'))$ is equivalent to the homotopy fiber over $\gamma(c)$ of the map
    $$\gamma(\varpi)_* \colon \Map(\gamma A,\gamma U') \to \Map(\gamma A,\gamma U^{\kappa}).$$
    By (S1), this map is presented by the Kan fibration $\cX(A,U') \to \cX(A,U^{\kappa})$, so its homotopy fiber over $\gamma(c)$ is equivalent to the fiber of this Kan fibration over the vertex $c$. Every path component of this fiber contains a vertex, that is, a morphism $g' \colon A \to U'$ of $\cX$ with $\varpi g' = c$. For such a morphism, the pullback of $\partial'$ along $g'$ is the pullback of $\pi^{\kappa}$ along $c$, and thus $\sigma$ factors through a pullback square $\sigma_{g'}$ from $f$ to $\partial'$ in $\cX$ with bottom morphism $g'$.

    It remains to see that $\gamma(\sigma_{g'})$ lies in the path component corresponding to $g'$. Unwinding the equivalence above, a pullback square from $\gamma(f)$ to $\gamma(\partial')$ with bottom morphism $g$ is sent to the pair consisting of $g$ and the path from $\gamma(\varpi)g$ to $\gamma(c)$ in $\Map(\gamma A,\gamma U^{\kappa})$ which corresponds, under the $(-1)$-truncated map above, to the composite pullback square from $\gamma(f)$ to $\gamma(\pi^{\kappa})$. For the square $\gamma(\sigma_{g'})$, this composite is $\gamma(\sigma)$, since $\sigma_{g'}$ followed by the pullback square from $\partial'$ to $\pi^{\kappa}$ over $\varpi$ is $\sigma$, and thus the path is constant. Thus $\gamma(\sigma_{g'})$ corresponds to the vertex $g'$ of the fiber, which proves the claim.
\end{proof}

\subsubsection{Strictification}
\label{sect: strictification}

Let $\cM$ be a $\fV$-small democratic model of $\IUi$ and let $\cX$ be a model category as in Proposition \ref{prop: Shulman} for $\cCi = \cM(\star)$. We identify $L(\cX)$ with $\RFib^{\fV}_{\cM(\star)}$ and write $\gamma := \gamma_{\cX}$. We regard $\cX$ as a $1$-category with representable maps in which all morphisms are representable arrows. A \textit{strict $\mathsf{HoTT}$-structure} in $\cX$ is a $\mathsf{HoTT}$-structure in this $1$-category with representable maps, that is, a morphism $S \colon \IU \to \cX$ of $1$-categories with representable maps. We call it \textit{fibrant} if $S(\partial_n)$ is a fibration between fibrant objects for every $n \in \N$. A \textit{display map} of $S$ is a morphism of $\cX$ which is a composite of pullbacks of the morphisms $S(\partial_n)$ along morphisms between fibrant objects. Display maps of a fibrant strict $\mathsf{HoTT}$-structure are fibrations between fibrant objects.

\begin{lemma}
\label{lemma: fibrant structures}
    Let $S$ be a fibrant strict $\mathsf{HoTT}$-structure in $\cX$, or a part of such a structure up to some stage. Then all objects appearing in the definition of the $\mathsf{HoTT}$-structure are fibrant. More precisely, for all $n$ the objects obtained from the $S(U_n)$ and $S(E_n)$ by polynomial functors $P_{S(\partial_m)}$ and by pullbacks along display maps are fibrant, the morphism $S(r_n) \colon S(E_n) \to S(I_n)$ is a cofibration, and the morphism \eqref{eq: lifting map for identity types} for $S(\partial_n)$ as well as the morphisms $S(\Fext_n) \to S(\FG_n)$ and $S(\Uvt_n) \to S(U_n \times U_n)$ are fibrations between fibrant objects.
\end{lemma}

\begin{proof}
    Pullbacks of fibrations are fibrations, and pushforwards along fibrations between fibrant objects preserve fibrations by (S3). Since $P_u(Z)$ is the domain of the pushforward along $u$ of the projection $\mathrm{dom}(u) \times Z \to \mathrm{dom}(u)$, the first claim follows. The morphism $S(r_n)$ is a monomorphism, since its composite with $S(q_n)$ is a diagonal, and hence a cofibration. That the morphism \eqref{eq: lifting map for identity types} is a fibration with fibrant codomain is \cite[Lem. 6.20, 6.21]{Nguyen_uemura_2025}, applied in the slice model category $\cX/S(U_n)$ to the cofibration $S(r_n)$ between the fibrant objects $S(E_n)$ and $S(I_n)$ of $\cX/S(U_n)$ and to the fibration $S(U_n) \times S(E_n) \to S(U_n) \times S(U_n)$. The proof of \cite[Lem. 6.20]{Nguyen_uemura_2025} only uses that the underlying category is a Grothendieck topos whose cofibrations are the monomorphisms and that the model structure is right proper, and these properties pass from $\cX$ to $\cX/S(U_n)$. The remaining two morphisms are pullbacks of $S(\partial_n)$ and $S(\partial_{n+1})$ along morphisms from fibrant objects, since by Definition \ref{def: funext and univalence structure} they are context comprehensions of types of level $n$ and $n+1$ over $S(\FG_n)$ and $S(U_n \times U_n)$.
\end{proof}

As observed after Definition \ref{def: funext and univalence structure}, all objects and morphisms in the definition of a $\mathsf{HoTT}$-structure are built from the graded universe by forming the terminal object, pullbacks of display maps, and pushforwards along display maps, and by composition with the structure morphisms. Together with Lemma \ref{lemma: fibrant structures} this has the following consequence, which we will use for three different functors $\Theta$.

\begin{lemma}
\label{lemma: transport of structures}
    Let $S$ be a fibrant strict $\mathsf{HoTT}$-structure in $\cX$, let $\cDi$ be an $\infty$-category with representable maps, and let $\Theta \colon \cX_f \to \cDi$ be a functor such that
    \begin{enumerate}
        \item $\Theta$ preserves the terminal object and pullbacks along fibrations,
        \item $\Theta$ sends $S(\partial_n)$ to a representable arrow for every $n \in \N$, and
        \item for every display map $u \colon A \to B$ of $S$ and every fibration $g \colon Y \to A$, the canonical morphism $\Theta(u_*g) \to \Theta(u)_*\Theta(g)$ is an equivalence.
    \end{enumerate}
    Then applying $\Theta$ to the data of $S$ yields a $\mathsf{HoTT}$-structure $\Theta_*(S)$ in $\cDi$ with underlying graded universe $(\Theta S(\partial_n))_{n \in \N}$. If $\Lambda \colon \cDi \to \cDi'$ is a morphism of $\infty$-categories with representable maps, then $\Lambda\Theta$ satisfies (1)--(3) as well and $(\Lambda\Theta)_*(S)$ is the image of $\Theta_*(S)$ under $\Lambda$. The same holds for parts of a $\mathsf{HoTT}$-structure up to some stage.
\end{lemma}

\begin{proof}
    By (1)--(3), $\Theta$ sends display maps of $S$ to representable arrows and commutes with all the constructions used to define the objects and morphisms of a $\mathsf{HoTT}$-structure from the graded universe. Thus the images of the structure morphisms, pullback squares, and sections of $S$ are structure morphisms, pullback squares, and sections of the required kind for the graded universe $(\Theta S(\partial_n))_{n \in \N}$.
\end{proof}

By (S3), the functor $\gamma \colon \cX_f \to \RFib^{\fV}_{\cM(\star)}$ satisfies conditions (1) and (3) of Lemma \ref{lemma: transport of structures}.

\begin{proposition}
\label{prop: strictification}
    Suppose that Assumption \ref{assumption: universes} holds and let $\cM$ be a $\fU$-small democratic model of $\IUi$. Then there is a fibrant strict $\mathsf{HoTT}$-structure $S$ in $\cX$ such that $\gamma$ sends the morphisms $S(\partial_n)$ to representable maps and such that the $\mathsf{HoTT}$-structure $\gamma_*(S)$ in $\RFib^{\fV}_{\cM(\star)}$ lies in the same path component of the space $\REP(\IUi,\RFib^{\fV}_{\cM(\star)})$ as $\cM$.
\end{proposition}

\begin{proof}
    \textit{The graded universe.} For every $n \in \N$ choose a fibration $\partial_{n,\cX} \colon E_{n,\cX} \to U_{n,\cX}$ between fibrant objects of $\cX$ with $\gamma(\partial_{n,\cX}) \simeq \cM(\partial_n)$. By (S5), each $\partial_{n,\cX}$ is relatively $\mu_n$-presentable for some regular cardinal $\mu_n \in \fV$. We construct inductively inaccessible cardinals $\kappa_0 < \kappa_1 < \dots$ in $\fV$ and fibrations $\partial'_n \colon E'_n \to U'_n$ between fibrant objects as follows. Suppose that $\kappa_m$ and $\partial'_m$ have been constructed for $m < n$. Using Assumption \ref{assumption: universes}, choose an inaccessible cardinal $\kappa_n \in \fV$ which is larger than $\lambda_{\cX}$, $\mu_n$, and, if $n > 0$, larger than $\kappa_{n-1}$ and such that $U'_{n-1}$ is $\kappa_n$-presentable. Then $\partial_{n,\cX}$ is a $\kappa_n$-small fibration by (S5), so by (S4) there is a morphism $\iota_n \colon U_{n,\cX} \to U^{\kappa_n}$ such that $\partial_{n,\cX}$ is the pullback of $\pi^{\kappa_n}$ along $\iota_n$. Factor $\iota_n$ as a weak equivalence $j_n \colon U_{n,\cX} \to U'_n$ followed by a fibration $\varpi_n \colon U'_n \to U^{\kappa_n}$, and let $\partial'_n$ be the pullback of $\pi^{\kappa_n}$ along $\varpi_n$. Then $U'_n$ is fibrant, $\partial'_n$ is a $\kappa_n$-small fibration, and since $\partial_{n,\cX}$ is the pullback of $\partial'_n$ along the weak equivalence $j_n$ between fibrant objects, $\gamma(\partial'_n) \simeq \gamma(\partial_{n,\cX}) \simeq \cM(\partial_n)$ by (S3). Note that by construction, for every $m \leq n$, the fibration $\partial'_m$ is $\kappa_n$-small, and that $U'_m \to 1$ is a $\kappa_n$-small fibration for $m < n$ by (S5).

    We now transport the $\mathsf{HoTT}$-structure of $\cM$ along the equivalences $\gamma(\partial'_n) \simeq \cM(\partial_n)$ to a $\mathsf{HoTT}$-structure $\mathfrak{S}$ in $\RFib^{\fV}_{\cM(\star)}$ with underlying graded universe $(\gamma(\partial'_n))_{n \in \N}$, which lies in the path component of $\cM$. We will construct the strict $\mathsf{HoTT}$-structure $S$ on the graded universe $(\partial'_n)_{n \in \N}$ in stages, together with a compatible family of paths from the parts of $\gamma_*(S)$ to the corresponding parts of $\mathfrak{S}$. We first fix the order in which the data are constructed. A piece of data of a $\mathsf{HoTT}$-structure only depends on the graded universe and on finitely many other pieces. More precisely, the $1$-, $\Sigma$-, $\Pi$-, and $\Id^+$-type structures of level $n$ only depend on $\partial_n$. The cumulativity structure and the universe structure of level $n$ only depend on $\partial_n$ and $\partial_{n+1}$. The function extensionality structure of level $n$ depends on the type structures of level $n$, and the univalence structure of level $n$ depends on the type structures of level $n+1$, the cumulativity structure of level $n$, and the universe structure of level $n$, since the type $x \simeq y$ is formed at level $n$ and then lifted, and $\Id_{c_n}(x,y)$ is formed at level $n+1$. We therefore enumerate the pieces of data as follows: at stage $n \geq 0$ we add the $1$-, $\Sigma$-, $\Pi$-, and $\Id^+$-type structures of level $n$ (the latter consisting of the commutative square and the eliminator), then, if $n > 0$, the cumulativity structure and the universe structure of level $n-1$, then the function extensionality structure of level $n$ and, if $n > 0$, the univalence structure of level $n-1$. Each piece of data only depends on the graded universe and on pieces added earlier. 

    Let $\mathrm{HS}_k$ denote the space of partial $\mathsf{HoTT}$-structures in $\RFib^{\fV}_{\cM(\star)}$ on the fixed graded universe $(\gamma(\partial'_n))_{n \in \N}$ consisting of the first $k$ pieces of data. Each forgetful map $\mathrm{HS}_{k+1} \to \mathrm{HS}_k$ forgets one piece of data, and its fiber over a partial structure $P$ is the space of pieces of data of the respective kind for $P$, for instance the space of pullback squares from a certain morphism determined by $P$ to $\gamma(\partial'_m)$. The space of $\mathsf{HoTT}$-structures on $(\gamma(\partial'_n))_{n \in \N}$ is the limit of the tower $\cdots \to \mathrm{HS}_{k+1} \to \mathrm{HS}_k \to \cdots \to \mathrm{HS}_0 = \star$, and we may and do replace this tower by an equivalent tower of Kan complexes and Kan fibrations, so that the limit is a homotopy limit and fibers are homotopy fibers. A path in the limit is then the same as a family of paths $\omega_k$ in $\mathrm{HS}_k$ such that $\omega_{k+1}$ maps to $\omega_k$.

    We construct inductively strict partial structures $S_k$ in $\cX$, where $S_{k+1}$ extends $S_k$ by one piece of data, together with such paths $\omega_k$ from $\gamma_*(S_k)$ to the image $\mathfrak{S}_k$ of $\mathfrak{S}$ in $\mathrm{HS}_k$. Here, $\gamma_*(S_k)$ is defined by Lemma \ref{lemma: transport of structures} for partial structures, which applies since $S_k$ is fibrant by Lemma \ref{lemma: fibrant structures}. Suppose that $S_k$ and $\omega_k$ have been constructed. Since $\mathrm{HS}_{k+1} \to \mathrm{HS}_k$ is a Kan fibration, the path $\omega_k^{-1}$ from $\mathfrak{S}_k$ to $\gamma_*(S_k)$ lifts to a path $\tilde{\omega}$ in $\mathrm{HS}_{k+1}$ starting at $\mathfrak{S}_{k+1}$. Its endpoint is $\gamma_*(S_k)$ together with a piece of data $d$ in the fiber over $\gamma_*(S_k)$. This is the next piece of data of $\mathfrak{S}$ transported back along $\omega_k$. Suppose that we find a piece of data $d'$ of the respective kind for $S_k$ in $\cX$ such that $\gamma(d')$ lies in the same path component as $d$ in the fiber over $\gamma_*(S_k)$, and let $\eta$ be a path from $\gamma(d')$ to $d$ in this fiber. Let $S_{k+1}$ be $S_k$ extended by $d'$, so that $\gamma_*(S_{k+1})$ is $\gamma_*(S_k)$ extended by $\gamma(d')$. Then the concatenation $\omega_{k+1}$ of $\eta$ and $\tilde{\omega}^{-1}$ is a path from $\gamma_*(S_{k+1})$ to $\mathfrak{S}_{k+1}$, and it maps to $\omega_k$ in $\mathrm{HS}_k$ up to a homotopy relative to the endpoints. Since $\mathrm{HS}_{k+1} \to \mathrm{HS}_k$ is a Kan fibration, we may modify $\omega_{k+1}$ by a homotopy relative to the endpoints so that it maps to $\omega_k$ on the nose. The resulting family $(\omega_k)_k$ defines a path from $\gamma_*(S)$ to $\mathfrak{S}$, where $S$ is the union of the $S_k$, and $S$ is a fibrant strict $\mathsf{HoTT}$-structure since all its data have been constructed. 

    Thus it suffices to find, for each piece of data $d$ as above, a piece of data $d'$ for $S_k$ in $\cX$ such that $\gamma(d')$ and $d$ lie in the same path component of the fiber over $\gamma_*(S_k)$. We treat the different kinds of data separately.

    \textit{Pullback squares.} The $1$-, $\Sigma$-, and $\Pi$-type structures of level $n$, the cumulativity structure, and the universe structure are pullback squares from $f'$ to $\partial'_m$, where $(f',m)$ is one of
    $$(id_1,n), \quad (\partial'_n \otimes \partial'_n,n), \quad (P_{\partial'_n}(\partial'_n),n), \quad (\partial'_n,n+1), \quad (U'_n \to 1,n+1).$$
    In each case $f'$ is a fibration between fibrant objects by Lemma \ref{lemma: fibrant structures}, and $\gamma(f')$ is the corresponding morphism for $\gamma_*(S_k)$ by (S3). Moreover, $f'$ is $\kappa_m$-small. This is clear for the identity, it holds for $\partial'_n \otimes \partial'_n$ since this is a composite of two pullbacks of $\partial'_n$, and for $P_{\partial'_n}(\partial'_n)$ it holds by (S5) because $\kappa_n$ is inaccessible. Writing $(A,B)$ for the generic pair of types over $V := P_{\partial'_n}(U'_n)$, the morphism $P_{\partial'_n}(\partial'_n)$ is the pushforward of $p_B \colon V.A.B \to V.A$ along $p_A \colon V.A \to V$, and $p_A$ and $p_B$ are pullbacks of $\partial'_n$. For the last two cases it was noted above. Hence, Lemma \ref{lemma: strict pullbacks} applies to $f'$, $\varpi_m$, and $\partial'_m$ and provides a pullback square $d'$ from $f'$ to $\partial'_m$ in $\cX$ such that $\gamma(d')$ lies in the path component of $d \in \Pb(\gamma(f'),\gamma(\partial'_m))$.

    \textit{Identity types.} Write $X' := E'_n \times_{U'_n} E'_n$, which is fibrant. The piece of data $d$ consists of a morphism $\Id \colon \gamma(X') \to \gamma(U'_n)$ and a morphism $r$ from $\gamma(E'_n)$ to the pullback of $\gamma(\partial'_n)$ along $\Id$ over $\gamma(X')$. By (S2), applied to the terminal object, $\Id$ is homotopic to $\gamma(\Id')$ for a morphism $\Id' \colon X' \to U'_n$. Let $q' \colon I' \to X'$ be the pullback of $\partial'_n$ along $\Id'$, which is a fibration and is sent by $\gamma$ to the pullback of $\gamma(\partial'_n)$ along $\Id$. Transporting $r$ along the chosen homotopy from $\Id$ to $\gamma(\Id')$, we may regard it as a morphism from $\gamma(E'_n)$ to $\gamma(I')$ over $\gamma(X')$. By (S2), applied to the fibrant object $X'$, this morphism is homotopic over $\gamma(X')$ to the image of a morphism $r' \colon E'_n \to I'$ over $X'$. Then $\Id'$ and the composite of $r'$ with the projection $I' \to E'_n$ form a commutative square from the diagonal of $\partial'_n$ to $\partial'_n$ in $\cX$ whose image under $\gamma$ lies in the path component of the given one. Next, the eliminator of $\mathfrak{S}$ gives a section $d$ of the image under $\gamma$ of the morphism \eqref{eq: lifting map for identity types} for $\partial'_n$, $\Id'$, and $r'$. Here, we use (S3) and Lemma \ref{lemma: fibrant structures} to see that $\gamma$ commutes with the formation of this morphism. Since it is a fibration between fibrant objects, (S2) applied to its codomain shows that $d$ is homotopic, as a section, to the image of a section $d'$ in $\cX$.

    \textit{Function extensionality and univalence.} The sections $\fe_n$ and $\uvt_n$ of $\mathfrak{S}$ give sections $d$ of the images under $\gamma$ of the morphisms $S(\Fext_n) \to S(\FG_n)$ and $S(\Uvt_n) \to S(U_n \times U_n)$ formed from the previously constructed strict structure. By Lemma \ref{lemma: fibrant structures} these are fibrations between fibrant objects, and by (S2) the sections $d$ are homotopic to images of sections $d'$ in $\cX$.
\end{proof}

\begin{construction}
\label{constr: SpM}
    Suppose that Assumption \ref{assumption: universes} holds, let $\cM$ be a $\fU$-small democratic model of $\IUi$, and let $S \colon \IU \to \cX$ be a fibrant strict $\mathsf{HoTT}$-structure as in Proposition \ref{prop: strictification}. Let $\cE$ be the full subcategory of $\cX$ spanned by the objects $\Gamma$ such that $\Gamma \to 1$ is a display map of $S$. All of its objects are fibrant. It is essentially $\fV$-small. This is because, by the proof of Proposition \ref{prop: strictification}, each $S(\partial_n)$ is a $\kappa_n$-small fibration, so by (S5) every display map, being a finite composite of pullbacks of such fibrations, is $\kappa$-small for some $\kappa = \kappa_n$, and hence every $\Gamma \in \cE$ is $\kappa_n$-presentable for some $n$. Since the $\kappa_n$-presentable objects of the locally presentable category $\cX$ form an essentially $\fV$-small set for each $n$, so does their countable union. Let $\nu \colon \cX \to \RFib^{\fV}_{\cE}$ be the restricted Yoneda embedding, which sends $Z$ to the discrete right fibration whose fiber over $\Gamma \in \cE$ is the set of morphisms $\Gamma \to Z$ of $\cX$. We define
    $$\Sp\cM := \nu \circ S \colon \IU \to \RFib^{\fV}_{\cE}.$$
    This is the heart of the model of $\IU$ obtained by composing $S$ with the Yoneda embedding of $\cX$, as in \cite[§6.1]{Nguyen_uemura_2025}. Explicitly, $\nu$ preserves all limits, and it sends every pullback $u \colon A \to B$ of some $S(\partial_n)$ along an arbitrary morphism $c \colon B \to S(U_n)$ to a representable map. This is because for $\Gamma \in \cE$ and $b \colon \Gamma \to B$, the pullback $\Gamma \times_B A \to \Gamma$ is the pullback of $S(\partial_n)$ along $cb \colon \Gamma \to S(U_n)$, which is a morphism between fibrant objects, and thus $\Gamma \times_B A \in \cE$. Moreover, $\nu$ preserves pushforwards along such $u$ by the argument given for condition (3) below, which only uses that $\Gamma \times_B A \in \cE$. Since every representable arrow of $\IU$ is a pullback of some $\partial_n$ by Lemma \ref{lemma: representable arrows are pullbacks of generators}, it follows that $\nu \circ S$ is a morphism of $\infty$-categories with representable maps. Thus $\Sp\cM$ is a model of $\IU$ with base $\cE$, and it is democratic by the definition of $\cE$.

    We construct a morphism $\varepsilon \colon \tau^*\Sp\cM \to \cM$ of models of $\IUi$. Since $\gamma$ sends the fibrations $S(\partial_n)$ to the representable maps $\cM(\partial_n)$, up to equivalence, and preserves the terminal object and pullbacks along fibrations, it sends the objects of $\cE$ to representable right fibrations over $\cM(\star)$. Thus the restriction of $\gamma$ to $\cE$ factors through the Yoneda embedding of $\cM(\star)$ and defines a functor
    $$G \colon \cE \to \cM(\star)$$
    preserving terminal objects. For a fibrant object $Z$ of $\cX$ and $\Gamma \in \cE$, the functor $\gamma$ induces a map from the set of morphisms $\Gamma \to Z$ to the space $\Map(\gamma(\Gamma),\gamma(Z))$, which is the fiber of $G^*\gamma(Z)$ over $\Gamma$. This defines a map $\theta_Z \colon \nu(Z) \to G^*\gamma(Z)$ of right fibrations over $\cE$ which is natural in $Z$. More precisely, the functor $\gamma \colon \cX_f \to L(\cX)$ induces a natural transformation from the mapping space functor $\cX_f(-,-)$ of $\cX_f$ to the functor $\Map_{L(\cX)}(\gamma(-),\gamma(-))$ on $\cX_f^{op} \times \cX_f$, and $\theta$ is obtained by restricting the first variable to $\cE$ and using the Yoneda equivalence $\Map(\gamma(\Gamma),\gamma(Z)) \simeq \Map(y(G\Gamma),\gamma(Z)) \simeq (G^*\gamma(Z))_{\Gamma}$, which is natural in $\Gamma \in \cE$ since $\gamma|_{\cE} \simeq y \circ G$. We obtain a functor
    $$\Theta \colon \cX_f \to \RFib_G, \qquad Z \mapsto (\nu(Z),\gamma(Z),\theta_Z)$$
    with $ev_0\Theta = \nu$ and $ev_1\Theta = \gamma$, where $\RFib_G$ is the $\infty$-category with representable maps of Construction \ref{constr: comma category of right fibrations}. We claim that $\Theta$ satisfies the conditions of Lemma \ref{lemma: transport of structures}. Since limits in $\RFib_G$ are computed componentwise, $\nu$ preserves all limits and $\gamma$ preserves the terminal object and pullbacks along fibrations, condition (1) holds. The map $\nu S(\partial_n)$ is representable since $\cE$ is closed under context comprehension, $\gamma S(\partial_n)$ is representable, and the square between them satisfies the Beck--Chevalley condition, because for a morphism $A \colon \Gamma \to S(U_n)$ with $\Gamma \in \cE$ the object $G(\Gamma.A)$ represents $\gamma(\Gamma.A)$, which is the pullback of $\gamma S(\partial_n)$ along $\gamma(A)$. Thus $\Theta S(\partial_n)$ is a representable arrow of $\RFib_G$, which is (2). For (3), let $u \colon A \to B$ be a display map of $S$ and $g \colon Y \to A$ a fibration. Pushforwards along representable arrows of $\RFib_G$ are computed componentwise. The functor $\gamma$ commutes with the pushforward of $g$ along $u$ by (S3). For $\nu$, note that for every $\Gamma \in \cE$ and $b \colon \Gamma \to B$ the pullback $\Gamma \times_B A$ is in $\cE$, so that the morphisms from $b$ to $u_*g$ over $B$, which correspond to the morphisms from $\Gamma \times_B A$ to $Y$ over $A$, are the points of the pushforward of $\nu(g)$ along $\nu(u)$ over $b$. Thus $\nu$ commutes with this pushforward as well.

    By Lemma \ref{lemma: transport of structures} we obtain a $\mathsf{HoTT}$-structure $\Theta_*(S)$ in $\RFib_G$, that is, a morphism $\IUi \to \RFib_G$ of $\infty$-categories with representable maps. Its image under $ev_0$ is $\nu_*(S)$, which is the $\mathsf{HoTT}$-structure of the model $\tau^*\Sp\cM$, and its image under $ev_1$ is $\gamma_*(S)$, which is connected by a path to the $\mathsf{HoTT}$-structure of $\cM$ by Proposition \ref{prop: strictification}. By Proposition \ref{prop: morphisms of models as lifts}, this is a morphism
    $$\varepsilon \colon \tau^*\Sp\cM \to \cM$$
    in $\Mod^{\fV}(\IUi)$ with base functor $G$. By construction, for $\Gamma \in \cE$ the map $\varepsilon(U_n)$ sends a type $A \colon \Gamma \to S(U_n)$ to the type corresponding to $\gamma(A)$, and $\varepsilon(E_n)$ sends a section of $\Gamma.A \to \Gamma$ to its image under $\gamma$.
\end{construction}

\begin{lemma}[Cf.~{\cite[Lem.~6.23]{Nguyen_uemura_2025}}]
\label{lemma: epsilon is trivial fibration}
    The morphism $\varepsilon \colon \tau^*\Sp\cM \to \cM$ of Construction \ref{constr: SpM} satisfies type lifting and term lifting in the sense of Lemma \ref{lemma: characterisation of trivial fibrations}.
\end{lemma}

\begin{proof}
    Let $\Gamma \in \cE$. A type of level $n$ over $G(\Gamma)$ in $\cM$ is a morphism $\gamma(\Gamma) \to \gamma S(U_n)$ in $\RFib^{\fV}_{\cM(\star)}$. Since $S(U_n)$ is fibrant, it is homotopic to $\gamma(A)$ for a morphism $A \colon \Gamma \to S(U_n)$ of $\cX$ by (S2), which shows type lifting. For term lifting, let $A \colon \Gamma \to S(U_n)$ be a type of level $n$ over $\Gamma$ in $\Sp\cM$ with display map $p_A \colon \Gamma.A \to \Gamma$, which is a fibration between fibrant objects. A term of $\varepsilon(A)$ is a section of $\gamma(p_A)$, and by (S2) applied to the fibrant object $\Gamma$ it is homotopic, as a section, to the image of a section of $p_A$ in $\cX$.
\end{proof}

\begin{proof}[Proof of Theorem \ref{thm: coherence}]
    Let $K$ be a cofibrant object of $\Th(\IUi)$ and let $\cM$ be the corresponding democratic model. By Lemma \ref{lemma: small object argument}, $K$ is a retract of a cell complex $K'$, and by Proposition \ref{prop: models of IU} the essential image of $\tau^*$ is closed under retracts, since a retract of a $0$-truncated space is $0$-truncated. Hence we may assume that $K$ is a cell complex. Let $\varepsilon \colon \tau^*\Sp\cM \to \cM$ be the morphism of Construction \ref{constr: SpM} and let $e \colon K^{\Sp} \to K$ be the corresponding morphism in $\Th^{\fV}(\IUi)$. By Lemma \ref{lemma: epsilon is trivial fibration} and Lemma \ref{lemma: characterisation of trivial fibrations}, applied in $\fV$, the morphism $e$ has the right lifting property with respect to the generating cofibrations. The inclusion $\Th(\IUi) \to \Th^{\fV}(\IUi)$ preserves $\fU$-small colimits. This is because both $\infty$-categories are the localisations of the respective presheaf $\infty$-categories on $(\IUi)^{op}$ at the same $\fU$-small set $S$ of morphisms, namely the comparison maps for finite colimits in $(\IUi)^{op}$. The inclusion of $\fU$-small presheaves into $\fV$-small presheaves preserves $\fU$-small colimits and $S$-local objects, and it preserves $S$-equivalences, since these form the strongly saturated class generated by $S$. Thus it commutes with the localisation functors of \cite[Prop. 5.5.4.15]{lurie_higher_2009}, and colimits in the localisations are computed by localising colimits of presheaves. Hence $K$ is also a cell complex in $\Th^{\fV}(\IUi)$, and therefore the identity of $K$ lifts along $e$. Hence, $K$ is a retract of $K^{\Sp}$, which lies in the essential image of $\tau^*$. By Proposition \ref{prop: models of IU}, all values of $K$ are $0$-truncated. Thus $K$ lies in the essential image of $\tau^* \colon \Th(\IU) \to \Th(\IUi)$.
\end{proof}

\begin{corollary}[Cf.~{\cite[Prop.~6.11]{Nguyen_uemura_2025}}]
\label{cor: tau preserves colimits}
    Suppose that Assumption \ref{assumption: universes} holds. Then the functor $\tau^* \colon \Th(\IU) \to \Th(\IUi)$ preserves the initial object, cofibrant objects, cofibrations between cofibrant objects, and pushouts of cofibrations along morphisms between cofibrant objects.
\end{corollary}

\begin{proof}
    Recall from Proposition \ref{prop: models of IU} that $\tau^*$ is fully faithful, so that the counit $\tau_!\tau^* \to id$ is invertible, and that $\tau_!$ preserves colimits. Let $Q$ be a cofibrant object of $\Th(\IUi)$. By Theorem \ref{thm: coherence}, $Q \simeq \tau^*Q'$ for some $Q'$, and hence the unit
    \begin{equation}
    \label{eq: unit at cofibrant objects}
        Q \to \tau^*\tau_!Q
    \end{equation}
    is an equivalence. Applying this to the initial object of $\Th(\IUi)$, which is cofibrant and is sent by $\tau_!$ to the initial object, shows that $\tau^*$ preserves the initial object.

    Let $i \colon A \to B$ be a relative cell complex in $\Th(\IU)$ such that $\tau^*A$ is cofibrant. It is a transfinite composite of morphisms $B_{\alpha} \to B_{\alpha+1}$ which are pushouts of coproducts of generating cofibrations $\tau_!(i_s)$ along morphisms $\coprod_s \tau_!(A_s) \to B_{\alpha}$, where the $i_s \colon A_s \to B_s$ are generating cofibrations of $\Th(\IUi)$. We show by transfinite induction that $\tau^*B_{\alpha}$ is cofibrant and that $\tau^*B_{\alpha} \to \tau^*B_{\alpha+1}$ is a pushout of a coproduct of generating cofibrations. If $\tau^*B_{\alpha}$ is cofibrant, let $Q$ be the pushout of $\coprod_s i_s$ along the transposed morphism $\coprod_s A_s \to \tau^*B_{\alpha}$. Then $Q$ is cofibrant and $\tau_!Q$ is the pushout of $\coprod_s \tau_!(i_s)$ along $\coprod_s \tau_!(A_s) \to \tau_!\tau^*B_{\alpha} \simeq B_{\alpha}$, which is $B_{\alpha+1}$. By \eqref{eq: unit at cofibrant objects}, $Q \simeq \tau^*B_{\alpha+1}$ under $\tau^*B_{\alpha}$. At limit stages we use that $\tau^*$ preserves filtered colimits and that transfinite composites of cofibrations are cofibrations. Thus $\tau^*i$ is a relative cell complex. Since every cofibration with cofibrant domain in the ordinary category $\Th(\IU)$ is a retract of a relative cell complex with the same domain, it follows that $\tau^*$ preserves cofibrant objects and cofibrations between cofibrant objects.

    Finally, let $i \colon A \to B$ be a cofibration and $A \to A'$ a morphism between cofibrant objects of $\Th(\IU)$. Then $\tau^*i$ is a cofibration and $\tau^*A'$ is cofibrant, so the pushout $Q$ of $\tau^*i$ along $\tau^*A \to \tau^*A'$ is cofibrant. Since $\tau_!Q$ is the pushout of $i$ along $A \to A'$, it follows from \eqref{eq: unit at cofibrant objects} that $\tau^*$ preserves this pushout.
\end{proof}

\subsection{The Internal Language Theorem}
\label{sect: the internal language theorem}

We can now put everything together. We first recall Cisinski's criterion for a functor to induce an equivalence after localisation in the form used in \cite[§6.1]{Nguyen_uemura_2025}.

\begin{definition}[{\cite[Def. 6.4, 6.5]{Nguyen_uemura_2025}}]
\label{def: category with weak equivalences and cofibrations}
    A \textit{category with weak equivalences and cofibrations} is a category $\cC$ with two classes of morphisms, called weak equivalences and cofibrations, such that the following holds, where an object is called cofibrant if the morphism from the initial object to it is a cofibration and a trivial cofibration is a cofibration which is a weak equivalence.
    \begin{enumerate}
        \item $\cC$ has an initial object.
        \item All identities are trivial cofibrations, and weak equivalences and cofibrations are closed under composition.
        \item The weak equivalences satisfy the 2-out-of-3 property.
        \item If $i \colon x \to y$ is a (trivial) cofibration and $u \colon x \to x'$ is a morphism between cofibrant objects, then the pushout of $i$ along $u$ exists and is a (trivial) cofibration.
        \item Every morphism with cofibrant domain factors as a cofibration followed by a weak equivalence.
    \end{enumerate}
    Let $\cDi$ be an $\infty$-category with finite colimits. A functor $\Phi \colon \cC \to \cDi$ is \textit{right exact} if it sends trivial cofibrations between cofibrant objects to equivalences and preserves the initial object and pushouts of cofibrations along morphisms between cofibrant objects. A right exact functor $\Phi$ has the \textit{left approximation property} if
    \begin{enumerate}
        \item a morphism of $\cC$ is a weak equivalence if and only if its image under $\Phi$ is an equivalence, and
        \item for every cofibrant object $x \in \cC$ and every morphism $v \colon \Phi(x) \to z$ in $\cDi$ there is a morphism $u \colon x \to x'$ in $\cC$ together with an equivalence $\Phi(x') \simeq z$ under $\Phi(x)$.
    \end{enumerate}
\end{definition}

\begin{proposition}[{\cite[Prop. 7.6.15]{cisinski_higher_2019}, \cite[Prop. 6.6]{Nguyen_uemura_2025}}]
\label{prop: Cisinski criterion}
    Every right exact functor $\Phi \colon \cC \to \cDi$ with the left approximation property induces an equivalence $L(\cC) \simeq \cDi$ between the $\infty$-localisation of $\cC$ at the weak equivalences and $\cDi$.
\end{proposition}

We apply this to the category $\Th(\IU) \simeq \CxlHoTT$ with the weak equivalences of Definition \ref{def: CxlCat HoTT} and the cofibrations of Definition \ref{def: generating cofibrations}, and to the functor $\gamma_!\tau^* \colon \Th(\IU) \to \Th(\EU)$.

\begin{theorem}[Cf.~{\cite[Thm.~6.9]{Nguyen_uemura_2025}}]
\label{thm: category with weak equivalences and cofibrations}
    Suppose that Assumption \ref{assumption: universes} holds. Then $\Th(\IU)$ with the weak equivalences and the cofibrations is a category with weak equivalences and cofibrations, and the functor $\gamma_!\tau^* \colon \Th(\IU) \to \Th(\EU)$ is right exact.
\end{theorem}

\begin{proof}
    The category $\Th(\IU)$ is cocomplete, the weak equivalences are by definition the morphisms inverted by a functor, and cofibrations are closed under composition and under pushouts along arbitrary morphisms. This shows the axioms (1)--(3) and the part of (4) concerning cofibrations. By Corollary \ref{cor: tau preserves colimits} and since $\gamma_!$ preserves colimits, the functor $\gamma_!\tau^*$ preserves the initial object and pushouts of cofibrations along morphisms between cofibrant objects. In particular, it sends the pushout of a trivial cofibration $i$ as in (4) to a pushout of the equivalence $\gamma_!\tau^*(i)$, which is an equivalence. This shows (4) and that $\gamma_!\tau^*$ is right exact. For (5), every morphism of $\Th(\IU)$ factors as a cofibration followed by a trivial fibration by Lemma \ref{lemma: small object argument}, and trivial fibrations are weak equivalences by Proposition \ref{prop: trivial fibrations are weak equivalences}.
\end{proof}

\begin{lemma}
\label{lemma: left approximation}
    Suppose that Assumption \ref{assumption: universes} holds. Let $K$ be a cofibrant object of $\Th(\IU)$ and let $f \colon \gamma_!\tau^*K \to L$ be a morphism in $\Th(\EU)$. Then there is a cofibration $f' \colon K \to L'$ in $\Th(\IU)$ together with an equivalence $\gamma_!\tau^*L' \simeq L$ under $\gamma_!\tau^*K$.
\end{lemma}

\begin{proof}
    Let $g \colon \tau^*K \to \gamma^*L$ be the transpose of $f$. By Lemma \ref{lemma: small object argument} we can factor $g$ in $\Th(\IUi)$ as a relative cell complex $j \colon \tau^*K \to Q$ followed by a trivial fibration $t \colon Q \to \gamma^*L$. By Corollary \ref{cor: tau preserves colimits}, $\tau^*K$ is cofibrant, hence so is $Q$. By Theorem \ref{thm: coherence} and since $\tau^*$ is fully faithful, there are an object $L' \in \Th(\IU)$ with $Q \simeq \tau^*L'$ and a morphism $f' \colon K \to L'$ with $j \simeq \tau^*f'$. Since $f' \simeq \tau_!(j)$ and $\tau_!$ preserves cofibrations by Lemma \ref{lemma: adjunctions and trivial fibrations}, $f'$ is a cofibration.

    Let $t^{\flat} \colon \gamma_!\tau^*L' \to L$ be the transpose of $t \colon \tau^*L' \to \gamma^*L$, so that $t \simeq \gamma^*(t^{\flat})\eta_{L'}$ where $\eta_{L'}$ is the unit. Since $\eta_{L'}$ is a trivial fibration by Proposition \ref{prop: unit is trivial fibration} and $t$ is a trivial fibration, $\gamma^*(t^{\flat})$ is a trivial fibration by Lemma \ref{lemma: cancellation for trivial fibrations}. By Lemma \ref{lemma: adjunctions and trivial fibrations} and Proposition \ref{prop: trivial fibrations over EU}, $t^{\flat}$ is an equivalence. Finally, the transpose of $t^{\flat}\gamma_!\tau^*(f')$ is $\gamma^*(t^{\flat})\eta_{L'}\tau^*(f') \simeq tj \simeq g$, so that $t^{\flat}\gamma_!\tau^*(f') \simeq f$. Thus $t^{\flat}$ is an equivalence under $\gamma_!\tau^*K$.
\end{proof}

\begin{theorem}[Internal language theorem]
\label{thm: internal language theorem}
    Suppose that Assumption \ref{assumption: universes} holds. Then the functor
    $$\Cl \colon \CxlHoTT \to \ElTopinf, \qquad \cM \mapsto (\cM(\star)_{\infty},\gamma_{\cM}(\mathfrak{p}^{\cM})),$$
    which sends a model of homotopy type theory to the $\infty$-localisation of its underlying category together with the images of its universes, induces an equivalence of $\infty$-categories
    $$L(\CxlHoTT) \simeq \ElTopinf$$
    between the $\infty$-localisation of $\CxlHoTT$ at the weak equivalences and the $\infty$-category of elementary $\infty$-toposes with a universe hierarchy. That is, $\Cl$ is a Dwyer--Kan equivalence.
\end{theorem}

\begin{proof}
    By Theorem \ref{thm: category with weak equivalences and cofibrations}, $\Th(\IU)$ is a category with weak equivalences and cofibrations and $\gamma_!\tau^* \colon \Th(\IU) \to \Th(\EU)$ is right exact. The first condition of the left approximation property holds by the definition of the weak equivalences, and the second one is Lemma \ref{lemma: left approximation}. By Proposition \ref{prop: Cisinski criterion}, $\gamma_!\tau^*$ induces an equivalence between the localisation of $\Th(\IU)$ and $\Th(\EU)$. Under the equivalences $\Th(\IU) \simeq \CxlHoTT$ of Theorem \ref{thm: theories are democratic models} and $\Th(\EU) \simeq \Moddem(\EU) \simeq \ElTopinf$ of Theorem \ref{thm: theories over EU are elementary infinity toposes}, the functor $\gamma_!\tau^*$ is the functor $\Cl$ of Definition \ref{def: the functor Cl}, and its description on objects is Corollary \ref{cor: Cl is the localisation}.
\end{proof}

\begin{corollary}
\label{cor: weak equivalences}
    Let $F \colon \cM \to \cM'$ be a morphism in $\CxlHoTT$. The following are equivalent.
    \begin{enumerate}
        \item $F$ is a weak equivalence, i.e. $\Cl(F)$ is an equivalence in $\ElTopinf$.
        \item The functor $\cM(\star)_{\infty} \to \cM'(\star)_{\infty}$ induced by $F(\star)$ is an equivalence of $\infty$-categories.
        \item The functor $Ho(F(\star)) \colon Ho\,\cM(\star) \to Ho\,\cM'(\star)$ between the homotopy categories of the underlying tribes is an equivalence of categories.
        \item The underlying functor of contextual categories is a type-theoretic equivalence in the sense of \cite[Def. 3.1]{kapulkin_homotopy_2018}, that is, it satisfies weak type lifting and weak term lifting.
    \end{enumerate}
\end{corollary}

\begin{proof}
    The equivalence of (1) and (2) follows from Corollary \ref{cor: Cl is the localisation}, since the forgetful functor $\ElTopinf \to \LCCCinf$ is conservative by Proposition \ref{prop: mapping spaces of ElTop} and equivalences in $\LCCCinf$ are detected on underlying $\infty$-categories. By Proposition \ref{prop: models of IU are tribes} (3), $F(\star)$ is an exact functor between fibration categories, and for such a functor the induced functor between the $\infty$-localisations is an equivalence if and only if the induced functor between the homotopy categories is an equivalence \cite[Thm. 7.6.10]{cisinski_higher_2019}. This shows the equivalence of (2) and (3). The equivalence of (3) and (4) is \cite[Prop. 3.3]{kapulkin_homotopy_2018}, which only uses the underlying contextual categories with $\mathtt{Id}$-, $1$-, and $\Sigma$-types.
\end{proof}

Thus, Theorem \ref{thm: internal language theorem} establishes the top row of the diagram of the internal language conjecture \cite[Conj. 3.7]{kapulkin_homotopy_2018} from the introduction for the notions of model of HoTT and of elementary $\infty$-topos given in Definitions \ref{def: CxlCat HoTT} and \ref{def: infinity category of elementary infinity toposes}: homotopy type theory with a cumulative hierarchy of univalent universes is the internal language of elementary $\infty$-toposes with a universe hierarchy.

\begin{remark}
\label{remark: structure versus property}
    By Proposition \ref{prop: hierarchy gives elementary infinity topos}, the underlying $\infty$-category of an object of $\ElTopinf$ is an elementary $\infty$-topos in the sense of Definition \ref{def: elementary infinity topos}, and by Corollary \ref{cor: Cl is the localisation} the composite of $\Cl$ with the forgetful functor is the functor constructed in Theorem \ref{thm: categorical models present infty toposes}. However, by Remark \ref{remark: hierarchy is structure} the forgetful functor from $\ElTopinf$ to elementary $\infty$-toposes without chosen universes is not an equivalence onto its image, and Theorem \ref{thm: internal language theorem} shows that the localisation of $\CxlHoTT$, whose morphisms preserve the universes strictly, remembers the universes. A version of the internal language theorem for Definition \ref{def: elementary infinity topos} itself would instead use models for which having enough universes is a property and whose morphisms are not required to preserve universes. Such a category of models does not obviously arise as the category of theories over a type theory in the sense of Section \ref{sect: internal language}, so the methods used here do not apply to it directly.
\end{remark}

\subsection{The Case of $\Pi$-Types}
\label{sect: the case of Pi types}

The arguments of this section also give a complete proof of the theorem of Nguyen and Uemura on locally cartesian closed $\infty$-categories, which is the middle row of the internal language conjecture. Let $\IPii$ be the initial $\infty$-type theory equipped with a single representable arrow $\partial \colon E \to U$ with a $1$-, $\Sigma$-, $\Pi$-, and $\Id^+$-type structure and a section $\fe$ of the morphism $\Fext \to \FG$ of Definition \ref{def: funext and univalence structure} (1), which only involves a single level. Let $\IPi$ be the initial $1$-type theory with this structure, and recall that $\EPi$ is the initial $\infty$-type theory equipped with a univalent representable arrow with a $1$-, $\Sigma$-, $\Id$-, and $\Pi$-type structure. By Lemma \ref{lemma: extensional HoTT structures} (3), whose proof for a single level does not use the cumulativity and universe structures, $\EPi$ is obtained from $\IPii$ by freely inverting the morphisms $r \colon E \to I$ and $|id| \colon U \to \myuline{\mathpzc{Eq}}(\partial)$, as in \cite[§6]{Nguyen_uemura_2025}. We obtain morphisms $\IPi \xleftarrow{\tau} \IPii \xrightarrow{\gamma} \EPi$. The democratic models of $\IPi$ are the contextual categories with $\mathtt{Id}$-, $1$-, $\Sigma$-, and $\Pi$-structure satisfying the $\Pi$-$\eta$ rule and function extensionality, i.e. $\Th(\IPi) \simeq \mathbf{CxlCat}_{\mathtt{Id},1,\Sigma,\Pi}$.

\begin{theorem}[{\cite[Thm. 6.25]{Nguyen_uemura_2025}}]
\label{thm: internal language LCCC}
    Suppose that Assumption \ref{assumption: universes} holds. Then the functor $\gamma_!\tau^* \colon \Th(\IPi) \to \Th(\EPi) \simeq \LCCCinf$ sends a contextual category to its $\infty$-localisation and induces an equivalence of $\infty$-categories
    $$L(\mathbf{CxlCat}_{\mathtt{Id},1,\Sigma,\Pi}) \simeq \LCCCinf,$$
    where the localisation is taken at the type-theoretic equivalences.
\end{theorem}

\begin{proof}
    The proof is the same as the proof of Theorem \ref{thm: internal language theorem}, with a single level and without the cumulativity, universe, and univalence structures. We indicate the necessary changes.

    \textit{Theories over $\EPi$.} We have $\Th(\EPi) \simeq \Moddem(\EPi) \simeq \LCCCinf$ by Theorem \ref{thm: Nguyen Uemura}. For a democratic model $\cN$ of $\EPi$, every morphism of $\cN(\star)$ is a display map, $\cN(\star)$ is finitely complete and locally cartesian closed with pushforwards given by the $\Pi$-type structure, and $\cN(\partial)$ is univalent, by the same proof as for Lemma \ref{lemma: democratic models of EU}. The proof of Proposition \ref{prop: rigidity} shows that for a model $\cM$ of $\IPii$ and a functor $F \colon \cM(\star) \to \cN(\star)$ the space of morphisms $\cM \to \gamma^*\cN$ with base functor $F$ is empty or contractible, and that it is non-empty if and only if $F$ satisfies (R1), (R2), (R4), and (R5). Here, condition (R2') is automatic because every morphism of $\cN(\star)$ is a display map, and the lifts of $\fe$ are unique by Lemma \ref{lemma: lifting sections} and Lemma \ref{lemma: extensional HoTT structures} (3).

    \textit{The functor $\gamma_!\tau^*$.} For a democratic model $\cM$ of $\IPi$, the category $\cM(\star)$ is a $\pi$-tribe as in Proposition \ref{prop: models of IU are tribes}, and its $\infty$-localisation is finitely complete and locally cartesian closed, with the localisation functor commuting with pushforwards of fibrations along fibrations (see the proof of Theorem \ref{theorem: nice tribes present elementary infinity topoi}). Since every morphism of the localisation is equivalent to the image of a fibration, the proof of Theorem \ref{thm: gamma shriek is the localisation} (2) shows that a functor $F$ satisfies (R1), (R2), (R4), and (R5) if and only if it is of the form $G\gamma_{\cM}$ for a locally cartesian closed functor $G$. Hence $\gamma_!\tau^*\cM$ corresponds to $\cM(\star)_{\infty}$ and the unit has base functor $\gamma_{\cM}$.

    \textit{Trivial fibrations.} The generating cofibrations are defined as in Definition \ref{def: generating cofibrations} with $P_w$ replaced by the iterates $P_{\partial}^k$, as in \cite[Def. 6.7]{Nguyen_uemura_2025}. Lemmas \ref{lemma: adjunctions and trivial fibrations}, \ref{lemma: small object argument}, \ref{lemma: characterisation of trivial fibrations}, and \ref{lemma: cancellation for trivial fibrations} hold with the same proofs. The proof of Proposition \ref{prop: trivial fibrations over EU} shows that a morphism of democratic models of $\EPi$ satisfying type lifting and term lifting has a base functor which is an equivalence, and hence is an equivalence. For the unit, type lifting holds since every object of $\cM(\star)_{\infty}/\gamma_{\cM}(\Gamma)$ is equivalent to the image of a fibration over $\Gamma$ by \cite[Cor. 7.6.13]{cisinski_higher_2019}, and term lifting is proved as in Proposition \ref{prop: unit is trivial fibration}.

    \textit{Coherence.} In the proof of Proposition \ref{prop: strictification} a single inaccessible cardinal $\kappa > \lambda_{\cX}$ such that the chosen fibration $\partial_{\cX}$ is $\kappa$-small suffices. The pullback squares to be strictified are those for the $1$-, $\Sigma$-, and $\Pi$-type structures, and the remaining structure is treated as before. The construction of $\Sp\cM$ and of the trivial fibration $\varepsilon$ and the proofs of Theorem \ref{thm: coherence} and Corollary \ref{cor: tau preserves colimits} are unchanged.

    With these ingredients, the proofs of Theorem \ref{thm: category with weak equivalences and cofibrations}, Lemma \ref{lemma: left approximation} and Theorem \ref{thm: internal language theorem} apply verbatim, and the weak equivalences are identified with the type-theoretic equivalences as in Corollary \ref{cor: weak equivalences}.
\end{proof}

\begin{remark}
\label{remark: comparison with Nguyen Uemura}
    We summarise where the above proof supplies details that are not contained in the sketch of \cite[§6.2]{Nguyen_uemura_2025}, respectively in the proof of \cite[Thm. 6.2]{Nguyen_uemura_2025} on which it is based.
    \begin{enumerate}
        \item The uniqueness of morphisms into models of the extensional theory with a given base functor, including the uniqueness of all the homotopies witnessing the compatibility with the type-theoretic structure, which is sketched in the proof of \cite[Lem. 6.17]{Nguyen_uemura_2025}, is proved in Section \ref{sect: squares into univalent maps} and Proposition \ref{prop: rigidity}.
        \item The statement that trivial fibrations between theories over the extensional theory are equivalences \cite[Lem. 6.13]{Nguyen_uemura_2025} is proved in loc. cit. using the claim, stated there without proof, that $\Th(\mathbb{E}_{\infty})$ is generated under colimits by the theories freely generated by a type or a term in a context. Proposition \ref{prop: trivial fibrations over EU} gives a direct proof which avoids this claim.
        \item Function extensionality has to be part of the structure of $\IPi$, and we have to check that it is automatic in the extensional theory (Lemma \ref{lemma: extensional HoTT structures}) and that it can be strictified (Proposition \ref{prop: strictification}).
        \item The morphism $\varepsilon \colon \tau^*\Sp\cM \to \cM$ has to be constructed as a morphism of models of the free $\infty$-type theory. This requires transporting the strict structure along the functor $\Theta$ of Construction \ref{constr: SpM} rather than only along the localisation functor.
        \item For the strictification of the $\Pi$-type structure one needs that the pullbacks of the replaced fibration $\partial'$ are closed under pushforward, which is where the inaccessible cardinal is used, and one needs to turn homotopy pullback squares into strict ones compatibly with the given structure, which is Lemma \ref{lemma: strict pullbacks}.
    \end{enumerate}
\end{remark}

\begin{remark}
\label{remark: the assumption}
    Assumption \ref{assumption: universes} is only used in the proof of Proposition \ref{prop: strictification}, i.e. for the coherence theorem. There, we need for a given model an increasing sequence of inaccessible cardinals $\kappa_0 < \kappa_1 < \dots$ such that the $n$-th universe of the strict model, which is built from Shulman's universe for $\kappa_n$-small fibrations, is $\kappa_{n+1}$-presentable. Inaccessibility of $\kappa_n$ is needed for the closure of the $n$-th universe under $\Pi$-types. In \cite[Thm. 6.25]{Nguyen_uemura_2025} it is assumed that the ambient universe $\fU$ is $1$-accessible or contained in a larger universe. In the first case Assumption \ref{assumption: universes} holds with $\fV = \fU$. In the second case, one works with the model category $\cX$ of Proposition \ref{prop: Shulman} in the larger universe and uses the cardinality of $\fU$ as the inaccessible cardinal $\kappa$. For this we have to know in addition that $\lambda_{\cX}$ and the size of $\partial_{\cX}$ are smaller than the cardinality of $\fU$. For a hierarchy of universes one would similarly need to know that Shulman's universe for $\kappa$-small fibrations is $\kappa'$-presentable for the next inaccessible cardinal $\kappa' > \kappa$, in which case it would suffice to assume a sequence $\fU \in \fU_1 \in \fU_2 \in \dots$ of Grothendieck universes. Since we did not find these size estimates in the literature, we have formulated the assumption in such a way that they are not needed.
\end{remark}

\begin{remark}
    The setup of this section is designed to be extended by further type constructors. For instance, to treat models with homotopy pushouts as in Theorem \ref{thm: pushout types give finite colimits}, or propositional resizing, one would add the corresponding structure to the type theories $\IU$, $\IUi$, and $\EU$ and identify the theories over the extensional version with elementary $\infty$-toposes with finite colimits, respectively with a subobject classifier for all monomorphisms. The identification of the functor $\gamma_!\tau^*$ and the treatment of trivial fibrations go through with the results of \cite[§4, §5]{apol_petrowitsch_2026}. The step that requires new ideas is the coherence theorem, since having higher inductive types is not a closure property of a universe, cf. the discussion in \cite[§6.2]{Nguyen_uemura_2025}.
\end{remark}

\section*{Use of AI tools} AI tools were used in the preparation of this paper as a writing aid, for checking and discussing arguments, and for correcting faulty or incomplete ones. The main results and the overall strategy of proof are due to the author. The author has verified all arguments and takes full responsibility for the content of the paper.
\bibliographystyle{plainnat}
\bibliography{refs}
\end{document}